\documentclass[11pt,a4paper]{amsart}
\usepackage[margin=2.5cm]{geometry}
\usepackage{contactgmt-macros}
\usepackage{xcolor}
\usepackage[colorlinks=true,linkcolor=blue!45!black,citecolor=green!35!black,urlcolor=blue!45!black]{hyperref}
\usepackage[expansion=false]{microtype}

\hypersetup{pdftitle={Blow-downs and rigidity of ancient solutions to the Legendrian mean
  curvature flow},pdfauthor={Shu-Cheng Chang, Hongbing Qiu, Liuyang Zhang}}
\begin{document}

\title[Ancient solutions of the Legendrian mean curvature flow]{Blow-downs and rigidity of
ancient solutions to the Legendrian mean curvature flow}
\author[Chang]{Shu-Cheng Chang}
\author[Qiu]{Hongbing Qiu}
\author[Zhang]{Liuyang Zhang}
\date{26 November 2026}
\begin{abstract}
We study spacetime-proper ancient solutions of Legendrian mean curvature flow in the $(2n+1)$-dimensional Heisenberg group with bounded Legendrian angle and bounded projected area ratios, showing that at any negative time each blow-down is composed of a finite number of stationary Lagrangian cones raised to heights proportional to their Legendrian angles. Mass does not escape to infinity in the Reeb direction if and only if the entropy of the flow and its projection are equal. If for $n \geq 2$, along one sequence of scales and at a single negative time, the projections converge to two transversal multiplicity-one Lagrangian planes, there is no escaping mass and the solution is either a pair of Legendrian planes or the lift of a Lawlor neck, up to a rigid motion of $\mathbb{C}^n$, moving in the Reeb direction. For $n=3$ projected blow-downs cannot be unitary images of the Harvey--Lawson cone with multiplicity one, and for $n=2$ we classify solutions whose projected blow-down is a multiplicity-two plane with a single Legendrian angle. These results hold, irrespective of singularity types, for limits under curvature scaling of closed Legendrian mean curvature flows having exact mean curvature form in compact $\eta$-Einstein Sasakian manifolds. Using Legendrian lifts, the results also hold for spacetime-proper ancient solutions in $\mathbb{C}^n$ which are exact zero-Maslov Lagrangian flows with bounded Lagrangian angle and area ratios, and for curvature-scale limits of closed zero-Maslov rational Lagrangian flows.
\end{abstract}

\maketitle

\tableofcontents

\section{Introduction}\label{sec:intro}

Once the mean curvature flow of a closed manifold forms a singularity, then the rescalings of the flow at points with maximal curvature produce ancient solutions. Their limit behaviour as \(t \to -\infty\) can be described by their blow-downs. In a paper from 2007, Neves proved that in case of the Lagrangian mean curvature flow in \(\mathbb{C}^n\), the tangent flows at a singularity of the flow starting from an initial manifold with zero Maslov class, with bounded Lagrangian angle and whose area satisfies an upper bound of order \(R^n\) for balls of any sufficiently large radius \(R\), can only be finitely many special Lagrangian cones with finitely many Lagrangian angles independent of the rescaling sequence \cite[Theorem~A]{nev07}. More than ten years after, Lambert, Lotay, and Schulze proved the analogous statement for every blow-down of any ancient solution with bounded area ratios and Lagrangian angle of a Lagrangian manifold with zero Maslov class \cite[Theorem~3.1]{lls21}. For almost calibrated flows with uniformly bounded area ratios, they used this result to classify exact ancient solutions whose blow-down consists of two transverse planes of multiplicity one, showed that the blow-down of a Type~II blow-up is not the Harvey--Lawson cone and, in \(\mathbb{C}^2\), gave a characterization of ancient solutions whose blow-down is a plane of multiplicity two with a unique Lagrangian angle \cite[Theorems~1.1--1.3]{lls21}.

In the present work, we study these kinds of problems for the Legendrian mean curvature flow in the Heisenberg group \(\Hn\), which appears as the model for the analysis of contact blow-up from \cite{ChangWuZhang2026ContactBlowup}. We recently derived a monotonicity formula localized in the Reeb direction \cite{PaperI}, a Legendrian local regularity result \cite{Regularity} and a characterization of two-plane tangent flows \cite{TwoPlane}. A Legendrian flow contains more information than the projection to \(\mathbb{C}^n\). Indeed, a Legendrian flow has a real-valued Legendrian angle function together with a real-valued height function. Nevertheless, the projection of an ancient solution does not have to be proper. Hence, even in the blow-down procedure, some mass can escape in the Reeb direction, while still being counted by the projected measures. In what follows, we characterize this problem and classify blow-downs using the height functions.

We consider ancient solutions in the sense of Definition~\ref{def:ancient}, i.e.,
smooth families of Legendrian immersions $F\colon\Sigma\times(-\infty,0)\to\Hn$ of a possibly
non-compact and non-connected manifold $\Sigma$ with a bounded real Legendrian angle
$\theta$ satisfying $H=\overline\Phi\nabla\theta$, $\partial_tF=H-2\theta\overline\xi$ and $(\partial_t-\Delta)\theta=0$.
These solutions are proper in the spacetime, and their area over every horizontal ball of
radius $R$ is at most $D_0R^n$, at every centre and time, counting all heights together. We work in the $(w,z)\in\C^n\times\R$
coordinates on $\Hn$. Blow-downs $F^i$ are defined as rescalings by the contact dilations
with factors $\lambda_i\to0$
(Definition~\ref{def:blowdown}). We denote the area measure of $F^i_s$ by $\mu^i_s$,
and the projection to $\C^n$ by $\pi$. \emph{Transverse blow-downs} are limits along a sequence of
$\pi_\#\mu^i_s$ measures at some fixed time $s<0$. For $F$ we define its transverse
entropy $\Theta^\perp_{-\infty}$ (using projected measures at any heights) and contact
entropy $\Theta_{-\infty}\le\Theta^\perp_{-\infty}$ (using the height-localized kernel of
\cite{PaperI})
(Definition~\ref{def:entropy}).

\subsection{Blow-downs and vertical tightness}
\begin{mainthm}\label{thm:A}
Assume $(F,\theta)$ is an ancient solution and $\lambda_i\to0$.
\begin{enumerate}[(i)]
\item By considering a subsequence, there exist angles $\bar\theta_1<\dots<\bar\theta_N$ and non-zero stationary integral Lagrangian cones $C_1,\dots,C_N$ in $\C^n$ satisfying the property that, for each $s<0$, the measures $\mu^i_s$ converge to the sum of the measures of the cones $C_j$ lifted to the heights $4|s|\bar\theta_j$. Also, the joint measures of positions and angles converge as well in the sense that the angle $\bar\theta_j$ appears at the $j$-th lifted cone. Here, $N$, the angles and the vertex densities of these cones are determined uniquely by $F$, while the contact entropy is equal to the sum of these vertex densities.
\item The following are equivalent: (a) the contact and transverse entropies coincide; (b) for every $\lambda_i\to0$, $R>0$ and compact interval $J\subset(-\infty,0)$,
\[
\lim_{Z\to\infty}\limsup_{i\to\infty}\sup_{s\in J}\mu^i_s\big(\{|w|\le R,\ |z|\ge
Z\}\big)=0 ;
\]
(c) the condition in (b) holds for one sequence and one time $s$ in place of $J$.
\end{enumerate}
\end{mainthm}

The first assertion is the result of Theorem~\ref{thm:structure} whereas the second follows from Proposition~\ref{prop:vt}; this also gives the estimate on the escaping mass along the Reeb vector field over compact time intervals. Solutions verifying those properties are called vertically tight (Definition~\ref{def:vt}). Finiteness and sequence independence of the collection of angles for zero-Maslov ancient Lagrangians is done in the zero-Maslov Lagrangians case \cite[Theorem~3.1]{lls21}. 
Heights associated to the cones, and the estimate between two kinds of entropy have to do with the Reeb vector field that is not seen by the projection.

Contact entropy is at least $1$, and equals $1$ if and only if the solution is a Legendrian plane evolving along the Reeb direction (Theorem~\ref{thm:entropy-one}). Using the gap theorem \cite[Theorem~5.7]{Regularity}, a consequence of the local regularity theorem there, we obtain that contact entropy is strictly larger than $1+\bar\eps$ in other cases, where the constant $\bar\eps>0$ only depends on $n$, on $C_\theta$ as well as on the parameter of the kernel fixed in Section~\ref{subsec:kernels} (Corollary~\ref{cor:gap}).

\subsection{Two transverse planes}
If $P \subset \C^n$ is a Lagrangian subspace, we let $|P|$ be its area measure for the metric $g_0$ from Section~\ref{subsec:model}.

\begin{mainthm}\label{thm:B}
Let us assume now that $n\ge2$, that $(F,\theta)$ is an ancient solution, and that $P_1$ and $P_2$ are Lagrangian subspaces of $\C^n$ with $P_1\cap P_2=\{0\}$. Assume also that, for some sequence $\lambda_i\to0$ and for some time $s_0<0$, the measures $\pi_\#\mu^i_{s_0}$ converge weakly to $|P_1|+|P_2|$. Then $\Theta_{-\infty}=\Theta^\perp_{-\infty}=2$, and one of the following alternatives occurs.
\begin{enumerate}[(a)]
\item $\Sigma$ has two components. There exist $\hat w\in\C^n$ and $\theta_1,\theta_2\in\R$ such that, for every $t<0$, $F_t$ maps these components diffeomorphically onto Legendrian planes over $\hat w+P_1$ and $\hat w+P_2$; the $k$-th plane has the Legendrian angle $\theta_k$ and moves in the Reeb direction with the velocity $-4\theta_k\,\partial_z$.
\item $\Sigma$ is connected, $\theta$ is constant, and $F_{-1}$ is a Legendrian lift of a submanifold of $\C^n$ which, up to a rigid motion of $\C^n$, is a Lawlor neck \cite[Example~2.24]{lls21}; in this case $F$ moves the lift in the Reeb direction.
\end{enumerate}
\end{mainthm}

This is Theorem~\ref{thm:retention} together with Corollary~\ref{cor:two-planes}. First, no mass escapes: the projected measures at one time along one sequence force both entropies to equal $2$, and along a subsequence the joint measures of the flow concentrate, on each of the two planes, at one Legendrian angle (Theorem~\ref{thm:retention}). If the two angles are equal, then the flow is static up to a vertical translation (Proposition~\ref{prop:single}) and its projection is proper (Lemma~\ref{lem:proj-proper}). If moreover $\Sigma$ is connected, then the projection is an embedding onto an exact special Lagrangian. The uniqueness of the Lawlor necks for $n\ge3$ is due to Imagi, Joyce and Oliveira dos Santos \cite{ijods16}, and for $n=2$ it follows from the description of the special Lagrangians in $\C^2$ as complex curves \cite[Example~2.24 and Remark~5.4]{lls21}. This uniqueness gives (b) in the form of \cite[Theorem~5.3]{lls21}
(Theorem~\ref{thm:equal-angles}).

If the angles are not the same, then the heights split the two sheets apart across the plane
intersection and the local regularity theorem from \cite{Regularity} holds on each (Theorem~\ref{thm:distinct-angles}). For a closed flow, at its first singular time, the analogous
result for a tangent flow that consists of two planes with different angles is
\cite[Theorems~3.14 and~3.25]{TwoPlane}.

\subsection{The Harvey--Lawson cone and a plane of multiplicity two}
Let \(F\) be a solution of the Legendrian mean curvature flow of a closed manifold in a compact \(\eta\)-Einstein Sasakian manifold, with exact mean curvature form, on its maximal time interval \([0,T)\) with \(T<\infty\). Rescaling at points of maximal curvature gives, after passing to a subsequence, an ancient solution in the sense above, defined up to the time \(0\), whose second fundamental form is bounded by \(1\) and has norm \(1\) at a point at the time \(0\) (Theorem~\ref{thm:limit}).

No assumption is made on the type of the singularity. For rescalings at a fixed point of a Type~I singularity, the corresponding compactness is \cite[Lemma~4.9 and Section~4.6]{ChangWuZhang2026ContactBlowup}.

Recall that \(C_{\mathrm{HL}}\subset\C^3\) is the Harvey--Lawson cone over a flat torus \cite[Chapter~III.3.A]{hl82} (Section~\ref{subsec:hl}); in Theorems~\ref{thm:C} and~\ref{thm:D} we read the projection in the coordinates \(\zeta\) of Section~\ref{subsec:lift}, in which \(g_0=|d\zeta|^2\). Consequently, a transverse blow-down is there a limit of the measures \((\pi_\zeta)_\#\mu^i_s\).

\begin{mainthm}\label{thm:C}
Assume \(n=3\). No ancient solution has a transverse blow-down which is the image of \(C_{\mathrm{HL}}\) under an element of \(U(3)\), with multiplicity one. This applies in particular to the limits at the curvature scale described above.
\end{mainthm}

This statement is presented as Theorem~\ref{thm:no-hl} and Corollary~\ref{cor:no-hl-limit}. For almost calibrated flows with uniformly bounded area ratios in Calabi--Yau $3$-folds, it is shown by Lambert, Lotay and Schulze that this cone is not the blow-down of a Type~II blow-up \cite[Theorem~1.2]{lls21}. Afterwards, Li and Sz\'ekelyhidi showed that the cone, with multiplicity one, is not a tangent flow at a first singularity of an exact flow in $\C^3$ with bounded Lagrangian angle and area ratios \cite[Corollary~4]{LiSz24}; there they assume that some tangent flow is an integrable special Lagrangian cone of multiplicity one with a smooth link \cite[Section~1.2]{LiSz24}. Theorem~\ref{thm:C} concerns blow-downs of ancient solutions in the Heisenberg group, and the projection is not assumed to be proper.

In the proof we first show that multiplicity one forces a single angle, so that the flow is static up to a vertical translation (Lemma~\ref{lem:one-cone}), and that the projection is an embedded exact special Lagrangian. It belongs to the class of \cite[Section~4]{imagi17}; for its rate of convergence to the cone we include a direct proof of the Jacobi integrability required in \cite[Theorem~5.1]{lls21} (Lemma~\ref{lem:hl-jacobi}). As in \cite{lls21}, the proof then ends with the classification of the special Lagrangians asymptotic to the cone, due to Imagi \cite[Theorem~4.1]{imagi17}, and none of the smooth ones is exact.

For $\kappa\in\C\setminus\{0\}$ let $L(\kappa)\subset\C^2$ be the special Lagrangian of Example~\ref{ex:slag}, one of the examples of \cite[Example~2.23]{lls21}.

\begin{mainthm}\label{thm:D}
Let \(n=2\), let \((F,\theta)\) be an ancient solution, and suppose that for some sequence \(\lambda_i\to0\) and some \(s_0<0\) the transverse blow-down is a Lagrangian plane \(P\) with multiplicity two, along which the Legendrian angles converge to a single value \(\bar\theta\). Then \(\theta\equiv\bar\theta\), the flow moves in the Reeb direction with the velocity \(-4\bar\theta\,\partial_z\), and either \(\Sigma\) has two components which \(F_t\) maps diffeomorphically onto Legendrian planes over affine planes parallel to \(P\), which may coincide, or \(\Sigma\) is connected and \(F_t\) is a Legendrian lift of \(A(L(\kappa))+b\) for some \(A\in U(2)\), \(b\in\C^2\) and \(\kappa\in\C\setminus\{0\}\).
\end{mainthm}

This is Theorem~\ref{thm:double}. Assumption on the angles is given by convergence
\eqref{eq:double} of joint measures of the projections and angles. The examples and
discussion of special Lagrangians in $\C^2$ as algebraic curves after hyperk\"ahler rotation
are given in \cite[Example~2.23, Section~6]{lls21}. Here we account for parametrization as two
components of $\Sigma$ may have the same projection. We cannot remove the assumption on a
single angle. The plane of multiplicity two is a transverse blow-down of the lift of the
product of the grim reaper with a line, and it has two angles (Remark~\ref{rem:grim}; cf.\
\cite[Remark~4.6]{lls21}).

\subsection{Lagrangian mean curvature flow}
An exact Lagrangian ancient solution $\phi$ on $\C^n$ can be lifted to an ancient solution
in $\Hn$ with twice Liouville primitive as its height provided that it has zero Maslov
class with bounded Lagrangian angle and it is proper in spacetime with bounded area ratios
(Proposition~\ref{prop:lift}, (L1)--(L4)). The evolution of primitive is given by
\cite[Lemma~2.21]{lls21}. Theorems~\ref{thm:B}, \ref{thm:C} and \ref{thm:D} provide
results on the flows (Corollaries~\ref{cor:lagrangian}, \ref{cor:lag-hl} and~\ref{cor:lag-double}).
In particular, if $n\ge2$ and for some time at some sequence we have convergence of
rescaled area measures of $\phi$ to those for two transverse Lagrangian planes, then $\phi$
is static and it is either a pair of affine planes, or it is a Lawlor neck (up to rigid
motion).

The result of Lambert--Lotay--Schulze on such a flow for different Lagrangian angles is that it
is a static union of planes \cite[Proposition~4.1]{lls21}. In case $n>2$, they require the
uniform almost calibrated condition \cite[(3.6)]{lls21} and they use this to obtain an
isoperimetric inequality \cite[Lemma~3.6]{lls21}. For different angles Corollary~\ref{cor:lagrangian}
gives the result that it is a static pair of planes for any $n\ge2$ if conditions (L1)--(L4)
hold (including the spacetime properness L3) and we do not require the uniform almost
calibrated condition. The same dichotomy for equal angles and for $n=2$ is also given by the
results in \cite{lls21} (see explanation after Corollary~\ref{cor:lagrangian}).

In Section~\ref{subsec:lag-limits} we apply the Lagrangian mean curvature flow to a closed,
zero-Maslov and rational manifold in $\C^n$ and rescale the flow at the points of maximal
curvature, using the blow-up sequences of \cite[Definition~2.12]{lls21}. The limits of these
flows have the properties (L1)--(L4) and do not lose any sheets in the limit (Lemma~\ref{lem:lag-limit}). In dimension $n=3$, they do not admit a
Harvey--Lawson cone of multiplicity one as blow-down. If $n=2$, a blow-down of multiplicity
two being a plane with one angle forces the limit to be $A(L(\kappa))+b$. In any dimension
$n\ge2$, a blow-down being two transverse planes of multiplicity one forces the limit to be,
up to a rigid motion, a Lawlor neck (Corollary~\ref{cor:lag-limit}). Note that closed Lagrangian immersions in
$\C^n$ cannot be almost calibrated
\cite[Remark~4.18(2)]{TwoPlane}, so the results on almost calibrated flows of
\cite{lls21} are not directly applicable to our flows.

For a zero-Maslov rational flow in a compact Calabi--Yau surface, if one of the tangent flows
of the flow at a singular point at the first singular time is given by two transverse planes
of multiplicity one, Lotay, Schulze and Sz\'ekelyhidi describe the flow near the singularity,
namely as the desingularization of the two planes by a shrinking Lawlor neck \cite[Theorems~1.1 and~8.3 and
\S9]{LSS22neck}. Later for exact flows in $\C^n$, when the Lagrangian angle and the area
ratios are uniformly bounded and if the flow has such a tangent flow at a singular point, the
two planes being special Lagrangian with the same phase, Li and Sz\'ekelyhidi find a Lawlor
neck for the flow along a Type~II blow-up sequence at the scale where the Gaussian area
decays \cite[Theorem~3 and
Section~1.2]{LiSz24}. The assumption in Corollary~\ref{cor:lag-limit} refers to the blow-down of the limit at the scale of curvature.

Lawlor necks do occur as models of singularities. Stolarski and Su construct non-compact, exact, almost calibrated flows in $\C^n$, $n\ge3$, with a finite-time singularity at which the supremum of the norm of the second fundamental form blows up like $(T-t)^{-K/2}$, for any integer $K\ge2$ ($K\le4$ when $n=3$); for an action of $SO(n)$ the tangent flow is a transverse pair of planes and the rescaled flows converge to a Lawlor neck \cite[Theorem~1.1 and Remark~1]{StSu26}. Our results describe ancient solutions and limits at the curvature scale, and give no information on the formation of singularities or on their rates.

\subsection{Organization}
The paper is set up as follows. Sections~\ref{sec:ancient} and~\ref{sec:blowdown}
are used everywhere. Section~\ref{sec:ancient} sets up the conventions, introduces the
ancient solutions and the blow-downs of them, and lifts exact Lagrangian ancient solutions
and provides examples. Section~\ref{sec:blowdown} contains the monotonicity formulae and
the two entropies and the proof of Theorem~\ref{thm:A}. Section~\ref{sec:rigidity} deals
with one angle (and contact entropy one) and Section~\ref{sec:twoplanes} applies these
results to prove Theorem~\ref{thm:B} and its Lagrangian counterpart. Section~\ref{sec:limits}
starts with the construction of the curvature scale limits (Section~\ref{subsec:limit-flow}
uses among all previous only Sections~\ref{sec:ancient} and~\ref{sec:blowdown}) and
continues with the proof of Theorems~\ref{thm:C} and~\ref{thm:D} and the results for closed
Lagrangian flows, which also use Sections~\ref{sec:rigidity}
and~\ref{sec:twoplanes}.
\section{Ancient solutions in the Heisenberg group}\label{sec:ancient}

An ancient solution is defined for all negative times. Its behaviour as $t\to-\infty$ is seen through its blow-downs, the rescalings by the contact dilations with factors tending to zero. In this section we fix the conventions and the class of flows for which this analysis can be carried out. The model and its identities are those of \cite[Sections~2.1 and~3.1]{PaperI}, which follow \cite[\S2.4]{ChangWuZhang2026ContactBlowup}. Three points are added here. First, an ancient solution need not be a flow of a closed manifold, and the monotonicity formulae of Section~\ref{sec:blowdown} need a substitute for compactness. We assume properness on compact time intervals and an area bound at every centre and every scale (Definition~\ref{def:ancient}). From the area bound we obtain bounds for the Gaussian integrals which do not depend on the time, and bounds for their tails at the parabolic scale (Lemma~\ref{lem:tails}). Second, we record the symmetries of the class (Lemma~\ref{lem:symmetries}). The contact dilations among them define the blow-downs (Definition~\ref{def:blowdown}), and the scaling identities of Lemma~\ref{lem:scaling} turn statements about the blow-downs into statements about the original flow at large negative times. Third, exact Lagrangian ancient solutions of $\C^n$ with a bounded Lagrangian angle which are proper in spacetime and have bounded area ratios lift to ancient solutions (Proposition~\ref{prop:lift}, conditions (L1)--(L4)). This relates our blow-downs to those of \cite{lls21} and gives examples (Section~\ref{subsec:examples}), translators among them (Section~\ref{subsec:translators}).

For the simplest ancient solutions one has the self-similar solutions.
The self-similar solutions with respect to the contact dilations are the Legendrian self-shrinkers in 
\cite{cqz} (cf.~\cite[Definition~1.1]{cwzz}) and the self-similar ones which are left translations are the 
translating solitons in \cite{cqz26} (see below Lemma~\ref{lem:symmetries}).
The rigidity theorems
\cite[Theorem~A]{cqz} and 
\cite[Theorems~A and~B]{cqz26}
are about complete solitons, which are, properly immersed if it is a self-shrinker, satisfying hypotheses
about the Legendrian angle and the second fundamental form for the translating solitons.
From \cite[Corollary~1.2]{ChangWuZhang2026ContactBlowup} we see that the rigidity theorem for the 
self-shrinkers
\cite[Theorem~A]{cqz} gives the tangent flows at a Type~I singularity under the hypotheses of 
\cite[Theorem~1.1]{ChangWuZhang2026ContactBlowup}.
For ancient solutions this rigidity theorem enters through the equality case of the
monotonicity
formula
(Corollary~\ref{cor:equality}). We keep track of the additive constants for the 
Legendrian
angle, component-wise.

\subsection{The model}\label{subsec:model}
We follow the notations of \cite[Section~2.1]{PaperI} and
\cite[\S2.4]{ChangWuZhang2026ContactBlowup}, which are compatible with those of
\cite[Section~2]{cqz}. Our contact metric structure is the same as that in \cite[Section~2]{cwzz}, but the
Legendrian angle and flow equation are normalized by a different sign and different
constants. We have structure $(\overline\eta,\overline\xi,\overline\Phi,\overline g)$ on Heisenberg group $\Hn$ which in coordinates
$(w,z)\in\C^n\times\R$, $w=(x,y)$, reads as
\begin{gather*}
\overline\eta=\tfrac12dz+\overline\beta,\qquad
\overline\beta=-\tfrac14\sum_j(y_j\,dx_j-x_j\,dy_j),\qquad \overline\xi=2\partial_z,\\
\overline g=g_0+\overline\eta\otimes\overline\eta,\qquad
g_0:=\tfrac14\sum_j(dx_j^2+dy_j^2),
\end{gather*}
and $d\overline\eta(U,W)=2\overline g(U,\overline\Phi W)$. We denote the Euclidean
norm of $w\in\C^n=\R^{2n}$ by $|w|$ so the $g_0$-distance from $w$ to $0$ is $|w|/2$. A vector
is said to be horizontal if it belongs to $\overline\cD:=\ker\overline\eta$. We have
Riemannian submersion $\pi(w,z)=w$ from $(\Hn,\overline g)$ onto $(\C^n,g_0)$ with
fibres as Reeb orbits. It is an isometry of $\overline\cD$ onto $T\C^n$ in each point.
And $d\overline\eta=\pi^*\omega_0$, where $\omega_0:=\frac12\sum_jdx_j\wedge dy_j$. Also
$\overline\beta=\frac12\iota_{\fr}\omega_0$, where $\fr=\sum_j(x_j\partial_{x_j}+y_j\partial_{y_j})$ is Euler field of $\C^n$.

The left translations
\[
\ell_{(a,b,c)}(x,y,z)=\big(x+a,\ y+b,\ z+c+\tfrac12(b\cdot x-a\cdot y)\big)
\]
which keep $\overline\eta$,
$\overline\xi$, $\overline\Phi$ and $\overline g$
\cite[Section~2.1]{PaperI}.
Also the vertical translations
$\tau_b:=\ell_{(0,0,b)}$, $\tau_b(w,z)=(w,z+b)$
keep them.
Now $U(n)$ is the group of linear maps on $\C^n$ which keep $g_0$, $\omega_0$.
Then these maps also keep the Euler field. So they keep $\overline\beta$. Also
$\hat U(w,z):=(Uw,z)$ keeps $\overline\eta$, $\overline\xi$, $\overline g$.
Because $\overline\Phi$ is defined by $\overline\eta$,
$\overline g$ via the $d\overline\eta$ identity, $\hat U$ also preserves $\overline\Phi$.

The contact dilations $\delta_\lambda(w,z)=(\lambda w,\lambda^2z)$, $\lambda>0$
satisfy
\[
\delta_\lambda^*\overline\eta=\lambda^2\overline\eta,\qquad
(\delta_\lambda)_*\overline\xi=\lambda^2\overline\xi .
\]
They send horizontal vectors to horizontal vectors. The length gets multiplied by $\lambda$
because $\pi\circ\delta_\lambda=\lambda\pi$. $\overline\Phi$ on the horizontal vectors
via $\pi$ corresponds to the $\C^n$ complex structure $J_0$. $J_0\partial_{x_j}=-\partial_{y_j}$,
$J_0\partial_{y_j}=\partial_{x_j}$
\cite[Section~2.1]{PaperI}.
Therefore $(\delta_\lambda)_*$
commutes with $\overline\Phi$ on horizontal vectors.

The horizontal potential function is \(f=|w|^2/16\). If \(X^{\cH}\) stands for the horizontal lift of \(\fr\), then
\[
\overline\nabla f=\tfrac12X^{\cH},\qquad |\overline\nabla f|^2=f
\]
by \cite[Lemma~3.1(a)]{PaperI}. This potential is the function \(f\) in \cite[(4.3)]{cqz} and \cite[(2.5)]{ChangWuZhang2026ContactBlowup}. Since \(\pi_*(\delta_\lambda)_*X^{\cH}=\lambda\fr=\fr\circ\lambda\), it means that \((\delta_\lambda)_*X^{\cH}=X^{\cH}\circ\delta_\lambda\). Suppose that \(\hat y=(\hat a,\hat b,\hat c)\in\Hn\) is a centre. Set \(\hat w:=(\hat a,\hat b)\), \(f_{\hat y}:=f\circ\ell_{\hat y}^{-1}\), and \(z_{\hat y}:=z\circ\ell_{\hat y}^{-1}\). From the definition of \(\ell_{\hat y}\) one finds
\begin{equation}\label{eq:centred}
f_{\hat y}(w,z)=\tfrac1{16}|w-\hat w|^2,\qquad
z_{\hat y}(w,z)=z-\hat c-\tfrac12(\hat b\cdot x-\hat a\cdot y).
\end{equation}

Given an immersion of a manifold into \(\Hn\), the symbols \(\nabla\), \(\Delta\), and \(\perp\) stand for its induced structure. Let \(B(U,W)=(\overline\nabla_UW)^\perp\) be its second fundamental form and \(H=\tr B\) be its mean curvature vector. As before, by \(\overline\nabla\) we understand ambient derivatives with respect to \(\overline g\). An immersion \(G\) is called Legendrian if \(G^*\overline\eta=0\). Hence, its tangent planes are horizontal and isotropic with respect to \(d\overline\eta\). Thus, \(\pi\circ G\) becomes a Lagrangian immersion into the symplectic space \((\C^n,\omega_0)\) and has the same induced metric as \(G\). The mean curvature vector of a Legendrian immersion is horizontal because, for tangent vectors \(U,W\), we have \(\overline\nabla_U\overline\xi=-\overline\Phi U\) \cite[Section~2.1]{PaperI}, so that
\[
\overline g\big(B(U,W),\overline\xi\big)=-\overline g(W,\overline\nabla_U\overline\xi)
=\overline g(W,\overline\Phi U)=\tfrac12\,d\overline\eta(W,U)=0 .
\]
Also, \(\pi_*H\) is the mean curvature vector of \(\pi\circ G\) in \((\C^n,g_0)\), by \cite[Lemma~2.3]{ChangWuZhang2026ContactBlowup}. In the notation of \cite[\S2.4]{ChangWuZhang2026ContactBlowup}, the lemma applies to the model whose Reeb flow is a free and proper \(\R\)-action on it with leaf space \((\C^n,g_0)\).

Let \(P\subset\C^n\) be an \(n\)-dimensional linear subspace. Denote \(|P|=\cH^n_{g_0}\llcorner P\). For any Radon measure \(m\) on \(\C^n\) and \(\bar z\in\R\), we denote \(m\times\delta_{\bar z}\) the push-forward of \(m\) under the map \(w\mapsto(w,\bar z)\). For \(s<0\), define
\[
\rho_s(w):=(4\pi|s|)^{-n/2}e^{-|w|^2/(16|s|)} .
\]
Then \(\int\rho_s\,d|P|=1\) for any such \(P\) \cite[Example~3.3]{PaperI}.

\subsection{Ancient solutions}\label{subsec:ancient}
For an immersion \(G\) of a manifold \(\Sigma\) we write \(\mu_G\) for its area measure on \(\Sigma\), for the induced metric.

\begin{definition}\label{def:ancient}
Let $n\ge1$, and let $\Sigma$ be a non-empty $n$-manifold without boundary, which need not be
compact or connected. An \emph{ancient solution} is a smooth family of Legendrian immersions
$F\colon\Sigma\times(-\infty,0)\to\Hn$, together with a smooth function
$\theta\colon\Sigma\times(-\infty,0)\to\R$, such that, with $\mu_t:=\mu_{F_t}$ and constants
$C_\theta$, $D_0$:
\begin{enumerate}
\item[(H1)] $H=\overline\Phi\nabla\theta$, $\partial_tF=H-2\theta\overline\xi$ and
$(\partial_t-\Delta)\theta=0$, and $|\theta|\le C_\theta$;
\item[(H2)] for all $t_1<t_2<0$ the map $(x,t)\mapsto(F(x,t),t)$ is proper on $\Sigma\times[t_1,t_2]$;
\item[(H3)] $\mu_t\big(F_t^{-1}\{|w-w_0|<R\}\big)\le D_0R^n$ for all $w_0\in\C^n$, $R>0$ and
$t<0$.
\end{enumerate}
Constants $C_\theta$ and $D_0$ are called the constants of that ancient solution.
The function $\theta$ is its Legendrian angle.
\end{definition}

As far as the equations (H1) are concerned, those are the Legendrian mean curvature flow
\cite[(1.1)]{ChangWuZhang2026ContactBlowup}, for the model \cite[(3.2)]{PaperI}, in normal
parametrization. As for $\theta$, this is given by $F$. Namely, $\overline\eta(\overline\xi)=1$,
$H$ is horizontal, then from (H1) we obtain $\theta=-\frac12\overline\eta(\partial_tF)$.
$\partial_tF$ is normal. $\overline g(H,\overline\xi)=0$. So $\partial_t\,d\mu_t=-|H|^2d\mu_t$.

The real-valued primitive of mean curvature form (normalized by its
heat equation),
$\theta$, is called Legendrian angle. For an oriented connected Legendrian
immersion, the Legendrian angle, $\theta^{\rm cqz}$ of \cite[(2.14)]{cqz}, is defined by the
holomorphic volume form, mod $2\pi$. The local branches of
$\theta^{\rm cqz}$ have
$H=\overline\Phi\nabla\theta^{\rm cqz}$
\cite[(2.15)]{cqz}. So $\theta-\theta^{\rm cqz}$ is locally constant. On different
components of
$\Sigma$ these constants can be different
\cite[Remark~4.10]{ChangWuZhang2026ContactBlowup}. Vertical translation plus a shift of $\theta$
by $c\in\R$ changes these constants by $c$ on each component (Lemma~\ref{lem:symmetries}(b)).
Now, for more than one component of $\Sigma$ the same transformation for only one
component (with no change in the flow on the other components), changes the constant on
this component. It gives again an ancient solution, with constants $C_\theta+|c|$ and $D_0$.
Restrictions to that component and to the non-empty complement are ancient solutions.
(Remark~\ref{rem:hypotheses}(c)) These (piece)s are open and closed in $\Sigma$. So the
map in (H2) is still proper ($\pi\circ\tau_b=\pi$).

\begin{remark}\label{rem:hypotheses}
(a) The immersion $F_t$ is proper for all $t<0$ (by (H2)) and so the induced metric is complete 
(as $F_t$ does not increase distances and $(\Hn,\overline g)$ is complete).
For a compact set $K\subset\Hn$ we have that $F_t^{-1}(K)$ is compact and
$(F_t)_\#\mu_t$ is (with multiplicity) a Radon measure on $\Hn$.

(b) For all the centres $w_0$ and scales we require that (H3) is satisfied.
That is to say we count all the points of $\Sigma$ on the horizontal ball for all the heights.
As $R\downarrow r$ we have
the same upper bound for the closed balls 
$\mu_t\big(F_t^{-1}\{|w-w_0|\le r\}\big)\le D_0r^n$.

(c) A restriction of an ancient solution to a non-empty union of connected components of
$\Sigma$
is an ancient solution with the same constants (H1) is a local property, the proper map remains proper on closed subsets and (H3) is preserved on subsets.
\end{remark}

\subsection{Symmetries and rescalings}\label{subsec:symmetries}
Ancient solutions form an invariant class with respect to automorphisms and contact dilations in the considered model. In turn, vertical translations are important due to the possibility of adding a constant to the Legendrian angle.

\begin{lemma}\label{lem:symmetries} Suppose $(F,\theta)$ is an ancient solution with constants $C_\theta$, $D_0$.
\begin{enumerate}[(a)]
\item Let $q\in\Hn$ and $U\in U(n)$. Then the pairs $(\ell_q\circ F,\theta)$ and
$(\hat U\circ F,\theta)$ are ancient solutions with constants $C_\theta$, $D_0$.
\item Let $c\in\R$. Then the pair $\big(\tau_{-4ct}\circ F_t,\ \theta+c\big)$ is an ancient
solution with constants $C_\theta+|c|$, $D_0$.
\item Let $\lambda>0$. Define
\[
F^\lambda(x,s):=\delta_\lambda\big(F(x,\lambda^{-2}s)\big),\qquad
\theta^\lambda(x,s):=\theta(x,\lambda^{-2}s),\qquad s<0 .
\]
Then the pair $(F^\lambda,\theta^\lambda)$ is an ancient solution with constants $C_\theta$, $D_0$. At points $(x,s)$, $(x,t)$ where $t=\lambda^{-2}s$ we have
\[
\mu_{F^\lambda_s}=\lambda^n\mu_t,\qquad H^\lambda=\lambda^{-2}(\delta_\lambda)_*H,\qquad
(\overline\nabla f)^\perp\big|_{F^\lambda_s}=(\delta_\lambda)_*\big((\overline\nabla
f)^\perp\big|_{F_t}\big),
\]
where $H^\lambda$ is the mean curvature vector for $F^\lambda_s$ and $\perp$ on both sides is taken with respect to the respective immersion. In fact, for any Legendrian immersion $G$, we have that $\mu_{\delta_\lambda\circ G}=\lambda^n\mu_G$, $H_{\delta_\lambda\circ
G}=\lambda^{-2}(\delta_\lambda)_*H_G$ and $(\overline\nabla
f)^\perp|_{\delta_\lambda\circ G}=(\delta_\lambda)_*\big((\overline\nabla f)^\perp|_G\big)$.
\end{enumerate}
\end{lemma}

\begin{proof}
(a) The maps $\ell_q$ and $\hat U$ respect the structure of the model (Section~\ref{subsec:model}),
so they send Legendrian immersions into Legendrian immersions with the same induced metric and they send $H$, $\nabla\theta$ and $\overline\xi$ to the corresponding quantities on the
image. So (H1) is satisfied. The fact that they are diffeomorphisms implies (H2). To prove (H3) we may write $q=(\hat w_q,c)$. We see that $w\circ\ell_q=w+\hat w_q$ and $w\circ\hat U=Uw$.
Also, $U$ respects the Euclidean norm. So
\begin{gather*}
(\ell_q\circ F_t)^{-1}\{|w-w_0|<R\}=F_t^{-1}\{|w-(w_0-\hat w_q)|<R\},\\
(\hat U\circ F_t)^{-1}\{|w-w_0|<R\}=F_t^{-1}\{|w-U^{-1}w_0|<R\},
\end{gather*}
Therefore (H3) for $F$ at centres $w_0-\hat w_q$ and $U^{-1}w_0$ implies the statement.

(b) We define $G_t:=\tau_{-4ct}\circ F_t$. The map $\tau_b$ respects the structure, so $G_t$ is a
Legendrian immersion with the same induced metric as $F_t$ and mean curvature vector
$(\tau_{-4ct})_*H$. Note that $\overline\xi=2\partial_z$. So
\[
\partial_tG=(\tau_{-4ct})_*\partial_tF-4c\,\partial_z=(\tau_{-4ct})_*H-2(\theta
+c)\overline\xi
.
\]
Also $\nabla(\theta+c)=\nabla\theta$ and $(\partial_t-\Delta)(\theta+c)=0$. In addition,
$|\theta+c|\le C_\theta+|c|$. The map $(x,t)\mapsto(G(x,t),t)$ is the composition of
$(x,t)\mapsto(F(x,t),t)$ with the diffeomorphism $(p,t)\mapsto(\tau_{-4ct}(p),t)$ on $\Hn\times\R$,
so (H2) is satisfied. Finally (H3) follows from $\pi\circ\tau_b=\pi$.

(c) Let $G$ be a Legendrian immersion. As $\delta_\lambda^*\overline\eta
=\lambda^2\overline\eta$ we have that $\delta_\lambda\circ G$ is Legendrian. As the tangent
vectors to $\delta_\lambda\circ G$ are horizontal and $\delta_\lambda$ dilates by $\lambda$ the
length of horizontal vectors we have that the induced metric on $\delta_\lambda\circ G$ is
$\lambda^2$ the metric on $G$ and
$\mu_{\delta_\lambda\circ G}=\lambda^n\mu_G$. Also, $\pi\circ\delta_\lambda\circ
G=\lambda\,(\pi\circ G)$. Also a dilation of $(\C^n,g_0)$ by $\lambda$ multiplies by
$\lambda^{-1}$ the mean curvature vector of an immersion. The mean curvature vector of a
Legendrian immersion is horizontal by Section~\ref{subsec:model} and it projects to the mean
curvature vector of the projection. As $(\delta_\lambda)_*$ sends horizontal vectors to
horizontal vectors and $\pi_*(\delta_\lambda)_*=\lambda\pi_*$ we have that $H_{\delta_\lambda\circ
G}$ and $\lambda^{-2}(\delta_\lambda)_*H_G$ are both horizontal and project to
$\lambda^{-1}\pi_*H_G$. As $\pi_*$ is injective on horizontal vectors we have
$H_{\delta_\lambda\circ G}=\lambda^{-2}(\delta_\lambda)_*H_G$.

Now take $G=F_t$ with $t=\lambda^{-2}s$. The metric induced by $F^\lambda_s$ is
$\lambda^2$ times the one induced by $F_t$. So $\nabla^{F^\lambda_s}\theta^\lambda_s=\lambda^{-2}
\nabla\theta_t$ and
$\Delta^{F^\lambda_s}=\lambda^{-2}\Delta$. From $(\delta_\lambda)_*$
commutes with $\overline\Phi$ on
horizontal vectors we have
\[
\overline\Phi\nabla^{F^\lambda_s}\theta^\lambda_s
=\lambda^{-2}(\delta_\lambda)_*\overline\Phi\nabla\theta_t
=\lambda^{-2}(\delta_\lambda)_*H=H^\lambda
.
\]
From $(\delta_\lambda)_*\overline\xi=\lambda^2\overline\xi$
\[
\partial_sF^\lambda=\lambda^{-2}(\delta_\lambda)_*\partial_tF
=\lambda^{-2}(\delta_\lambda)_*H-2\theta\,\lambda^{-2}(\delta_\lambda)_*\overline\xi
=H^\lambda-2\theta^\lambda\overline\xi ,
\]
$(\partial_s-\Delta^{F^\lambda_s})\theta^\lambda=\lambda^{-2}(\partial_t-\Delta)\theta=0$
Hence (H1) with the same $C_\theta$.
The map
$(x,s)\to(F^\lambda(x,s),s)$ is the composition of
$(x,s)\to(x,\lambda^{-2}s)$ and
$(x,t)\to(F(x,t),t)$ and the diffeomorphism
$(p,t)\to(\delta_\lambda(p),\lambda^2t)$. The first map
carries $\Sigma\times[s_1,s_2]$ to $\Sigma\times[\lambda^{-2}s_1,\lambda^{-2}s_2]$, thus
(H2).
For (H3) we have
\[
\mu_{F^\lambda_s}\big((F^\lambda_s)^{-1}\{|w-w_0|<R\}\big)
=\lambda^n\mu_t\big(F_t^{-1}\{|w-w_0/\lambda|<R/\lambda\}\big)\le\lambda^nD_0(R/\lambda)^n
=D_0R^n .
\]

Now, $(\delta_\lambda)_*$ carries $dF_t(T_x\Sigma)$ to $dF^\lambda_s(T_x\Sigma)$ and being a
homothety on horizontal spaces carries the horizontal orthogonal to the first plane to the
horizontal orthogonal to the second one. The normal component of a horizontal vector is its
component in this orthogonal. ($\overline\xi$ being normal and orthogonal to $\overline\cD$.)
From $(\delta_\lambda)_*X^{\cH}=X^{\cH}\circ\delta_\lambda$ we get the formula of
$(\overline\nabla f)^\perp$.
\end{proof}

The flows that are invariant, up to tangential reparametrization, under the contact dilations or under a one-parameter group of left translations are the solitons of \cite{cqz,cqz26}. A Legendrian immersion $F$ will be referred to as a \emph{Legendrian self-shrinker} (compare \cite[Definition~3.2]{cqz} and \cite[Definition~1.1]{cwzz}) if
\[
H-2\theta\,\overline\xi=-\tfrac12X^\perp ,
\]
where $X=X^{\cH}+z\overline\xi$ is the generator of the contact dilations. According to \cite[Proposition~3.3]{cqz}, this equation is equivalent to $4\theta=z$. In this setting, $F_t:=\delta_{\sqrt{-t}}\circ F_{-1}$, $t<0$, has the normal velocity $H-2\theta\,\overline\xi$, with $\theta=z/(4|t|)$, which is a caloric function; in fact, in a local normal parametrization, since $\overline\xi=2\partial_z$ and $\tr_S\overline\nabla^2 z=0$ for the tangent space $S$ \cite[Lemma~3.1(b)]{PaperI},
$(\partial_t-\Delta)z=dz(H)-4\theta-\tr_S\overline\nabla^2 z-dz(H)=-4\theta$.
As a consequence,
$(\partial_t-\Delta)\theta=-\theta/|t|+z/(4t^2)=0$.
Moreover, the tangential component of the velocity vector is horizontal and grows at most linearly with respect to intrinsic distance whenever the metric induced by $F_{-1}$ is complete. It hence generates a global reparametrization, and $F$ solves the equations of (H1) up to tangential reparametrization.

Similarly, a Legendrian immersion will be called a \emph{translating soliton} \cite[(2.8)]{cqz26} whenever $H-2\theta\,\overline\xi$ is the normal component of the generator of a one-parameter group of left translations $t\mapsto\ell_{t(a,b,c)}$. Then $t\mapsto\ell_{t(a,b,c)}\circ F_0$ has normal velocity equal to $H-2\theta\,\overline\xi$ since left translations preserve the structure and a flow preserves its generator. Whenever the metric induced by $F_0$ is complete, the tangential component of the generator being bounded means that the family $t\mapsto\ell_{t(a,b,c)}\circ F_0$ solves the equations of (H1) up to tangential reparametrization. Moreover, as observed in \cite[Remark~5]{cqz26},
$\theta=-\frac14(c+b\cdot x-a\cdot y)$
is a caloric function for a local normal parametrization. In fact, for any linear function $\ell$ on the variable $w$,
$(\partial_t-\Delta)(\ell\circ\pi\circ F_t)=d\ell(\pi_*H)-d\ell(\pi_*H)=0$.

The bound on $|\theta|$ in (H1) holds for a self-shrinker precisely if the map $F_{-1}$ is contained in a slab
$\{|z|\le4C_\theta\}$
and for a translating soliton if its image lies in a slab
$\{|c+b\cdot x-a\cdot y|\le4C_\theta\}$. Legendrian angle is denoted in conventions of \cite{cqz,cqz26} by $\theta^{\rm cqz}$. In an oriented component that fulfils $\theta^{\rm cqz}=\theta-d$, the vertical translation $\tau_{-4d}$ keeps the value of $\theta^{\rm cqz}$ and maps a self-shrinker immersion in the sense defined above onto a self-shrinker immersion in the sense of \cite[Definition~3.2]{cqz}; see also the proof of Corollary~\ref{cor:equality}. On the other hand, for translating solitons, the value of the constant $d$ influences the velocity (Section~\ref{subsec:translators}). Completeness, properness, and a one-sided bound on $\theta^{\rm cqz}$ are the hypotheses of the rigidity theorem for self-shrinkers \cite[Theorem~A]{cqz}. As $z=4\theta^{\rm cqz}$ in the normalization of \cite{cqz}, this angle condition is equivalent to inclusion in one of two half-spaces $\{z\ge c\}$ or $\{z\le c\}$, $c\in\R$ \cite[Corollary~B(i)]{cqz}. As for rigidity theorems for translating solitons, completeness, a lower bound for $\cos\theta^{\rm cqz}$, and a pinching of $|H|^2$ against $|B|^2$ \cite[Theorems~A and~B]{cqz26} are required. In \cite[Theorem~B]{cqz26}, the lower bound may be zero, and a growth condition on the reciprocal of the excess of $\cos\theta^{\rm cqz}$ over it is assumed instead. As (H1)--(H3) do not imply the pinching condition, we use these theorems only for flows which are shown to be solitons. Translators among ancient solutions are treated in Section~\ref{subsec:translators}.

\subsection{Gaussian kernels}\label{subsec:kernels}
Let \(a\in(0,\frac1{32})\) be fixed and define \(\chi(v):=e^{-av^2}\). Let \((F,\theta)\) be an ancient solution. For a centre \(X_*=(\hat y,t_*)\in\Hn\times\R\) and for \(t<\min\{t_*,0\}\), let \(\tau=t_*-t\). On \(F_t\), we consider the functions and the vector field
\[
\rho_{X_*}:=(4\pi\tau)^{-n/2}e^{-f_{\hat y}/\tau},\qquad
v_{X_*}:=\frac{z_{\hat y}-4\tau\theta}\tau,\qquad
\rho^\chi_{X_*}:=\rho_{X_*}\,\chi(v_{X_*}),\qquad
\cS_{X_*}:=H+\frac{(\overline\nabla f_{\hat y})^\perp}\tau ,
\]
see \cite[Section~3.1]{PaperI}, which includes the transverse Gaussian kernel, the normalized height, the contact Gaussian kernel, and the defect of self-similarity. As the transverse Gaussian kernel depends only on the variable \(w\), it is constant on each Reeb orbit. The factor \(\chi(v_{X_*})\) is close to one in the vicinity of points of height \(z_{\hat y}\approx4\tau\theta\), so that the contact Gaussian kernel dampens those sheets where \(|v_{X_*}|\) is big. We do not write the subscript \(X_*\) whenever possible. Note that the defect \(\cS\) is horizontal since both \(H\) and \(\overline\nabla f_{\hat y}\) are horizontal, whereas \(\overline\xi\) is normal.

We need the following properties of the function \(\chi\):
\begin{equation}\label{eq:chi}
\begin{gathered}
\chi+16\chi''=(1-32a+64a^2v^2)\chi\ \ge\ (1-32a)\chi,\qquad
v\chi'(v)=-2av^2\chi(v)\le0,\\
|\chi'|\le(2a/e)^{1/2},\qquad |v\chi'(v)|\le2/e .
\end{gathered}
\end{equation}
The first of the above identities can be found in \cite[(3.1)]{PaperI}; the other ones hold due to the maxima of \(2a|v|e^{-av^2}\) and \(2av^2e^{-av^2}\), which occur for \(av^2=\frac12\) and \(av^2=1\), respectively.

\begin{lemma}\label{lem:chi}
For $\kappa\in[\frac12,2]$ and $\eps\in\R$,
\[
\sup_{v\in\R}\big|\chi(\kappa v+\eps)-\chi(v)\big|\le(2a/e)^{1/2}|\eps|+\tfrac4e|\kappa-1| .
\]
\end{lemma}

\begin{proof}
From \eqref{eq:chi} we get that $|\chi(\kappa v+\eps)-\chi(\kappa v)|\leqslant(2a/e)^{1/2}|\eps|$. Regarding the second difference $\frac d{d\sigma}\chi(e^\sigma v)=e^\sigma v\chi'(e^\sigma v)$, which is bounded above in absolute value by $2/e$ by \eqref{eq:chi}, integrating with respect to $\sigma$ from $0$ to $\log\kappa$ we obtain $|\chi(\kappa v)-\chi(v)|\leqslant\frac 2e|\log\kappa|$. Finally, in case $\kappa\in[\frac 12,2]$ we have $|\log\kappa|\leqslant 2|\kappa-1|$.
\end{proof}

The area bound (H3) controls Gaussian integrals at all scales. Let $\omega_n$ be the volume of the unit ball in $\R^n$. Integration over sets contained in $\Hn$ such as $\{|w-\hat w|\ge r\}$ is to be interpreted as integration over their pullbacks by $F_t$.

\begin{lemma}\label{lem:tails}\leavevmode
\begin{enumerate}[(a)]
\item Let $m$ be a Radon measure on $\Hn$ and $w_0\in\C^n$ such that
$m(\{|w-w_0|<R\})\le D_0R^n$ for all $R>0$. Then for any non-increasing function
$\alpha:[0,\infty)\rightarrow[0,\infty)$ we have
\[
\int\alpha(|w-w_0|)\,dm\le\frac{D_0}{\omega_n}\int_{\R^n}\alpha(|y|)\,dy .
\]
\end{enumerate}
Let $(F,\theta)$ be an ancient solution, let $X_*=(\hat y,t_*)$ be a centre and let
us suppose that $t<\min \{ t_*,0 \}$, $\tau=t_*-t$ and $r,Z>0$. Then
\begin{enumerate}[(a)]
\setcounter{enumi}{1}
\item $\int\rho_{X_*}\,d\mu_t\le2^nD_0/\omega_n$;
\item $\int_{\{|w-\hat w|\ge r\}}\rho_{X_*}\,d\mu_t\le2^{3n/2}(D_0/\omega_n)\,
e^{-r^2/(32\tau)}$;
\item $\int_{\{|w-\hat w|\le r,\ |z_{\hat y}|\ge Z\}}\rho^\chi_{X_*}\,d\mu_t
\le(4\pi\tau)^{-n/2}D_0r^n\,e^{-a(Z/\tau-4C_\theta)_+^2}$.
\end{enumerate}
\end{lemma}

\begin{proof}
(a) By the layer-cake formula, \(\int\alpha(|w-w_0|)\,dm=\int_0^\infty m(\{\alpha(|w-w_0|)>\sigma\})\,d\sigma\).
For every \(\sigma>0\), since \(\alpha\) is non-increasing, the set \(\{r\ge0:\alpha(r)>\sigma\}\) is an interval with left endpoint \(0\) and with the length equal to \(r_\sigma\in[0,\infty]\). For \(r_\sigma<\infty\) the application of the bound for \(m\) for balls of radius \(R\downarrow r_\sigma\) results in \(m(\{\alpha(|w-w_0|)>\sigma\})\le D_0r_\sigma^n\), while the Lebesgue measure of \(\{y\in\mathbb R^n:\alpha(|y|)>\sigma\}\) is \(\omega_n r_\sigma^n\). In the case \(r_\sigma=\infty\), the expression on the right is infinity. Integrating with respect to \(\sigma\), we get the statement of the lemma.

(b) Since \(m:=(F_t)_\#\mu_t\) satisfies (H3) and by Remark~\ref{rem:hypotheses}(a), the hypothesis of (a) is satisfied for \(m\) and \(w_0=\hat w\). By \eqref{eq:centred}, \(\rho_{X_*}=\alpha(|w-\hat w|)\) and \(\alpha(r)=(4\pi\tau)^{-n/2}e^{-r^2/(16\tau)}\).
Since \(\int_{\mathbb R^n}(4\pi\tau)^{-n/2}e^{-|y|^2/(16\tau)}\,dy=(4\pi\tau)^{-n/2}(16\pi\tau)^{n/2}=2^n\), the required inequality follows from (a).

(c) Let \(\{|w-\hat w|\ge r\}\) be considered. Then \(e^{-|w-\hat w|^2/(16\tau)}\le e^{-r^2/(32\tau)}e^{-|w-\hat w|^2/(32\tau)}\).
It only remains to use (a) for \(\alpha(r')=(4\pi\tau)^{-n/2}e^{-r'^2/(32\tau)}\), which has the integral on \(\mathbb R^n\) equal to \((4\pi\tau)^{-n/2}(32\pi\tau)^{n/2}=2^{3n/2}\).

(d) Under the assumption \(|z_{\hat y}|\ge Z\) and \(|\theta|\le C_\theta\), one has \(|v_{X_*}|\ge Z/\tau-4C_\theta\) and \(\chi(v_{X_*})\le e^{-a(Z/\tau-4C_\theta)_+^2}\);
furthermore, \(\rho_{X_*}\le(4\pi\tau)^{-n/2}\), and, by Remark~\ref{rem:hypotheses}(b), the \(\mu_t\)-measure of the set does not exceed \(D_0r^n\).
\end{proof}

\subsection{Scaling identities and blow-downs}\label{subsec:blowdown}
Due to the contact dilation invariance of Gaussian integrals about $(0,0)$, one is able to connect the original flow for large negative times to their blow-downs.

\begin{lemma}\label{lem:scaling}
Suppose \((F,\theta)\) is an ancient solution, where \(\lambda>0\) as well. Define \((F^\lambda,\theta^\lambda)\) to be the rescaled solution from Lemma~\ref{lem:symmetries}(c). Consider \(s<0\), setting \(t=\lambda^{-2}s\). Let \(\rho\), \(v\) and \(\cS\) be the quantities of the centre \((0,0)\) along \(F_t\), and put, along \(F^\lambda_s\),
\[
v^\lambda:=\frac{z}{|s|}-4\theta^\lambda,\qquad
\cS^\lambda:=H^\lambda+\frac{(\overline\nabla f)^\perp}{|s|} .
\]
We see that \(\rho\,d\mu_t=\rho_s\,d\mu_{F^\lambda_s}\), \(v=v^\lambda\), \(|H^\lambda|^2=\lambda^{-2}|H|^2\) and \(|\cS^\lambda|^2=\lambda^{-2}|\cS|^2\).
Hence, for any bounded Borel functions \(\varpi:\R\to\R\), 
\[
\int\varpi(\theta)\rho\,d\mu_t=\int\varpi(\theta^\lambda_s)\,\rho_s\,d\mu_{F^\lambda_s},
\qquad
\int\varpi(\theta)\rho^\chi\,d\mu_t=\int\varpi(\theta^\lambda_s)\,\rho_s\,\chi(v^\lambda)\,
d\mu_{F^\lambda_s},
\]
As long as \(s_1<s_2<0\), 
\[
\int_{s_1}^{s_2}\!\!\int\Big(|H^\lambda|^2+|\cS^\lambda|^2
+\frac{|v^\lambda\chi'(v^\lambda)|}{|s|}\Big)
\rho_s\,d\mu_{F^\lambda_s}\,ds
=\int_{\lambda^{-2}s_1}^{\lambda^{-2}s_2}\!\!\int\Big(|H|^2+|\cS|^2
+\frac{|v\chi'(v)|}{\tau}\Big)
\rho\,d\mu_t\,dt .
\]
\end{lemma}

\begin{proof}
Since in this case $\tau=-t=\lambda^{-2}|s|$, and since $f\circ\delta_\lambda=\lambda^2f$ and
$z\circ\delta_\lambda=\lambda^2z$, at corresponding points we have
$\rho=(4\pi\lambda^{-2}|s|)^{-n/2}e^{-\lambda^{-2}f(F^\lambda_s)/(\lambda^{-2}|s|)}
=\lambda^n\rho_s$
and
\[
v=\frac{\lambda^{-2}z(F^\lambda_s)-4\lambda^{-2}|s|\theta}{\lambda^{-2}|s|}=v^\lambda .
\]
Together with $\mu_{F^\lambda_s}=\lambda^n\mu_t$ this leads to $\rho\,d\mu_t=\rho_s\,
d\mu_{F^\lambda_s}$.
From Lemma~\ref{lem:symmetries}(c), $H^\lambda=\lambda^{-2}(\delta_\lambda)_*H$ and
$(\overline\nabla f)^\perp/|s|=\lambda^{-2}(\delta_\lambda)_*\big((\overline\nabla
f)^\perp/\tau\big)$, which imply $\cS^\lambda=\lambda^{-2}(\delta_\lambda)_*\cS$. These vectors
are horizontal, while $\delta_\lambda$ multiplies the length of every horizontal vector by
$\lambda$, therefore $|H^\lambda|=\lambda^{-1}|H|$ and
$|\cS^\lambda|=\lambda^{-1}|\cS|$. The integral identities are obtained in this way, with
$ds=\lambda^2dt$.
\end{proof}

\begin{definition}\label{def:blowdown}
Assume that $(F,\theta)$ is an ancient solution and $\lambda_i\to0$. Put $F^i:=F^{\lambda_i}$ and $\theta^i:=\theta^{\lambda_i}$. Define Radon measures on $\Hn$ and $\Hn\times\R$, respectively,
\[
\mu^i_s:=(F^i_s)_\#\mu_{F^i_s},\qquad \fm^i_s:=(F^i_s,\theta^i_s)_\#\mu_{F^i_s},
\]
such that the latter is concentrated on $\Hn\times[-C_\theta,C_\theta]$. A \emph{contact blow-down} of $F$ with respect to $(\lambda_i)$ is a collection of pairs of Radon measures, $(\mu_s,\fm_s)_{s<0}$, such that $(\mu^i_s,\fm^i_s)\to(\mu_s,\fm_s)$ for all $s<0$ in the weak sense. Hereby the first marginal of $\fm_s$ is $\mu_s$.
\end{definition}

By (H3) and Lemma~\ref{lem:symmetries}(c), $\fm^i_s(\{|w|<R\}\times\R)\le D_0R^n$. The same bound applies to $\fm_s$ due to lower semicontinuity of mass functionals over open sets. In contrast, weak convergence of measures on $\Hn$ does not control the mass at large heights; e.g., for non-negative $\gamma\in C_c(\C^n)$, one only has $\int\gamma\circ\pi\,d\mu_s\le\liminf_i\int\gamma\circ\pi\,d\mu^i_s$.

While the transverse kernel $\rho_s$ is constant along the Reeb orbits and thus counts the mass at any height, the contact kernel decays at large heights as observed in Lemma~\ref{lem:tails}(d). This difference gives rise to the two notions of entropy in Section~\ref{subsec:entropies}.

\subsection{Lifts of exact Lagrangian ancient solutions}\label{subsec:lift}
The map $\pi$ takes a Legendrian immersion and projects to a Lagrangian immersion in $(\C^n,g_0)$ while preserving the induced metric and mapping its mean curvature vector to the mean curvature vector of the image (see Section~\ref{subsec:model}). An exact Lagrangian mean curvature flow with bounded Lagrangian angle lifts to a solution to (H1). The former result holds for closed zero Maslov rational Lagrangian immersions with bounded Lagrangian angles over some finite time interval and was obtained in \cite[Lemma~4.2]{TwoPlane}; the lifted Lagrangian flow then lives in the compact quotient of $\Hn$ in question. In case of the ancient flows the lift lives in $\Hn$; the Liouville-form primitive has to be normalized on each connected component and at all negative times, and the hypotheses (H2) and (H3) need to be checked as well.

The coordinates used are $\zeta_j:=\frac12(x_j-iy_j)=\xi_j+i\upsilon_j$, see \cite[Section~4.1]{TwoPlane}. Using these coordinates $(\C^n,g_0)$ may be identified with $\C^n$ with the flat metric $|d\zeta|^2$, the complex structure $J_0$ is the standard complex structure $J$ and $|w|=2|\zeta|$. The inverse map we denote by $w(\zeta):=(2\,\mathrm{Re}\,\zeta,-2\,\mathrm{Im}\,\zeta)$ and set $\pi_\zeta:=\zeta\circ\pi$ to be the projection in these coordinates and hence $\pi=w\circ\pi_\zeta$. Denoting by $\omega:=\sum_jd\xi_j\wedge d\upsilon_j$, $\Omega:=d\zeta_1\wedge\dots\wedge d\zeta_n$ and the Liouville form \[
\lambda=\sum_j(\xi_j\,d\upsilon_j-\upsilon_j\,d\xi_j),\qquad d\lambda=2\omega,\qquad
\lambda(V)=\langle J\zeta,V\rangle ,
\], we have $\overline\beta=-\pi_\zeta^*\lambda$ and $w^*\omega_0=-2\omega$. It follows that in the $\zeta$ coordinates $\overline\beta=-\lambda$ and $\omega_0=-2\omega$ \cite[(4.1), (4.2)]{TwoPlane} and hence the Lagrangian subspaces for $\omega$ and $\omega_0$ coincide. These conventions coincide with those of \cite[Section~2]{lls21} with $\zeta_j$ instead of $z_j$. For an oriented Lagrangian immersion $\phi$ so that $\phi^*\Omega=e^{i\vartheta}\mathrm{vol}$, the relation $\iota_H\omega|_\phi=-d\vartheta$ \cite[(2.3)]{lls21} implies $H=J\nabla\vartheta$. If $n=1$ though \cite{lls21} assumes $n\ge2$, this is nothing else than the classical relation for curves: if $s$ is the arclength and $\partial_s\phi=e^{i\vartheta}$, then $H=\partial_s^2\phi=i\,\partial_s\vartheta\,e^{i\vartheta}=J\nabla\vartheta$.

\begin{proposition}\label{prop:lift}
Let $L$ be a non-empty oriented $n$-manifold without boundary which does not have to
be compact or connected. Let $\phi\colon L\times(-\infty,0)\to\C^n$ be a smooth family of
Lagrangian immersions such that $\partial_t\phi=H$. Assume that:
\begin{enumerate}
\item[(L1)] $\phi_t^*\Omega=e^{i\vartheta}\mathrm{vol}_{\phi_t}$, where $\vartheta\colon
L\times(-\infty,0)\to\R$ is smooth with $|\vartheta|\le C_\theta$;
\item[(L2)] $\phi_t^*\lambda$ is exact for every $t<0$;
\item[(L3)] The map $(x,t)\mapsto(\phi(x,t),t)$ is proper on
$L\times[t_1,t_2]$ for every $t_1<t_2<0$;
\item[(L4)] $\mu_{\phi_t}\big(\phi_t^{-1}(B_R(\zeta_0))\big)\le D_*R^n$ for all $\zeta_0\in\C^n$, $R>0$
and $t<0$.
\end{enumerate}
There exists a smooth function $\beta\colon L\times(-\infty,0)\to\R$ satisfying
\begin{equation}\label{eq:primitive}
d\beta_t=\phi_t^*\lambda,\qquad\partial_t\beta=\Delta\beta-2\vartheta ,
\end{equation}
and $\beta$ is unique up to adding a constant on each component of $L$. For every such $\beta$,
the pair
\[
F(x,t):=\big(w(\phi(x,t)),\,2\beta(x,t)\big),\qquad\theta:=\vartheta ,
\]
is an ancient solution for constants $C_\theta$ and $D_0:=2^{-n}D_*$. The induced metrics
on $F_t$ and $\phi_t$ agree. Different choices of $\beta$ correspond to lifts differing by
vertical translations on each component of $L$. Moreover $\pi_\zeta\circ F_t=\phi_t$
and $\pi_\zeta\circ F^{1/\sigma}_s=\sigma^{-1}\phi_{\sigma^2s}$, for $t<0$, $\sigma>0$
and $s<0$.
\end{proposition}

\begin{proof}
\emph{The primitive.} According to \cite[Lemma~2.20]{lls21} $(\partial_t-\Delta)\vartheta=0$. In
case of $n=1$ it coincides with classical equation
$\partial_t\vartheta=\partial_s^2\vartheta$ for the tangent angle to the curve
shortening flow. Lemma holds for arbitrary choice of $\vartheta$ which is smooth. It is true
because any two choices of smooth $\vartheta$ on each component of $L\times(-\infty,0)$ differ
by a constant multiple of $2\pi$. \cite[Lemma~2.21]{lls21} yields existence of $\beta$. See also
\cite[(4.3), (4.4)]{TwoPlane}.

Recall the construction, because the normalization is performed on each component for all
$t<0$. For each component $L_l$ of $L$ choose some point $x_l\in L_l$. For $x\in L_l$ and
$t\in(-\infty,0)$ let $\beta^0(x,t)$ denote the integral of $\phi_t^*\lambda$ with respect to
a path from $x_l$ to $x$ in $L_l$. It does not depend on the path, according to (L2). It is
smooth function of $(x,t)$. Note that $d\lambda=2\omega$. And we have
$\iota_H\omega|_{\phi_t}=-d\vartheta$. Now applying homotopy formula we have
\[
\partial_t\,\phi_t^*\lambda=d\big(\lambda(H)\big)+\phi_t^*(\iota_Hd\lambda)
=d\big(\lambda(H)-2\vartheta\big),
\]
which is the same as the evolution of Liouville form in
\cite[Lemma~2.19]{lls21}. Also $\nabla\beta^0=(J\zeta)^T$ since
$\lambda(V)=\langle J\zeta,V\rangle$. And
$\Delta\beta^0=\mathrm{div}_{\phi_t}(J\zeta)+\langle J\zeta,H\rangle=\lambda(H)$ since $J$
is parallel and skew-adjoint. So we have that $d(\partial_t\beta^0-\Delta\beta^0+2\vartheta)=0$.
And so on each $L_l$ we have $\partial_t\beta^0-\Delta\beta^0+2\vartheta=c_l(t)$ where
$c_l$ is smooth function. Let $\beta:=\beta^0-\int_{-1}^tc_l$ on $L_l$. It holds
\eqref{eq:primitive}. If we have another solution $\beta'$ then
$\beta'-\beta$ is function $a_l(t)$ on each $L_l$. Now \eqref{eq:primitive} implies that
$a_l'=0$.

\emph{Equations (H1).} The calculation is pointwise (cf. proof of
\cite[Lemma~4.2(a)]{TwoPlane}). Let $e$ be a tangent vector to $L$. Then
\[
\overline\eta\big(dF(e)\big)=d\beta(e)+\overline\beta\big(d\phi(e)\big)
=\lambda\big(d\phi(e)\big)-\lambda\big(d\phi(e)\big)=0 ,
\] and thus $F_t$ is a Legendrian immersion. In $(\zeta,z)$-coordinates, the horizontal lift of
$V\in\C^n$ above $\zeta$ is given by $V^h=(V,2\lambda(V))$. Also
$\overline g(U^h,V^h)=\langle U,V\rangle$. Thus, $dF(e)=(d\phi(e))^h$ and $F_t$ and $\phi_t$ have the same induced metrics. The mean curvature
vector of $F_t$ is horizontal and projects to mean curvature vector of $\phi_t$. It
follows from Section~\ref{subsec:model} that this vector is $H^h$. But
$\partial_t\beta=\Delta\beta-2\vartheta=\lambda(H)-2\vartheta$ and
$\overline\xi=2\partial_z$, thus
\[
\partial_tF=\big(H,\,2\lambda(H)-4\vartheta\big)=H^h-2\theta\,\overline\xi .
\] Horizontal vectors see $\overline\Phi$ corresponding to $J_0=J$,
which means that $H^h=(J\nabla\vartheta)^h=\overline\Phi\,dF(\nabla\theta)$. Combined with
$(\partial_t-\Delta)\vartheta=0$, $|\vartheta|\le C_\theta$, we obtain (H1).

\emph{Assumptions (H2) and (H3).} Let $K\subset\Hn\times[t_1,t_2]$ be compact. Let
$K'\subset\C^n\times[t_1,t_2]$ be the image of $K$ under the map $((w,z),t)\mapsto(\zeta(w),t)$. The set of $(x,t)$ such that $(F(x,t),t)\in K$ is closed and lies in the set of $(x,t)$ such that $(\phi(x,t),t)\in K'$. The latter set is compact (L3). So we get (H2). $F_t$ and $\phi_t$ have the same area measures. $|w-w(\zeta_0)|=2|\zeta-\zeta_0|$. So we get
\[
\mu_t\big(F_t^{-1}\{|w-w(\zeta_0)|<R\}\big)
=\mu_{\phi_t}\big(\phi_t^{-1}(B_{R/2}(\zeta_0))\big)\le2^{-n}D_*R^n ,
\] and (H3).

In the end, if we add the constant $a_l$ to $\beta$ on $L_l$, we replace $F$ on $L_l$ with $\tau_{2a_l}\circ F$. Since $\pi\circ F=w\circ\phi$, $\pi\circ\delta_{1/\sigma}=\sigma^{-1}\pi$, and $\zeta$ is linear, we get $\pi_\zeta\circ F_t=\phi_t$ and $\pi_\zeta\circ F^{1/\sigma}_s=\sigma^{-1}\phi_{\sigma^2s}$.
\end{proof}

The conditions (L1) and (L2) are about zero-Maslovity, exactness
\cite[Definitions~2.1
and~2.2]{lls21} of the flow and the boundedness of the Lagrangian angle. (L4) is the area
bound \cite[(2.8)]{lls21}, multi-counted. From the last statement of the proposition the
projections of the rescaled flows $F^{\lambda_i}$
(Definition~\ref{def:blowdown}) along $\lambda_i\to0$ are the rescalings
$\sigma_i^{-1}\phi_{\sigma_i^2s}$ ($\sigma_i=\lambda_i^{-1}$)
\cite[(2.9)]{lls21}. The spacetime properness (L3) is a hypothesis of the proposition.
Section~\ref{subsec:vt} conditions work for the lift of height $2\beta$.

\subsection{Translators}\label{subsec:translators}
For \(q=(a,b,c)\in\mathbb{R}^n\times\mathbb{R}^n\times\mathbb{R}\), the maps \(\ell_{tq}\), \(t\in\R\), form a one-parameter group, because the vertical part of the group law,
\(\ell_{(a,b,c)}\ell_{(a',b',c')}=\ell_{(a+a',\,b+b',\,c+c'+\frac12(b\cdot a'-a\cdot b'))}\),
is additive on the multiples of \(q\). The generator \(V_q\) and \(h_q:=\overline\eta(V_q)\) are as follows.
\[
V_q=\sum_j\big(a_j\partial_{x_j}+b_j\partial_{y_j}\big)
+\big(c+\tfrac12(b\cdot x-a\cdot y)\big)\partial_z ,\qquad
h_q=\tfrac12\,(c+b\cdot x-a\cdot y) .
\]
The translating solitons of \cite[(2.8)]{cqz26} are the Legendrian immersions which move by these groups, up to tangential reparametrization. With regard to ancient solutions, we make the following definition.

\begin{definition}\label{def:translator}
An ancient solution $(F,\theta)$ is a \emph{translator} with velocity $q\in\Hn$ if there are diffeomorphisms $\psi_t$ of $\Sigma$, smooth in $t<0$, with $\psi_{-1}=\mathrm{id}$ and
\[
F_t=\ell_{(t+1)q}\circ F_{-1}\circ\psi_t\qquad\text{for all }t<0 .
\]
\end{definition}

\begin{lemma}\label{lem:translator}
Let $(F,\theta)$ be a translator with velocity $q=(a,b,c)$.
\begin{enumerate}[(a)]
\item $\theta=-\tfrac12h_q\circ F=-\tfrac14\,(c+b\cdot x-a\cdot y)\circ F$, and $H-2\theta\,\overline\xi=(V_q\circ F_t)^\perp$ along $F_t$ for each $t<0$.
\item $\pi\circ F_t=\pi\circ F_{-1}\circ\psi_t+(t+1)(a,b)$ for any such $t\,<0$.
\item If $(a,b)=0$, one can assert that $\theta\equiv-c/4$, $H\equiv0$, while $F_t$ is nothing but $\tau_{(t+1)c}\circ F_{-1}$.
\item If $(a,b)\ne0$, then $|c+b\cdot x-a\cdot y|\le4C_\theta$ on the image of $F_t$ for every $t<0$, and every contact blow-down of $F$ satisfies $\spt\mu_s\subset\{b\cdot x-a\cdot y=0\}$ for every $s<0$.
\end{enumerate}
\end{lemma}

\begin{proof}
Let $Z_t$ be the vector field on $\Sigma$ determined by $d\psi_t(Z_t)=\partial_t\psi_t$. The
maps $\ell_{tq}$ form a one-parameter group with generator $V_q$, and hence
\[
\partial_tF=V_q\circ F_t+dF_t(Z_t) .
\]
By (H1), $\partial_tF=H-2\theta\,\overline\xi$ is normal, whereas $dF_t(Z_t)$ is tangent. It
follows that $H-2\theta\,\overline\xi=(V_q\circ F_t)^\perp$ and
$dF_t(Z_t)=-(V_q\circ F_t)^T$. Now $H$ and the tangent vectors of $F_t$ are horizontal and
$\overline\eta(\overline\xi)=1$, so applying $\overline\eta$ to the last display we get
$-2\theta=h_q\circ F_t$. This is (a), and (b) follows from $w\circ\ell_q=w+(a,b)$.

Let $(a,b)=0$. Then $h_q=c/2$, so that $\theta\equiv-c/4$ and
$H=\overline\Phi\nabla\theta=0$. In addition $V_q=\frac c2\,\overline\xi$ is normal, which
gives $dF_t(Z_t)=0$, $Z_t=0$ and $\psi_t=\mathrm{id}$. Since
$\ell_{(t+1)q}=\tau_{(t+1)c}$, we have proved (c).

Let $(a,b)\ne0$. The first claim of (d) is (a) together with $|\theta|\le C_\theta$. Since
$w\circ\delta_\lambda=\lambda w$, for $\lambda>0$ and $s<0$ the image of
$F^\lambda_s=\delta_\lambda\circ F_{\lambda^{-2}s}$ therefore lies in the closed set
$\{|\lambda c+b\cdot x-a\cdot y|\le4\lambda C_\theta\}$. Take $p\in\Hn$ with
$(b\cdot x-a\cdot y)(p)\ne0$. There is a neighbourhood $U$ of $p$ on which
$|b\cdot x-a\cdot y|\ge\varepsilon>0$, and $\mu^i_s(U)=0$ as soon as
$\lambda_i(|c|+4C_\theta)<\varepsilon$. As $U$ is open,
$\mu_s(U)\le\liminf_i\mu^i_s(U)=0$.
\end{proof}

By (a), on each oriented connected component of $\Sigma$, with the constant $d:=\theta-\theta^{\rm cqz}$ of Section~\ref{subsec:ancient}, $F_{-1}$ is a translating soliton in the sense of \cite[(2.8)]{cqz26} with the velocity $(a,b,c+4d)$, and (a) is \cite[Remark~5]{cqz26} for $\theta^{\rm cqz}=\theta-d$, the angle of \cite[Remark~6]{cqz26}.

By (b) and Section~\ref{subsec:model}, the projection of a translator is a translating solution of the Lagrangian mean curvature flow in $\C^n$. Conversely, the lift of a connected exact Lagrangian translator which satisfies (L1)--(L4) is a translator (Lemma~\ref{lem:lift-translator}); for a disconnected domain the lift translates on each component, but the vertical components of the velocities may differ (compare Example~\ref{ex:planes}).

\begin{lemma}\label{lem:lift-translator}
Let $\phi$ satisfy the hypotheses of
Proposition~\ref{prop:lift}, with $L$ connected, and
suppose that $\phi_t=
\phi_{-1} \circ \psi_t+(t+1) V$ for a vector
$V\in\C^n$ and diffeomorphisms
$\psi_t$ of $L$, smooth in $t<0$, with
$\psi_{-1}=\mathrm{id}$.
Then every lift $F$
as guaranteed from
Proposition~\ref{prop:lift}
is a
translator with velocity $(w(V),c)$ for some
$c\in\R$.
\end{lemma}

\begin{proof}
Let $q_0:=(w(V),0)$ and $G_t:=\ell_{(t+1)q_0}\circ F_{-1}\circ\psi_t$. The left translation
preserves $\overline\eta$, hence $G_t$ is a Legendrian immersion, and
$\pi\circ G_t=w(\phi_{-1}\circ\psi_t)+(t+1)w(V)=\pi\circ F_t$. The differential of the
height is the same for two Legendrian immersions with the same projection since
$\frac12dz=-\overline\beta$ along tangent vectors. $L$ is connected, hence
$F_t=\tau_{k(t)}\circ G_t$, where $k$ is a smooth function such that
$k(-1)=0$. Just as in the proof of
Lemma~\ref{lem:translator}, $\overline\eta(\partial_tG)=h_{q_0}\circ G_t$ and
$h_{q_0}\circ G_t=h_{q_0}\circ F_t$, since
$h_{q_0}$ is independent of $z$. We have $\overline\eta(\partial_z)=\frac12$. (H1) yields
\[
\theta=-\tfrac12\,\overline\eta(\partial_tF)=-\tfrac12\,h_{q_0}\circ F_t-\tfrac14\,k'(t) .
\]

$h_{q_0}\circ F_t$ is the restriction of the linear $\zeta$-function $\ell$ to
$\phi_t$. Since $(\partial_t\phi)=H$ and the induced metrics on $F_t$ and $\phi_t$
are the same, then
$(\partial_t-\Delta)(\ell\circ\phi_t)=d\ell(H)-d\ell(H)=0$.
Now $(\partial_t-\Delta)\theta=0$, thus $k''=0$. Hence $k(t)=k_1(t+1)$. Vertical
translation is central. Hence
$F_t=\ell_{(t+1)(w(V),k_1)}\circ F_{-1}\circ\psi_t$.
\end{proof}

\subsection{Examples}\label{subsec:examples}
As illustrated below, hypotheses (H1)--(H3) are verified, either directly or indirectly using Proposition~\ref{prop:lift}.

\begin{example}\label{ex:planes}
We consider Lagrangian subspaces $P_1,\dots,P_N\subset\C^n$. We are given
$\hat y_1,\dots,\hat y_N\in\Hn$ and
$\bar\theta_1,\dots,\bar\theta_N\in\R$. We let $\Sigma$ denote the disjoint union of
$P_1,\dots,P_N$. We let $F_t(p):=\ell_{\hat y_k}\big((p,-4\bar\theta_kt)\big)$ and
$\theta:=\bar\theta_k$ for $p\in P_k$. The plane $P_k\times\{0\}$ is Legendrian (note that
$\overline\beta=\frac12\iota_{\fr}\omega_0$ vanishes on $P_k$) and minimal (its mean
curvature vector is horizontal, and projects to the mean curvature vector of $P_k$). The maps
$\ell_{\hat y_k}$ and $\tau_b$ are structure preserving. We have $\partial_tF=-4\bar\theta_k\partial_z
=-2\theta\,\overline\xi$. Thus we have (H1) with $C_\theta=\max_k|\bar\theta_k|$. The map
$(p,t)\mapsto(F_t(p),t)$ is a proper embedding on each $P_k\times[t_1,t_2]$. Note that
planes could intersect so that $F_t$ in general only is an immersion. However the map is
proper on $\Sigma\times[t_1,t_2]$ because there are only finitely many components in
$\Sigma$. Thus we have (H2). $F_t|_{P_k}$ is an isometric embedding into a Legendrian plane
over the affine plane $\hat w_k+P_k$ with $\hat w_k=\pi(\hat y_k)$. We see that the
intersection of a horizontal ball $\{|w-w_0|<R\}$ and $\hat w_k+P_k$ is a Euclidean ball
with radius bounded above by $R$ and with $g_0$-area at most $2^{-n}\omega_nR^n$. Thus we
have (H3) with $D_0=N2^{-n}\omega_n$. On $P_k$ we have a translator flow with velocity
$(0,0,-4\bar\theta_k)$. Note that for $N=1$ these are the flows in Theorem~\ref{thm:entropy-one}.
\end{example}

\begin{example}\label{ex:slag}
Assume $\phi_0\colon L\to\C^n$ to be a proper, exact special Lagrangian immersion, with $L$ connected and oriented, satisfying $\phi_0^*\Omega=e^{i\bar\theta}\mathrm{vol}$, whose density at infinity
\[
\Theta_\infty(\phi_0):=\lim_{r\to\infty}
\frac{\mu_{\phi_0}\big(\phi_0^{-1}(B_r(0))\big)}{\omega_nr^n}
\]
is finite. The static flow $\phi_t:=\phi_0$ solves (L1)--(L3) for $\vartheta\equiv\bar\theta$. Then \cite[17.6]{si83} yields, for every $\zeta_0$, the non-decrease of $\mu_{\phi_0}(\phi_0^{-1}(B_r(\zeta_0)))/(\omega_n r^n)$ as a function of $r$, which tends to $\Theta_\infty(\phi_0)$ since $B_r(0)\subset B_{r+|\zeta_0|}(\zeta_0)\subset B_{r+2|\zeta_0|}(0)$. It follows that (L4) holds with $D_*=\Theta_\infty(\phi_0)\,\omega_n$, and thus Proposition~\ref{prop:lift} shows that the lift is an ancient solution with constants $|\bar\theta|$ and $2^{-n}\Theta_\infty(\phi_0)\,\omega_n$. As $\Delta\beta=\lambda(H)=0$ in this case, we have $\beta=\beta_0-2\bar\theta(t+1)$, with $d\beta_0=\phi_0^*\lambda$, and $F_t=\tau_{-4\bar\theta(t+1)}\circ F_{-1}$. As a consequence, by Lemma~\ref{lem:translator}(c), $F$ is a translator of velocity $(0,0,-4\bar\theta)$.

Namely, for $\kappa=\kappa_1+i\kappa_2\in\C\setminus\{0\}$, the special Lagrangian
\[
L(\kappa)=\Big\{\big(\kappa_1u_1-\kappa_2u_2+i(u_1^2-u_2^2),\
\kappa_1u_2+\kappa_2u_1-2iu_1u_2\big):(u_1,u_2)\in\R^2\Big\}\subset\C^2
\]
of \cite[Example~2.23]{lls21} is embedded, diffeomorphic to $\R^2$, and exact with Lagrangian angle $0$. For $u=u_1+iu_2$ we get
\[
|\zeta|^2=|\kappa|^2|u|^2+|u|^4,\qquad
\mathrm{vol}=\big(|\kappa|^2+4|u|^2\big)\,du_1\,du_2,\qquad
\beta_0=\tfrac13\,\mathrm{Re}\big(\kappa u^3\big) .
\]
Hence, $\phi_0^{-1}(B_r(0))=\{|u|^2<\varsigma_r\}$, with $\varsigma_r^2+|\kappa|^2\varsigma_r=r^2$. Its area is $\pi(|\kappa|^2\varsigma_r+2\varsigma_r^2)=\pi(2r^2-|\kappa|^2\varsigma_r)$, and $\Theta_\infty=2$, in agreement with the asymptotic form of $L(\kappa)$, namely a plane of multiplicity two \cite[Example~2.23]{lls21}. On $F_{-1}$, we obtain the inequality $|z|=2|\beta_0|\le\frac23|\kappa||u|^3\le\frac23|\kappa||\zeta|^{3/2}$. This implies the convergence of heights of $\delta_\lambda\circ F_{-1}$ to $0$ over any bounded horizontal ball as $\lambda\to0$. Some other examples are provided by the Lawlor necks \cite[Example~2.24]{lls21}, valid for $n\ge2$. Namely, these immersions are exact and embedded, and they are asymptotic to two special Lagrangian planes intersecting only at the origin; hence, $\Theta_\infty=2$.
\end{example}

\begin{example}\label{ex:grim}
Denote by $\gamma(\sigma)=\sigma-i\log\cos\sigma$ the grim reaper for $\sigma\in(-\frac\pi2,\frac\pi2)$ in the $\zeta_1$-line \cite[Example~2.25]{lls21}. Let $L=(-\frac\pi2,\frac\pi2)\times\R^{n-1}$ with the identification $\R^{n-1}\subset\C^{n-1}$. For $t<0$ and $(\sigma,r)\in L$ set
\[
\phi_t(\sigma,r):=\big(\gamma(\sigma_t)+i(t+1),\,r\big),\qquad
\tan\sigma_t=e^{-(t+1)}\tan\sigma .
\]
We compute that $\partial_t\sigma_t=-\sin\sigma_t\cos\sigma_t$ and
$\partial_t\phi_t=\big(i\cos\sigma_t\,e^{i\sigma_t},0\big)$. The formula for $\partial_t\phi_t$ gives the mean curvature vector of the flow $\phi_t$, as $\partial_\sigma\gamma=(\cos\sigma)^{-1}e^{i\sigma}$, and the grim reaper has curvature $\cos\sigma$ relative to the normal $ie^{i\sigma}$. The same expression for $\partial_\sigma\gamma$ also yields $\vartheta=\sigma_t$ and hence we have condition (L1) with $C_\theta=\frac\pi2$. The simple connectivity of $L$ verifies condition (L2). For (L3), if $t\in[t_1,t_2]$ and $\phi_t(\sigma,r)$ stays bounded, then $r$ is bounded and $\sigma_t$ stays in a compact subinterval, since $|\gamma(\sigma)|\to\infty$ as $\sigma\to\pm\frac\pi2$. Hence $\sigma$ also stays in a compact subinterval. As for (L4), we note that the length of the translate $\gamma+i(t+1)$ in a disc of radius $R$ does not exceed $\int(|d\xi_1|+|d\upsilon_1|)\le2R+4R$, since $\xi_1$ is injective along $\gamma$ while $\upsilon_1$ attains any value at most twice. Since the induced metric is a product metric, and $\R^{n-1}$ is real, (L4) holds for $D_*=6\omega_{n-1}$, or for $D_*=6$ if $n=1$. Applying Proposition~\ref{prop:lift} and Lemma~\ref{lem:lift-translator}, setting $V=(i,0)$ and
$\psi_t(\sigma,r)=(\sigma_t,r)$, we find that the lift is a translator moving with the velocity $(0,-2e_1,c)$. Since $\theta=\vartheta=\xi_1=x_1/2$, by Lemma~\ref{lem:translator}(a) we conclude that $c=0$. As the Legendrian angle takes all values in $(-\frac\pi2,\frac\pi2)$, one has $\inf\cos\theta=0$. So Lemma~\ref{lem:translator}(d) implies that the contact blow-downs are supported on $\{x_1=0\}$.
\end{example}
\section{Monotonicity at \texorpdfstring{$-\infty$}{minus infinity} and the structure of
blow-downs}\label{sec:blowdown}

This section studies the behaviour of the ancient solution when $t\to-\infty$. Huisken's monotonicity formula \cite{hu90} in the mean curvature flow is the Gaussian integral that is a non-increasing function of time and, provided an area ratio bound, converges to some finite value as $t\to-\infty$. This finite value is the Gaussian density of all blow-downs. In the Legendrian flow there are two Gaussian integrals defined by means of the transverse and contact kernels from Section~\ref{subsec:kernels}. They generate two entropies $\Theta^\perp_{-\infty}\ge \Theta_{-\infty}$ and two distributions of the Legendrian angle at large scales (Section~\ref{subsec:entropies}). At each point of the flow, the contact density is at least one, while the transverse density is at least the number of sheets over the corresponding transverse point (Section~\ref{subsec:densities}).

In the model, monotonicity of the transverse kernel is proved in \cite[Proposition~4.3]{ChangWuZhang2026ContactBlowup} and of the contact kernel in \cite[Proposition~3.2]{PaperI}. We need both formulae for all centres and their weighted versions for $\theta^2$ that yield $\int\!\!\int|H|^2\rho<\infty$ on $(-\infty,t_2]$ and thus imply stationarity of the blow-downs similarly to Neves \cite[Lemma~5.4]{nev07} for Lagrangian mean curvature flow. Since $\Sigma$ may be not compact, we prove these formulae by means of cut-off argument with the removal of vertical cut-off before the horizontal one (Proposition~\ref{prop:mono}). Equality in the contact formula is possible only for exactly centred self-shrinkers. By the Legendrian self-shrinkers rigidity theorem \cite[Theorem~A]{cqz} such objects are necessarily planes (Corollary~\ref{cor:equality}). Here comes into play the theory of solitons of \cite{cqz} for the analysis of ancient solutions.

For blow-downs in the second part, we prove Theorem~\ref{thm:structure}. The contact blow-downs are for any
negative time a finite union of stationary Lagrangian cones lifted to finite heights. The heights
depend on the angle measure atoms. For the tangent flows at a Type~I singularity of the flow
of a closed manifold in a compact $\eta$-Einstein Sasakian manifold (with exact mean curvature
form and normalized Legendrian angle with \cite[(2.2)]{ChangWuZhang2026ContactBlowup}), they
are unions of Legendrian self-shrinkers up to vertical translations for the components
(cf.~\cite[Theorem~1.1]{ChangWuZhang2026ContactBlowup}), thus planes
(cf.~\cite[Corollary~1.2]{ChangWuZhang2026ContactBlowup}). If no Type~I bound exists, for the
weak contact tangent flows their limit measures are for any negative time measures for the
unions of cones lifted (cf.~\cite[Theorem~4.5(v)]{PaperI}), thanks to an analysis following
Neves' scheme \cite{nev07}. Theorem~\ref{thm:structure} is the analogue of
\cite[Theorem~4.5]{PaperI} for $t\to-\infty$.

Lambert, Lotay, Schulze \cite{lls21} and Lotay, Schulze, Sz\'ekelyhidi \cite{lss24} analysed ancient solutions
to the Lagrangian mean curvature flow through their blow-downs. Two differences with our
approach appear. On the one hand, we take the contact measures for all times from a given time
and transport them along the Legendrian angle vertical drift (Lemma~\ref{lem:transport}). On the other hand, the
identification of the contact entropy with the cone densities only requires the large height
decay of the contact kernel (Lemma~\ref{lem:no-loss}). There is no assumption about the vertical mass
distribution.

\subsection{Monotonicity formulae}\label{subsec:mono}
In this subsubsection, $(F,\theta)$ refers to the ancient solution, with $C_\theta$, $D_0$ constants. If $\varpi\in C^k(\mathbb{R})$, let
$\|\varpi\|_k=\max\{\sup_{[-C_\theta,C_\theta]}|\varpi^{(j)}|: j\leq k\}$. Only $\varpi$ on $[-C_\theta,C_\theta]$ will appear below.

\begin{proposition}\label{prop:mono}
Consider a centre $X_*=(\hat y,t_*)$ and $t_1<t_2<\min\{t_*,0\}$, let $\rho$, $v$, and $\cS$ be the quantities of $X_*$, and take $\tau=t_*-t$. Then
\[
\int_{t_1}^{t_2}\!\!\int\big(|H|^2+|\cS|^2\big)\rho\,d\mu_t\,dt<\infty ,
\]
For all $\varpi\in C^2(\R)$, we have
\begin{enumerate}[(a)]
\item $\displaystyle\int\varpi(\theta)\rho\,d\mu_t\,\Big|_{t=t_1}^{t_2}
=-\int_{t_1}^{t_2}\!\!\int\big(\varpi''(\theta)|H|^2+\varpi(\theta)|\cS|^2\big)\rho\,
d\mu_t\,dt;$
\item $\displaystyle\int\varpi(\theta)\rho^\chi\,d\mu_t\,\Big|_{t=t_1}^{t_2}
=-\int_{t_1}^{t_2}\!\!\int\Big(\varpi(\theta)D^\chi+\varpi''(\theta)\chi(v)|H|^2
-8\varpi'(\theta)\chi'(v)\langle H,\cS\rangle\Big)\rho\,d\mu_t\,dt,$
\end{enumerate}
with
\[
D^\chi:=\frac{|v\chi'(v)|}\tau+(\chi+16\chi'')(v)\,|\cS|^2\ \ge0 .
\]
where the functions (a), (b) above are absolutely Lebesgue integrable on $\Sigma\times[t_1,t_2]$.
\end{proposition}

In case \(\varpi\equiv1\) and \(t_*\le0\), statement (b) directly follows from  \cite[Proposition~3.2]{PaperI}. In fact, for any given  $t_0<t_*$ the flow \(\ell_{\hat y}^{-1}\circ F\) on \([t_0,t_*)\) verifies the hypotheses of that proposition, by (H1)--(H3) and Lemma~\ref{lem:symmetries}(a).  Moreover, statement (a), in case \(\varpi=1\), amounts to monotonicity of the transverse kernel which we showed in  \cite[Proposition~4.3]{ChangWuZhang2026ContactBlowup}. That was shown under condition  of having complete submanifolds with \(|H|\) bounded on any finite time interval  along the area bound on its projective image, which polynomial one on the latter. We do not need the \(|H|\)-bound in that statement. 
Here the proof works simultaneously  for  the set of centres, \(t_*<+\infty\), and arbitrary weights.

The cut-off has to be removed in two directions. The horizontal tail is controlled by the Gaussian factor, but over a horizontal ball the area bound (H3) counts all heights, and in the vertical direction only the factor \(1/Z\) of the cut-off helps. We therefore let the vertical scale \(Z\) tend to infinity first.

\begin{lemma}\label{lem:cutoff}
For the even non-increasing on $[0,\infty)$ smooth function $\varsigma_0 \in C^\infty (\R)$ such that $\varsigma _0 (x) = 1,\ |x|\le1$, while $\varsigma _0(x)=0,\ |x|\ge 2$, and for $R,Z>0$, set
\[
\zeta:=\varsigma_0(|w|/R)\,\varsigma_0(z/Z),\qquad \psi:=\zeta^2 ,
\]
with $A_1:=[R\le\lvert w \rvert\le 2R,\ \lvert z \rvert\le 2Z ]$ and $A_2:=[ \lvert w \rvert \le 2R,\ Z \le \lvert z \rvert\le 2Z]$. Then,
along $F$, with $C$ depending only on $n$ and $\varsigma_0$,
\begin{gather*}
|\nabla\zeta|^2\le C\big(R^{-2}\,1_{A_1}+R^2Z^{-2}\,1_{A_2}\big),\\
|(\partial_t-\Delta)\psi|\le C\big(R^{-2}+Z^{-1}\big)1_{A_1}
+C\big((1+C_\theta)Z^{-1}+R^2Z^{-2}\big)1_{A_2} .
\end{gather*}
\end{lemma}

\begin{proof}
Set $\zeta_1:=\varsigma_0(|w|/R)$, $\zeta_2:=\varsigma_0(z/Z)$, so that $\zeta=\zeta_1\zeta_2$.
The tangent plane of $F_t$ at some point, $S$, is such that, given that $\pi$ is a
Riemannian submersion, the gradient of $\zeta_1$ is the horizontal lift of its
$g_0$-gradient and, for horizontal vectors $U,W$, its Hessian is the $g_0$-Hessian of $\zeta_1$
acting on $\pi_*U,\pi_*W$. But $g_0$ is a constant multiple of the Euclidean metric, so this
is the Euclidean Hessian and so the $g_0$-norm of the differential is twice the Euclidean norm.
So
\[
|\overline\nabla\zeta_1|\le2\|\varsigma_0'\|_\infty R^{-1},\qquad
|\tr_S\overline\nabla^2\zeta_1|\le CR^{-2},
\]
and these are 0 for $|w|\notin[R,2R]$. For $\zeta_2$ we write
$\nabla^Sz=4\overline\Phi\big((\overline\nabla f)^{\perp_S}\big)$ so that
$|\nabla^Sz|\le4|\overline\nabla f|=|w|$ and $\overline\nabla^2z(U,W)=0$ for horizontal
$U,W$ \cite[Lemma~3.1(a)--(c)]{PaperI}. Then
\[
|\nabla^S\zeta_2|\le\|\varsigma_0'\|_\infty\frac{|w|}Z,\qquad
\tr_S\overline\nabla^2\zeta_2=\varsigma_0''(z/Z)\frac{|\nabla^Sz|^2}{Z^2},\qquad
\overline\xi\zeta_2=\frac2Z\varsigma_0'(z/Z),\qquad \overline\xi\zeta_1=0 ,
\]
and these are 0 for $|z|\notin[Z,2Z]$. Now $|w|\le2R$ on the support of $\zeta_1$.

For $\partial_tF=H-2\theta\overline\xi$, $\Delta(\psi\circ
F_t)=\tr_S\overline\nabla^2\psi
+\langle\overline\nabla\psi,H\rangle$ so cancel the $H$ terms and
\[
(\partial_t-\Delta)\psi=-2\theta\,\overline\xi\psi-\tr_S\overline\nabla^2\psi .
\]
where $\overline\xi\psi=2\zeta\zeta_1\overline\xi\zeta_2$ and
$\tr_S\overline\nabla^2\psi=2\zeta\tr_S\overline\nabla^2\zeta+2|\nabla^S\zeta|^2$ where
\[
\tr_S\overline\nabla^2\zeta=\zeta_2\tr_S\overline\nabla^2\zeta_1+\zeta_1\tr_S
\overline\nabla^2\zeta_2+2\langle\nabla^S\zeta_1,\nabla^S\zeta_2\rangle,\qquad
|\nabla^S\zeta|\le\zeta_2|\nabla^S\zeta_1|+\zeta_1|\nabla^S\zeta_2| .
\]
Now use the above bounds to get what you claim. Along $F_t$, $\nabla\zeta=\nabla^S\zeta$.
\end{proof}

\begin{proof}[Proof of Proposition~\ref{prop:mono}]
In view of Lemma~\ref{lem:symmetries}(a), the map $\ell_{\hat y}^{-1}\circ F$ is an ancient solution, with the same constants. In addition, the quantities at the centre $(0,t_*)$ corresponding to this solution agree with the quantities at $X_*$ corresponding to $F$ since $\ell_{\hat y}$ is isometric and $f_{\hat y}=f\circ\ell_{\hat y}^{-1}$, $z_{\hat y}=z\circ\ell_{\hat y}^{-1}$. Hence, there is no loss of generality in assuming that $\hat y=0$. Set $\tau_2:=t_*-t_2$ so that $\tau\ge\tau_2>0$ on $[t_1,t_2]$.

\emph{Step 1: identity with a cut-off.} Fix some $\psi$ from Lemma~\ref{lem:cutoff}. Then set $\cK:=\varpi(\theta)\chi(v)$. By (H2), the supports of $\psi\circ F_t$ for all $t\in [t_1,t_2]$ lie in one fixed compact set $K_1\subset\Sigma$. Hence, differentiation under the integral and integration by parts are justified. Since $\partial_t\,d\mu_t=-|H|^2d\mu_t$ and since
$(\partial_t+\Delta-|H|^2)\rho=-|\cS|^2\rho$,
see \cite[Lemma~3.1(d)]{PaperI}, it follows that
\[
\frac d{dt}\int\psi\cK\rho\,d\mu_t
=\int\Big(\rho\,(\partial_t-\Delta)(\psi\cK)-|\cS|^2\psi\cK\rho\Big)d\mu_t
=\int\psi\rho\Big((\partial_t-\Delta)\cK-|\cS|^2\cK\Big)d\mu_t+E(t),
\]
where
\[
E(t):=\int\rho\Big(\cK\,(\partial_t-\Delta)\psi-2\langle\nabla\psi,
\nabla\cK\rangle\Big)d\mu_t
.
\]
We now calculate $(\partial_t-\Delta)\cK$. The caloric height $z-4\tau\theta$ satisfies
$(\partial_t-\Delta)(z-4\tau\theta)=0$ and $\nabla(z-4\tau\theta)=4\tau\overline\Phi\cS$
\cite[Lemma~3.1(d)]{PaperI}. As $\partial_t(1/\tau)=1/\tau^2$, we have
\[
(\partial_t-\Delta)v=\frac v\tau,\qquad \nabla v=4\overline\Phi\cS .
\]

Moreover, $\nabla\theta=-\overline\Phi H$ due to $H=\overline\Phi\nabla\theta$
and $\overline\Phi^2=-I$ on $\overline\cD$.
As $\overline\Phi$ is isometric on $\overline\cD$ and $H$, $\cS$ are horizontal vector fields,
$|\nabla\theta|=|H|$ and $\langle\nabla\theta,\nabla v\rangle=-4\langle H,\cS\rangle$.
In addition, we have $(\partial_t-\Delta)\theta=0$. Hence,
\[
(\partial_t-\Delta)\cK=\varpi(\theta)\chi'(v)\frac v\tau-\varpi''(\theta)\chi(v)|H|^2
+8\varpi'(\theta)\chi'(v)\langle H,\cS\rangle-16\varpi(\theta)\chi''(v)|\cS|^2 .
\]

As $v\chi'(v)=-|v\chi'(v)|$ by \eqref{eq:chi}, we get
\begin{equation}\label{eq:mono-cutoff}
\frac d{dt}\int\psi\cK\rho\,d\mu_t
=-\int\psi\Big(\varpi(\theta)D^\chi+\varpi''(\theta)\chi(v)|H|^2
-8\varpi'(\theta)\chi'(v)\langle H,\cS\rangle\Big)\rho\,d\mu_t+E(t).
\end{equation}

Performing similar calculations with $\chi$ replaced by the constant function $1$,
we obtain \eqref{eq:mono-cutoff} for $\cK=\varpi(\theta)$, with the integrand of (a) in
place of that of (b).

\emph{Step 2: the error term.} Set
\[
\eps(t):=\int\rho\Big(|(\partial_t-\Delta)\psi|+|\nabla\zeta|^2\Big)d\mu_t .
\]
Using Lemma~\ref{lem:tails}(b), on $A_1$ we have $\int_{A_1}\rho\,d\mu_t\le2^nD_0/\omega_n$.
On $A_2$, we have $\rho\le(4\pi\tau_2)^{-n/2}$ and $\mu_t(\{|w|\le2R\})\le D_0(2R)^n$. Then
by Lemma~\ref{lem:cutoff} we have
\begin{equation}\label{eq:eps}
\sup_{t\in[t_1,t_2]}\eps(t)\le\eps_{R,Z}:=CD_0\Big(R^{-2}+Z^{-1}
+\tau_2^{-n/2}R^n\big((1+C_\theta)Z^{-1}+R^2Z^{-2}\big)\Big),
\end{equation}
where the $C$ depends on $n$ and $\varsigma_0$. So, as $Z\to\infty$, we have
$\eps_{R,Z}\to CD_0R^{-2}$. Thus we have $\lim_{R\to\infty}\lim_{Z\to\infty}\eps_{R,Z}=0$.
From \eqref{eq:chi} we have $|\cK|\le\|\varpi\|_0$ and
$|\nabla\cK|\le\|\varpi\|_1\big(|H|+4(2a/e)^{1/2}|\cS|\big)$. Also
$|\nabla\psi|=2\zeta|\nabla\zeta|$. So we have
\begin{equation}\label{eq:error}
|E(t)|\le C\|\varpi\|_1\Big(\eps(t)+\int\rho\,|\nabla\zeta|\,\big(|H|+|\cS|\big)\,
d\mu_t\Big).
\end{equation}

\emph{Step 3: bounding the integrals.} Choosing $\chi\equiv1$ and $\varpi(\theta)=\theta^2$ in
\eqref{eq:mono-cutoff}, we find that $\varpi''=2$. The part of $E(t)$ involving $\nabla\cK$
is $-8\int\rho\,\zeta\theta\langle\nabla\zeta,\nabla\theta\rangle\,d\mu_t$. But
$8\zeta|\theta||\nabla\zeta||H|\le\zeta^2|H|^2+16C_\theta^2|\nabla\zeta|^2$, and the
$\theta^2|\cS|^2$ term is non-negative. So
\[
\frac d{dt}\int\psi\theta^2\rho\,d\mu_t\le-\int\psi|H|^2\rho\,d\mu_t+16C_\theta^2\,\eps(t).
\]
Integrating over $[t_1,t_2]$ and using Lemma~\ref{lem:tails}(b) we find
\[
\int_{t_1}^{t_2}\!\!\int\psi|H|^2\rho\,d\mu_t\,dt
\le C_\theta^2\,\frac{2^nD_0}{\omega_n}+16C_\theta^2(t_2-t_1)\,\eps_{R,Z}.
\]
Similarly, choosing $\chi\equiv1$ and $\varpi\equiv1$ in \eqref{eq:mono-cutoff} we find
$\int_{t_1}^{t_2}\int\psi|\cS|^2\rho\le2^nD_0/\omega_n+(t_2-t_1)\eps_{R,Z}$. As
$Z\to\infty$ and then $R\to\infty$, $\psi$ increases pointwise to $1$ since $\varsigma_0$ is
non-increasing on $[0,\infty)$. So using monotone convergence and \eqref{eq:eps}, we find
\begin{equation}\label{eq:L2}
\int_{t_1}^{t_2}\!\!\int|H|^2\rho\,d\mu_t\,dt\le C_\theta^2\,\frac{2^nD_0}{\omega_n},\qquad
\int_{t_1}^{t_2}\!\!\int|\cS|^2\rho\,d\mu_t\,dt\le\frac{2^nD_0}{\omega_n}.
\end{equation}
This proves the first statement.

\emph{Step 4: removing the cut-off.}
For $\varpi\in C^2(\R)$, from \eqref{eq:chi}
on $\Sigma\times[t_1,t_2]$, we get
$|v\chi'(v)|/\tau\le2/(e\tau_2)$, $0<\chi+16\chi''\le1+64a/e$ and
$|\chi'|\le(2a/e)^{1/2}$.
Consequently, the integrand on the right of (b) is majorized by
$C\|\varpi\|_2\big(\tau_2^{-1}+|H|^2+|\cS|^2\big)\rho$
which is integrable over
$\Sigma\times[t_1,t_2]$
by Lemma~\ref{lem:tails}(b) and \eqref{eq:L2}.
The same statement holds for the integrand on the right of (a).
We integrate \eqref{eq:mono-cutoff} over $[t_1,t_2]$, then
take limits of the result as $Z\to\infty$ and afterwards $R\to\infty$;
by dominated convergence, the boundary terms $\int\psi\cK\rho\,d\mu_{t_k}$
converge to $\int\cK\rho\,d\mu_{t_k}$ while the first term
from the right hand side converges to the right hand side of (b);
furthermore, using \eqref{eq:error},
Cauchy--Schwarz and \eqref{eq:L2},
\[
\int_{t_1}^{t_2}|E(t)|\,dt\le C\|\varpi\|_1\Big((t_2-t_1)\eps_{R,Z}+\big((t_2-t_1)
\eps_{R,Z}\big)^{1/2}\Big(\int_{t_1}^{t_2}\!\!\int\big(|H|^2+|\cS|^2\big)\rho\,d\mu_t\,dt
\Big)^{1/2}\Big),
\]
which tends to $0$ by \eqref{eq:eps}.
This proves (b), the same proof goes through when $\chi\equiv1$.
\end{proof}

\begin{corollary}\label{cor:mono}
For the case of Proposition~\ref{prop:mono}:
\begin{enumerate}[(a)]
\item The mappings $t\mapsto\int\rho\,d\mu_t$ and $t\mapsto\int\rho^\chi\,d\mu_t$ are non-increasing for $t<\min\{t_*,0\}$.
\item $\displaystyle\int_{-\infty}^{t_2}\!\!\int\big(|H|^2+|\cS|^2+D^\chi\big)\rho\,d\mu_t\,dt \le\left(2+\frac{C_\theta^2}2\right)\frac{2^nD_0}{\omega_n}$.
\item The mapping $t\mapsto\int\rho^\chi\,d\mu_t$ is constant on $[t_1,t_2]$ if and only if $z_{\hat y}=4\tau\theta$ and $H=-(\overline\nabla f_{\hat y})^\perp/\tau$ on $\Sigma\times[t_1,t_2]$. Similarly, $t\mapsto\int\rho\,d\mu_t$ is constant on $[t_1,t_2]$ if and only if $H=-(\overline\nabla f_{\hat y})^\perp/\tau$ there.
\end{enumerate}
\end{corollary}

\begin{proof}
(a) Set \(\varpi\equiv 1\) in Proposition~\ref{prop:mono}. Then \(\varpi''=0\), and \(D^\chi\ge 0\) by \eqref{eq:chi}.

(b) For \(t_1<t_2\), Proposition~\ref{prop:mono}(a) with \(\varpi\equiv 1\) and with \(\varpi(\theta)=\theta^2\), and Proposition~\ref{prop:mono}(b) with \(\varpi\equiv 1\), yield
\[
\int_{t_1}^{t_2}\!\!\int|\cS|^2\rho\le\int\rho\,d\mu_{t_1},\qquad
2\int_{t_1}^{t_2}\!\!\int|H|^2\rho\le\int\theta^2\rho\,d\mu_{t_1},\qquad
\int_{t_1}^{t_2}\!\!\int D^\chi\rho\le\int\rho^\chi\,d\mu_{t_1},
\]
Here, non-negative integrand contributions at the point \(t_2\) are dropped. Using the estimate \(\chi\le 1\) and Lemma~\ref{lem:tails}(b), these quantities are majorized by \(2^nD_0/\omega_n\), \(C_\theta^2 2^nD_0/\omega_n\), and \(2^nD_0/\omega_n\), respectively. Taking \(t_1\to-\infty\) and using monotone convergence gives (b).

(c) If \(z_{\hat y}=4\tau\theta\) and \(\cS=0\) on \(\Sigma\times[t_1,t_2]\), then \(v=0\) and \(D^\chi=0\) there, so the integral is constant by Proposition~\ref{prop:mono}(b). Conversely, if it is constant, then \(\int_{t_1}^{t_2}\int D^\chi\rho=0\). The function \(D^\chi\rho\) is continuous and non-negative, and \(\rho>0\), so \(D^\chi=0\) on \(\Sigma\times[t_1,t_2]\). Since \(\chi+16\chi''>0\) and \(v\chi'(v)=-2av^2\chi(v)\), this means \(\cS=0\) and \(v=0\), that is, \(H=-(\overline\nabla f_{\hat y})^\perp/\tau\) and \(z_{\hat y}=4\tau\theta\). The second statement is proved in the same way with Proposition~\ref{prop:mono}(a).
\end{proof}

In the equality case each centred and rescaled slice of the flow is an exactly centred self-shrinker, which is complete, properly immersed and has bounded Legendrian angle. The rigidity theorem of \cite{cqz} is stated for connected and oriented self-shrinkers with a single-valued angle, so we apply it on each component, after normalizing the additive constant of the angle there as in \cite[Remark~4.10]{ChangWuZhang2026ContactBlowup}.

\begin{corollary}\label{cor:equality}
Take a centre $X_*=(\hat y,t_*)$, $t_1<t_2<\min\{t_*,0\}$, such that
$t\mapsto\int\rho^\chi_{X_*}\,d\mu_t$ is constant in $[t_1,t_2]$ and let $\Sigma_l$ be a
connected component of $\Sigma$. Then the Legendrian angle is a constant $\bar\theta_l$
on $\Sigma_l\times[t_1,t_2]$. There exists a Lagrangian subspace $P_l\subset
\C^n$ such that
for all $t\in[t_1,t_2]$, $F_t$ carries $\Sigma_l$ diffeomorphically onto $\ell_{\hat
y}\big(P_l\times\{4(t_*-t)\bar\theta_l\}\big)$.
\end{corollary}

\begin{proof}
Lemma~\ref{lem:symmetries}(a) allows us to make the assumption $\hat y=0$, and according to
Corollary~\ref{cor:mono}(c), we have $z=4\tau\theta$ and $H=-(\overline\nabla f)^\perp/\tau$
for $(\Sigma\times[t_1,t_2])$. Fix some $t\in[t_1,t_2]$, and put
$G:=\delta_{\tau^{-1/2}}\circ F_t$. By the last statement of
Lemma~\ref{lem:symmetries}(c), we have $H_G=-(\overline\nabla f)^\perp$. Also, it is easy
to see $z\circ G=\tau^{-1}z\circ F_t=4\theta$. In addition, $X=2\overline\nabla f+z\overline\xi$,
with normal $\overline\xi$,
\[
H_G-2\theta\,\overline\xi=-(\overline\nabla f)^\perp-\tfrac12z\,\overline\xi
=-\tfrac12X^\perp .
\]
Therefore, $G$ satisfies the self-shrinker equation of \cite[Definition~3.2]{cqz}, with $\theta$ in
place of the Legendrian angle $\theta^{\rm cqz}$ of \cite{cqz}. By
Remark~\ref{rem:hypotheses}(a), we know each of $G|_{\Sigma_l}$ to be complete and properly
immersed. Also note $|\theta|\le C_\theta$.

Suppose first that $\Sigma_l$ is orientable, and orient it. According to
\cite[(2.15)]{cqz}, the local branches of $\theta^{\rm cqz}$ satisfy
$H_G=\overline\Phi\nabla\theta^{\rm cqz}$. As a result,
the function $e^{\sqrt{-1}(\theta-\theta^{\rm cqz})}$ is constant
on the connected manifold $\Sigma_l$, and $\theta^{\rm cqz}:=\theta-a_l$
is a single-valued branch for
some constant $a_l$. The vertical translation $\tau_{-4a_l}$ is a
left translation, so it preserves $\theta^{\rm cqz}$, and
along $\tau_{-4a_l}\circ G|_{\Sigma_l}$ we have $z=4\theta-4a_l=4\theta^{\rm cqz}$.
Finally, by \cite[Proposition~3.3(i)]{cqz}, $\tau_{-4a_l}\circ G|_{\Sigma_l}$ is a complete properly
immersed Legendrian self-shrinker whose $\theta^{\rm cqz}=\theta-a_l\ge-C_\theta-a_l$ is bounded below. From
\cite[Theorem~A]{cqz} it follows that $\theta^{\rm cqz}$ is constant
and the image is a Legendrian plane $P_l\times\{4\theta^{\rm cqz}\}$, with $P_l$
a Lagrangian subspace. Hence $\theta$ is a constant
$\bar\theta_l$ on $\Sigma_l$, and
$G(\Sigma_l)=P_l\times\{4\bar\theta_l\}$. The map $G|_{\Sigma_l}$ onto this plane is a
proper local diffeomorphism, hence a covering map, and it is injective because the plane is
simply connected and $\Sigma_l$ is connected.

If $\Sigma_l$ were not orientable, its orientation double cover would be connected, and
its composition with $G$ would satisfy all the hypotheses used above. It would therefore be a diffeomorphism onto a plane, which is impossible, since it is invariant under the non-trivial deck transformation.
This is the argument of
\cite[proof of Corollary~4.11]{ChangWuZhang2026ContactBlowup}.

Therefore, for each \(t\in[t_1,t_2]\), \(F_t=\delta_{\tau^{1/2}}\circ G\) realizes a diffeomorphism from \(\Sigma_l\) onto \(P_l\times\{4\tau\bar\theta_l\}\). On \(\Sigma_l\times[t_1,t_2]\), \(\theta\) becomes constant in space, which means \(\partial_t\theta=\Delta\theta=0\); therefore, \(\partial_tF=H-2\theta\overline\xi=-2\bar\theta_l\overline\xi\) is vertical. Hence \(\pi\circ F_t\) does not depend on \(t\), and neither does \(P_l\).
\end{proof}

\subsection{Entropies and angle measures}\label{subsec:entropies}
By Corollary~\ref{cor:mono}(a), the Gaussian integrals have limits as $t\to-\infty$. The next proposition shows that these limits, and the corresponding limits weighted by functions of the Legendrian angle, do not depend on the centre, and that they are limits of the rescaled integrals along every sequence $\lambda_i\to0$ at every negative time.

\begin{proposition}\label{prop:entropy} Let $F,\theta$ be an ancient solution, with $C_\theta$, $D_0$ constants.
\begin{enumerate}[(a)]
\item For every centre $X_*$, for all $\varpi\in C^0(\R)$, the limits
\[
\nu^\perp(\varpi):=\lim_{t\to-\infty}\int\varpi(\theta)\rho_{X_*}\,d\mu_t,\qquad
\nu(\varpi):=\lim_{t\to-\infty}\int\varpi(\theta)\rho^\chi_{X_*}\,d\mu_t
\] exist and are $X_*$ independent. They give Radon measures $\nu\le\nu^\perp$ on
$[-C_\theta,C_\theta]$.
\[
\Theta_{-\infty}:=\nu([-C_\theta,C_\theta])\ \le\
\Theta^\perp_{-\infty}:=\nu^\perp([-C_\theta,C_\theta])\ \le\ \frac{2^nD_0}{\omega_n} .
\]
\item Take $\lambda_i\to0$. Let $\mu^i_s,\fm^i_s$ as in
Definition~\ref{def:blowdown}. Then for all $s<0$, for all $\varpi\in C^0(\R)$,
\[
\nu^\perp(\varpi)=\lim_{i\to\infty}\int\varpi(\theta)\rho_s(w)\,d\fm^i_s,\qquad
\nu(\varpi)=\lim_{i\to\infty}\int\varpi(\theta)\rho_s(w)\,\chi\big(z/|s|-4\theta\big)\,
d\fm^i_s .
\] Specifically $\Theta^\perp_{-\infty}=\lim_i \int\rho_s\,d\mu^i_s$.
\end{enumerate}
\end{proposition}

\begin{definition}\label{def:entropy}
The \textit{contact entropy} and the \textit{transverse entropy} of $F$ are $\Theta _{-\infty }$ and $\Theta ^\perp _{-\infty }$, respectively. The \textit{angle measure} and \textit{transverse angle measure} are $\nu$ and $\nu^{\perp }$, respectively.
\end{definition}

The transverse entropy is the backward limit of the Gaussian integrals of the projected area measures, in which all heights are counted; it does not depend on the centre (see Proposition~\ref{prop:entropy}(a)). On the other hand, in the contact entropy, the weight $\chi(v_{X_*})$ concentrates these integrals on the sheets with $z_{\hat y}\approx4\tau\theta$ at the scale $\tau$, that is, on the sheets whose heights agree with their Legendrian angles.

\begin{proof}[Proof of Proposition~\ref{prop:entropy}]
\emph{Existence.} Given a centre $X_*$, we take $t_2<\min\{t_*,0\}$, and select $\varpi\in C^2(\R)$. For $t_1<t_1'\le t_2$, it follows from Proposition~\ref{prop:mono} and the estimates obtained in Step~4 in its proof that
\[
\Big|\int\varpi(\theta)\rho^\chi\,d\mu_{t_1}-\int\varpi(\theta)\rho^\chi\,d\mu_{t_1'}\Big|
\le C\|\varpi\|_2\int_{t_1}^{t_1'}\!\!\int\big(D^\chi+|H|^2+|\cS|^2\big)\rho\,d\mu_t\,dt ,
\]
here the constant $C$ depends only on $a$. In turn, the previous relation together with part (b) of Corollary~\ref{cor:mono} implies that the right-hand side tends to $0$ as $t_1'\to-\infty$.
Hence $\int\varpi(\theta)\rho^\chi\,d\mu_t$ converges as $t\to-\infty$, and in the same way $\int\varpi(\theta)\rho\,d\mu_t$ converges. For $\varpi\in C^0(\R)$ we approximate $\varpi$ uniformly on $[-C_\theta,C_\theta]$ by polynomials; since $\int\rho^\chi\,d\mu_t\le\int\rho\,d\mu_t\le2^nD_0/\omega_n$ for all $t$, by Lemma~\ref{lem:tails}(b), the limits exist for $\varpi$ as well. They are positive linear functionals of $\varpi|_{[-C_\theta,C_\theta]}$, so they are given by Radon measures $\nu$ and $\nu^\perp$ on $[-C_\theta,C_\theta]$. Since $0<\chi\le1$ we conclude that $\nu\le\nu^\perp$ and each measure $\nu,\ \nu^\perp$ has a mass no greater than $2^nD_0/\omega_n$.

\emph{Independence of the centre.} Due to part (a) of Lemma~\ref{lem:symmetries}, we can assume one of the centres equals to $X_*=(0,t_*)$. Now given any centre in form of $X_*'=(\hat y,t_*')$ such that $\hat y= (\hat a,\hat b,\hat c)$, $\hat w=(\hat a,\hat b)$ we will denote their corresponding quantities via $\rho, v$ and $\rho', v'$, respectively; further for convenience $\tau:=t_*-t$, $\tau'=t_*'-t$. Fix $r>0$ and consider the set $\cO_r(t):=\{|w|\le r\tau^{1/2}\}$.
As it follows from \eqref{eq:centred},
\[
\log\frac{\rho'}\rho=\frac n2\log\frac\tau{\tau'}+\frac{|w|^2}{16\tau}-\frac{|w-\hat
w|^2}{16\tau'},
\]
as well as on $\cO_r(t)$,
\[
\Big|\frac{|w|^2}{16\tau}-\frac{|w-\hat w|^2}{16\tau'}\Big|
\le\frac{r^2|t_*-t_*'|}{16\tau'}+\frac{2r\tau^{1/2}|\hat w|+|\hat w|^2}{16\tau'} .
\]
Hence, $\sup_{\cO_r(t)}|\rho'/\rho-1|\to 0$ as $t\to -\infty$. In addition, from the same \eqref{eq:centred} we get
\begin{gather*}
v'=\frac{z-\hat c-\frac12(\hat b\cdot x-\hat a\cdot y)-4\tau'\theta}{\tau'}=\kappa
v+\eps,\\
\kappa:=\frac\tau{\tau'},\qquad
\eps:=-\frac{\hat c+\frac12(\hat b\cdot x-\hat a\cdot y)+4(\tau'-\tau)\theta}{\tau'} .
\end{gather*}
On $\cO_r(t)$ we have $|\eps|\le\big(|\hat c|+\frac12|\hat w|r\tau^{1/2}+4|t_*'-t_*|C_\theta\big)/\tau'$, which tends to $0$, and $\kappa\to1$. Applying Lemma~\ref{lem:chi}, we see that $\sup_{\cO_r(t)}|\chi(v')-\chi(v)|\to0$. For sufficiently negative $t$ each point satisfying $|w|>r\tau^{1/2}$ also satisfies $|w-\hat w|\ge\frac r2\tau'^{1/2}$. Therefore, by Lemma~\ref{lem:tails}(c), the integrals of $\rho$ and of $\rho'$ over the complement of $\cO_r(t)$ are bounded by $2^{3n/2}(D_0/\omega_n)e^{-r^2/128}$. Together with Lemma~\ref{lem:tails}(b) this yields
\[
\limsup_{t\to-\infty}\Big|\int\varpi(\theta)\rho'\chi(v')\,
d\mu_t-\int\varpi(\theta)\rho\chi(v)
\,d\mu_t\Big|\le2\|\varpi\|_0\,2^{3n/2}\frac{D_0}{\omega_n}e^{-r^2/128},
\]
and the same bound without the factors $\chi$. Since $r$ is arbitrary, the limits agree.

(b) Let $s<0$ and introduce $t_i:=\lambda_i^{-2}s$, $i\in\N$. Using then Lemma~\ref{lem:scaling} with centre $(0,0)$ we derive
\[
\int\varpi(\theta)\rho_{(0,0)}\,d\mu_{t_i}=\int\varpi(\theta)\rho_s(w)\,d\fm^i_s,\qquad
\int\varpi(\theta)\rho^\chi_{(0,0)}\,d\mu_{t_i}=\int\varpi(\theta)\rho_s(w)\,
\chi\big(z/|s|-4\theta\big)\,d\fm^i_s ,
\]
Consequently the desired statement is proved as an application of (a).
\end{proof}

\subsection{Densities at points of the flow}\label{subsec:densities}
As the scale tends to zero, the local contact Gaussian integral around a sheet through a point of the flow has lower limit at least $1$, and so has the local transverse integral around each sheet over the same transverse point. By monotonicity this gives lower bounds at all scales, and hence for the entropies.

\begin{proposition}\label{prop:density}
Suppose $(F,\theta)$ is an ancient solution, $t_*<0$, and $x_1,\ldots,x_k\in\Sigma$ distinct points such that $\pi(F_{t_*}(x_j))=\pi(F_{t_*}(x_1))$, $1\le j\le k$. Let $q:=F_{t_*}(x_1)$. Then, for each $\sigma>0$,
\[
\int\rho^\chi_{(q,t_*)}\,d\mu_{t_*-\sigma}\ge1,\qquad
\int\rho_{(q,t_*)}\,d\mu_{t_*-\sigma}\ge k .
\] 
Consequently, $\Theta_{-\infty}\ge1$ and $\Theta^\perp_{-\infty}\ge k$. In particular, $\Sigma$ has at most $\lfloor\Theta_{-\infty}\rfloor$ connected components, and, for every $t<0$, every Reeb orbit has at most $\lfloor\Theta^\perp_{-\infty}\rfloor$ preimages under $F_t$.
\end{proposition}

\begin{proof}
By Lemma~\ref{lem:symmetries}(a) we can assume that $q=0$ and then $\pi(F_{t_*}(x_j))=0$
for
all $j$. The two integrals are non-decreasing in $\sigma$ by
Corollary~\ref{cor:mono}(a) and
therefore we only need to control the infimum of the integrals as
$\sigma\to0$.
Given $j$ and a chart for $\Sigma$ with a centre at $x_j$, we can send a
neighbourhood $\cU_j$ around $x_j$ to a ball $\{p\in\R^n:|p|<r_0\}$. We can
select
$r_0$ small enough so that $\cU_1,\dots,\cU_k$ are disjoint. Let $\bar
w(p,t):=\pi(F(p,t))$ and
$\bar w_{t_*}:=\bar w(\cdot,t_*)$. Let $J(p,t)$ denote the
density of
$\mu_t$ with respect to $dp$ and let $L:=(d\bar w_{t_*})_0$. As
$F_{t_*}$ is a
Legendrian immersion $L$ is injective and the image is a Lagrangian subspace
$P_j$. The
flow is smooth on the compact set $\{|p|\le r_0/2\}\times[t_*-\sigma_0,t_*]$
for some
$\sigma_0>0$. (Constants $C$ below can depend on the flow on this set.) As
$\bar
w(0,t_*)=0$ we have for $|p|\le r_0/2$ and
$0<\sigma\le\sigma_0$
\begin{equation}\label{eq:w-expansion}
|\bar w(p,t_*-\sigma)-Lp|\le C(|p|^2+\sigma),\qquad |J(p,t_*-\sigma)-J(0,t_*)|\le
C(|p|+\sigma) .
\end{equation}

\emph{The transverse kernel.} For $\rho:=\rho_{(0,t_*)}$ and the substitution
$p=\sigma^{1/2}\hat p$ we find
\[
\int_{\cU_j}\rho\,d\mu_{t_*-\sigma}\ \ge\int_{\{|\hat p|<r_0/(2\sigma^{1/2})\}}(4\pi)^{-n/2}
\exp\Big(-\frac{|\bar w(\sigma^{1/2}\hat p,t_*-\sigma)|^2}{16\sigma}\Big)
J(\sigma^{1/2}\hat p,t_*-\sigma)\,d\hat p .
\]
By \eqref{eq:w-expansion} as $\sigma\to0$
$\sigma^{-1/2}\bar w(\sigma^{1/2}\hat p,t_*-\sigma)\to L\hat
p$ and
$J(\sigma^{1/2}\hat p,t_*-\sigma)\to J(0,t_*)$ for every
$\hat p$.
By Fatou's lemma and the area formula for $L$
\[
\liminf_{\sigma\to0}\int_{\cU_j}\rho\,d\mu_{t_*-\sigma}\ge\int_{\R^n}(4\pi)^{-n/2}
e^{-|L\hat p|^2/16}J(0,t_*)\,d\hat p=\int_{P_j}(4\pi)^{-n/2}e^{-|w|^2/16}\,
d\cH^n_{g_0}=1 ,
\]
for Section~\ref{subsec:model}. (Note that $J(0,t_*)$ is the Jacobian of $L$
for $g_0$,
because $\pi$ is isometric on horizontal vectors.) Summing over $j$,
$\liminf_{\sigma\to0}\int\rho\,d\mu_{t_*-\sigma}\ge k$.

\emph{The contact kernel.} Now we put $j=1$ and let
$u(p,t):=z(F(p,t))-4(t_*-t)\theta(p,t)$ denote the caloric height of the centre $(0,t_*)$,
therefore $v=u/\sigma$ for the moment $t=t_*-\sigma$. We assert the following.
\begin{equation}\label{eq:u-expansion}
|u(p,t_*-\sigma)|\le C\big(|p|^3+\sigma|p|+\sigma^2\big)
\qquad\text{for }|p|\le r_0/2,\ 0<\sigma\le\sigma_0 .
\end{equation}
Let us first take $\sigma=0$. Then $u(p,t_*)=z(F(p,t_*))$, and $u(0,t_*)=z(q)=0$.
$F_{t_*}$ being Legendrian, $d(z\circ F_{t_*})=-2F_{t_*}^*\overline\beta$, from
$\overline\beta=\frac12\iota_{\fr}\omega_0$ we have
\[
\big(F_{t_*}^*\overline\beta\big)_p(e)=\tfrac12\,\omega_0\big(\bar w(p,t_*),
(d\bar w_{t_*})_pe\big),\qquad
e\in\R^n .
\]
The range of $(d\bar w_{t_*})_p$ is Lagrangian, therefore
$\omega_0\big((d\bar w_{t_*})_pp,(d\bar w_{t_*})_pe\big)=0$. From the Taylor formula with the
centre at the point $p$ we obtain $|\bar w(p,t_*)-(d\bar w_{t_*})_pp|\le C|p|^2$, therefore
we have $|d(z\circ F_{t_*})_p|\le C|p|^2$. We integrate it along the $0\to p$
segment and obtain $|u(p,t_*)|\le C|p|^3$.

After that,
$\partial_tu=dz(\partial_tF)+4\theta-4(t_*-t)\partial_t\theta$,
while $dz(\partial_tF)=dz(H)-4\theta$, since $dz(\overline{\xi})=2$.
Further,
$\overline\nabla z=4\overline\Phi\,\overline\nabla f+2\overline{\xi}$ and $\overline g(H,\overline{\xi})=0$
entail $|dz(H)|\le4|\overline\nabla f||H|=|w||H|$. According to \eqref{eq:w-expansion},
we have $|w(F(p,t))|\le C(|p|+t_*-t)$, so $|\partial_tu(p,t)|\le C(|p|+t_*-t)$. Integration
on $[t_*-\sigma,t_*]$ proves \eqref{eq:u-expansion}.

It follows from \eqref{eq:u-expansion} that $v(\sigma^{1/2}\hat{p},t_*-\sigma)=\sigma^{-1}u(\sigma^{1/2}\hat{p},t_*-\sigma)\to0$
at any $\hat{p}$, therefore $\chi(v)\to1$. Then Fatou's lemma ensures that
$\liminf_{\sigma\to0}\int_{\cU_1}\rho^\chi\,d\mu_{t_*-\sigma}\ge1$.

In such a way we prove the required two lower bounds on $\Theta_-^*$.

\smallskip
{\scshape Consequences.}
From Proposition \ref{prop:entropy}.(a), we obtain that
the limit values as $\sigma\to\infty$ satisfy the inequalities:
$\Theta_{-\infty}\ge1$ and $\Theta_{-\infty}^\perp\ge k$. Since the
pre-images of a Reeb orbit are points as in the statement, the upper bound for their number follows.
Finally, let $\Sigma_1,\dots,\Sigma_k$ be distinct connected components of $\Sigma$. By Remark~\ref{rem:hypotheses}(c),
every restriction $F|_{\Sigma_l}$ is an ancient solution, so that its contact entropy is at least $1$.
Then for any fixed centre the value $\int\rho^\chi\,d\mu_t$ is at least
the sum of the integrals over those parts ($l\le k$). Each of these
increases to the contact entropy of $F|_{\Sigma_l}$ as $t\to-\infty$,
due to Corollary~\ref{cor:mono}(a). Hence $\Theta_{-\infty}\ge k$, and $\Sigma$ has at most
$\lfloor\Theta_{-\infty}\rfloor$ components.
\end{proof}

\subsection{The structure of contact blow-downs}\label{subsec:structure}
We now describe the contact blow-downs of an ancient solution. Consider an integral varifold \(C\) in \(\mathbb{C}^n\) such that the approximate tangent planes \(P\) of \(C\) have the property \(\overline\beta|_P=0\) almost everywhere and let \(\bar z \in\mathbb{R}\). Define \(C\times\{\bar z\} = \left[w\mapsto(w,\bar z)\right]_*C\). The derivative map will identify each of those spaces \(P\) to the corresponding lifted horizontally plane in an isometry fashion; thus, the weight of \(C\times\{\bar z\}\) is \(\|C\|\times\delta_{\bar z}\). Note that, this holds for all the Lagrangian cones that have a vertex of \(0\), since the tangent planes of those contain the position vector \(\fr(w)\), and \(\overline\beta=\frac12\iota_{\fr}\omega_0\) vanishes on Lagrangian planes containing it. If \(C\) is an integral varifold in the pair \((\mathbb{C}^n,g_0)\), then let \(\Theta(\|C\|,0)\) stand for its density at zero relative to the \(g_0\) balls.

\begin{theorem}\label{thm:structure}
Given an ancient solution $(F,\theta)$ with constants $C_\theta$ and $D_0$, and assuming $\lambda_i\to0$,
after passing to a subsequence, there exist an integer $N\ge1$, angles $\bar\theta_1<\dots<\bar\theta_N$
in the interval $[-C_\theta,C_\theta]$, and non-zero stationary integral Lagrangian
cones $C_1,\dots,C_N$ in $(\C^n,g_0)$ with vertex $0$ such that the following conditions hold.
\begin{enumerate}[(i)]
\item For all $s<0$,
\[
\fm^i_s\to\fm_s:=\sum_{j=1}^N\big(\|C_j\|\times\delta_{4|s|\bar\theta_j}\big)\otimes
\delta_{\bar\theta_j},\qquad
\mu^i_s\to\mu_s:=\sum_{j=1}^N\|C_j\|\times\delta_{4|s|\bar\theta_j} .
\]
\item For all $s<0$, the lifted cones $C_j\times\{4|s|\bar\theta_j\}$ are stationary
integral Legendrian varifolds in $(\Hn,\overline g)$. For almost all $s<0$, the varifolds
associated with $F^i_s$ converge to $V_s:=\sum_jC_j\times\{4|s|\bar\theta_j\}$.
\item Vertex densities $m_j:=\Theta(\|C_j\|,0)$ are $m_j=\int\rho_s\,d\|C_j\|\ge1$ for all
$s<0$, and $m_j=1$ if and only if $C_j$ is a multiplicity one Lagrangian plane. Also,
\[
\nu=\sum_{j=1}^Nm_j\,\delta_{\bar\theta_j},\qquad \Theta_{-\infty}=\sum_{j=1}^Nm_j .
\]
\end{enumerate}
In particular, $N$, $\bar\theta_j$, and $m_j$ are uniquely determined by the angle measure
$\nu$. They are independent from $(\lambda_i)$ and its subsequence.
\end{theorem}

Part (i) is valid at every negative time. The heights \(4|s|\bar\theta_j\) are those of exactly centred self-shrinkers, \(z=4|s|\theta\), as per Corollary~\ref{cor:mono}(c), since the sheet evolves at the vertical velocity \(-4\bar\theta_j\) corresponding to the sheet’s individual Legendrian angle.

The proof now commences. Firstly, we prove the dissipation of the monotone quantities is zero in the limit (Lemma~\ref{lem:dissipation}). The transport identity helps us control the measures at any time (Lemma~\ref{lem:transport}) whereas Allard’s compactness theorem allows us to control the varifolds at almost every time (Lemma~\ref{lem:varifold}). Using static results in Lemma~\ref{lem:static}, we decompose the limits in terms of the lifted cones and finally, using Lemma~\ref{lem:no-loss}, we match the density of these lifted cones with the angle measures.

We use the notation \(H_i\) for the mean curvature vector of the rescaled flows \(F^i\) of Definition~\ref{def:blowdown}. In particular, for each \(F^i_s\), we define \(\mu_{i,s}:=\mu_{F^i_s}\) and
\[
\cS_i:=H_i+\frac{(\overline\nabla f)^\perp}{|s|},\qquad v_i:=\frac z{|s|}-4\theta^i_s .
\]

\begin{lemma}\label{lem:dissipation}
For every compact interval $J\subset(-\infty,0)$ and for all $R>0$,
\[
\lim_{i\to\infty}\int_J\int_{(F^i_s)^{-1}\{|w|\le R\}}\big(|H_i|^2+|\cS_i|^2+|v_i\chi'(v_i)|
\big)\,d\mu_{i,s}\,ds=0 .
\]
\end{lemma}

\begin{proof}
Let \(J=[s_1,s_2]\).
For any \(s\in J\) and \(|w|\le R\), we get
\(\rho_s(w)\ge c:=(4\pi|s_1|)^{-n/2}e^{-R^2/(16|s_2|)}\), while \(|s|\le|s_1|\).
Thus, our integral will be majorized by \(c^{-1}\max\{1,|s_1|\}\) times
\[
\int_{s_1}^{s_2}\!\!\int\Big(|H_i|^2+|\cS_i|^2+\frac{|v_i\chi'(v_i)|}{|s|}\Big)\rho_s\,
d\mu_{i,s}\,ds
=\int_{\lambda_i^{-2}s_1}^{\lambda_i^{-2}s_2}\!\!\int\Big(|H|^2+|\cS|^2
+\frac{|v\chi'(v)|}\tau\Big)
\rho\,d\mu_t\,dt ,
\]
by Lemma~\ref{lem:scaling}; for \(\rho,v,\cS\) one takes the corresponding functions with respect to \((0,0)\).
As \(|v\chi'(v)|/\tau\le D^\chi\), this expression is majorized by the integral of \((|H|^2+|\cS|^2+D^\chi)\rho\) on \((-\infty,\lambda_i^{-2}s_2]\), which tends to zero as \(i\to\infty\) according to Corollary~\ref{cor:mono}(b); indeed, \(\lambda_i^{-2}s_2\to-\infty\) as \(i\to\infty\).
\end{proof}

In the flow equation $-2\theta\,\overline\xi$ is the term due to Reeb, and its 
contribution to $\partial_tz$ is
$-4\theta$. The shear drift on $\Hn\times\R$ is such
that
\[
\mathrm{Sh}_\sigma(w,z,\theta):=(w,\,z-4\sigma\theta,\,\theta),\qquad \sigma\in\R,
\]
and that
$\mathrm{Sh}_\sigma\circ\mathrm{Sh}_{\sigma'}
=\mathrm{Sh}_{\sigma+\sigma'}$. The following lemma says that, up to an error controlled
by the mean curvature, the measures
$\fm^i_s$ are transported by these maps.

\begin{lemma}\label{lem:transport}
Fix \(Q\in C^2_c(\Hn\times\R)\) and select \(R_Q,Z_Q\) with \(\spt Q\subset\{|w|\le R_Q,\ |z|\le Z_Q\}\times\R\). Let \(s_0,s<0\) and use \(J\) to stand for the closed interval with endpoints \(s_0\) and \(s\). With \(K:=\{|w|\le R_Q,\ |z|\le Z_Q+4|s-s_0|C_\theta\}\) it follows that
\[
\big|\fm^i_s(Q)-\fm^i_{s_0}(Q\circ\mathrm{Sh}_{s-s_0})\big|\le
C\int_J\int_{(F^i_r)^{-1}(K)}\big(|H_i|+|H_i|^2\big)\,d\mu_{i,r}\,dr ,
\]
with \(C=C(Q,|s-s_0|,C_\theta)\).
\end{lemma}

\begin{proof}
For \(r\in J\) set \(Q_r(w,z,\theta):=Q\left(w,z+4(r-s)\theta,\theta\right)\). Therefore, \(Q_s=Q\) and \(Q_{s_0}=Q\circ\mathrm{Sh}_{s-s_0}\). If \(|\theta|\le C_\theta\) and \(Q_r(w,z,\theta)\ne0\), then \((w,z)\in K\). This together with \(|\theta^i|\le C_\theta\) shows that \(Q_r(F^i_r,\theta^i_r)\) equals zero outside the compact set \((F^i_r)^{-1}(K)\). Hence, differentiating under the integral sign is justified and integration by parts is possible. Indeed, applying the identities \(\partial_rF^i=H_i-2\theta^i\overline\xi\), \(\overline\xi=2\partial_z\), \(\partial_rd\mu_{i,r}=-|H_i|^2d\mu_{i,r}\) and \(\partial_r\theta^i=\Delta\theta^i\), we get 
\begin{multline*}
\frac d{dr}\fm^i_r(Q_r)=\fm^i_r\big(\partial_rQ_r-4\theta\,\partial_zQ_r\big)\\
+\int\Big(d_xQ_r(H_i)-d_x(\partial_\theta Q_r)\big(dF^i_r(\nabla\theta^i)\big)
-\partial_\theta^2Q_r\,|\nabla\theta^i|^2-Q_r|H_i|^2\Big)\,d\mu_{i,r},
\end{multline*} 
where \(d_x\) is the derivative in \((w,z)\) variable and all \(Q_r\) functions are evaluated in the point \((F^i_r,\theta^i_r)\). Taking into account that \(\partial_rQ_r=4\theta\,\partial_zQ_r\), we conclude that the first term vanishes. Also, \(|dF^i_r(\nabla\theta^i)|=|\nabla\theta^i|=|H_i|\). Additionally, the derivatives of \(Q_r\) up to order two are bounded in terms of \(Q\), \(|s-s_0|\) and \(C_\theta\) on \(K\times[-C_\theta,C_\theta]\). Integrating over \(J\) gives the claim.
\end{proof}

\begin{lemma}\label{lem:every-time} Assume that there is a subsequence along which $\fm^i_{s_0}\to\fm_{s_0}$, for some $s_0<0$. Then, still along the same subsequence, $\fm^i_s\to\fm_s:=(\mathrm{Sh}_{s-s_0})_\#\fm_{s_0}$, $\forall s<0$, and $\mu^i_s\to\mu_s$, the first marginal of $\fm_s$. In particular $\fm_s=(\mathrm{Sh}_{s-s'})_\#\fm_{s'}$, $\forall s,s'<0$.
\end{lemma}

\begin{proof}
Let $Q\in C^2_c(\Hn\times\R)$. The Cauchy--Schwarz inequality and
$\mu_{i,r}\big((F^i_r)^{-1}(K)\big)\le D_0R_Q^n$ imply that the right-hand side of
Lemma~\ref{lem:transport} is bounded by
$C\big((D_0R_Q^n|J|)^{1/2}\eps_i^{1/2}+\eps_i\big)$, where $\eps_i$ is the integral
of $|H_i|^2$ over $J$ and $(F^i_r)^{-1}(K)$. By Lemma~\ref{lem:dissipation}
$\eps_i\to0$. Let $\kappa_0\in C_c(\R)$ such that $\kappa_0=1$ on $[-C_\theta,C_\theta]$.
Since all the measures $\fm^i_{s_0}$, $\fm_{s_0}$ are supported on $\Hn\times[-C_\theta,C_\theta]$
and $\kappa_0(\theta)\,Q\circ\mathrm{Sh}_{s-s_0}$ is continuous with compact support
\[
\fm^i_{s_0}(Q\circ\mathrm{Sh}_{s-s_0})=\fm^i_{s_0}\big(\kappa_0(\theta)\,Q\circ
\mathrm{Sh}_{s-s_0}\big)\to\fm_{s_0}(Q\circ\mathrm{Sh}_{s-s_0}),
\]
which implies $\fm^i_s(Q)\to\fm_s(Q)$. In $C_c(\Hn\times\R)$ any function is a uniform
limit of functions from $C^2_c$ with supports on some fixed compact set, and
$\fm^i_s(\{|w|<R\}\times\R)\le D_0R^n$. So $\fm^i_s\to\fm_s$. $\kappa_0(\theta)\gamma(w,z)$
is continuous with compact support for $\gamma\in C_c(\Hn)$ and we get convergence
of $\mu^i_s$. The last claim holds since $\mathrm{Sh}_\sigma\circ\mathrm{Sh}_{\sigma'}=
\mathrm{Sh}_{\sigma+\sigma'}$.
\end{proof}

There is no need for any time derivative in the varifold requirements: it suffices for the mean curvature to go to zero at a fixed time point. Since the metric $\overline g$ is fixed, Allard's compactness theorem applies after one isometric embedding.

\begin{lemma}\label{lem:varifold}
Let $G_i\colon\Sigma\to\Hn$ be proper Legendrian immersions, and put
$m_i:=(G_i)_\#\mu_{G_i}$. Suppose that $m_i(\{|w-w_0|<R\})\le D_0R^n$ for all $w_0$ and $R$,
that $m_i\to m$ weakly, and that $\int_{G_i^{-1}(K)}|H_{G_i}|^2\,d\mu_{G_i}\to0$ for every
compact $K\subset\Hn$. Then $m$ is the weight of a stationary integral varifold $V$ in
$(\Hn,\overline g)$ whose approximate tangent planes are Legendrian at $\|V\|$-almost every
point, and the varifolds of $G_i$ converge to $V$ as Radon measures on the Grassmann bundle
$G_n(T\Hn)$.
\end{lemma}

\begin{proof}
Let $V_i$ be the varifold of $G_i$. For $Y\in C^1_c(\Hn,T\Hn)$ we have $Y\circ G_i$ has compact
support in $\Sigma$ because $G_i$ is proper. So there is no boundary term in the first variation
formula and
\[
\delta V_i(Y)=\int\mathrm{div}_SY\,dV_i(x,S)=-\int\big\langle H_{G_i},Y\circ G_i\big\rangle
\,d\mu_{G_i},
\]
and by Cauchy--Schwarz we have $|\delta V_i(Y)|\le\sup|Y|\,m_i(\spt Y)^{1/2}\big(\int_{G_i^{-1}(\spt
Y)}|H_{G_i}|^2\big)^{1/2}\to0$. The masses of $V_i$ are locally bounded (area bound).

\emph{Local compactness.} We use a single isometric embedding as in the proof of
\cite[Proposition~4.2(c)]{PaperI}. Here the metric $\overline g$ is
fixed. Let $O_0\Subset O_1\Subset\Hn$ open. For a compact domain $D\subset\Hn$
(smooth boundary) and $\overline O_1\subset\mathrm{int}\,D$, consider the double $M$ of $D$
and a Riemannian metric $h$ on $M$ which agrees with $\overline g$ on some neighbourhood
of $\overline O_1$ in first copy of $D$. We identify $O_1$ with its copy in $M$. Now from
the Nash embedding theorem \cite{gu89} there exists a smooth isometric embedding
$u\colon(M,h)\to\R^N$. The compact $u(M\setminus O_1)$ is disjoint with
$u(\overline O_0)$. Therefore there exists an open $U\subset\R^N$ such that
$u(\overline O_0)\subset U$ and $U\cap u(M)\subset u(O_1)$. Define $W_i:=u_\#(V_i\llcorner O_1)$
as an integral varifold in $U$. Let $X\in C^1_c(U,\R^N)$. Consider the vector field $Y$ on
$M$ defined by $du(Y)=X^T$ (tangent part of $X$ to $u(M)$). The support of $Y$ is compact
in $O_1$. Let $S\subset T_xM$ be an $n$-plane, then
\[
\mathrm{div}_{du(S)}X=\mathrm{div}_SY-\big\langle X,\mathrm{tr}_S\mathrm{II}_u\big\rangle ,
\]
where $\mathrm{II}_u$ is the second fundamental form of $u(M)$. Because of the compact
support of $Y$ in $O_1$ there is no boundary term for the restriction to $O_1$ and ($S_i$
being tangent planes for $G_i$),
\[
\delta W_i(X)=\delta V_i(Y)-\int\big\langle X,\mathrm{tr}_S\mathrm{II}_u\big\rangle\,dV_i
=-\int\big\langle X\circ u\circ G_i,\ du(H_{G_i})+\mathrm{tr}_{S_i}\mathrm{II}_u\big\rangle
\,d\mu_{G_i} .
\]
Therefore, for any compact $U'\subset U$ and a compact set $K:=u^{-1}(U')\subset O_1$,
\[
\|\delta W_i\|(U')\le\int_{G_i^{-1}(K)}|H_{G_i}|\,d\mu_{G_i}
+n\,\sup_{u(K)}|\mathrm{II}_u|\,m_i(K) ,
\]
bounded in $i$. The second term does not have to approach zero, and limits in $U$ do not
necessarily have to be stationary; we use only the local bound. Allard's
compactness theorem for integral varifolds \cite[42.7, 42.8]{si83} yields that for any
subsequence of $(W_i)$ there exists a subsequence which converges in $U$ to an integral
varifold $W$. On $U$ the weight of $W$ is $u_\#m$ because $\int\varphi\,d\|W_i\|=\int\varphi\circ
u\,dm_i$ for $\varphi\in C_c(U)$.

And $\varphi\circ u$ extended by 0 is continuous, with compact support, in $\Hn$.
The varifolds $W_i$ have their support in the closed subset in $U\times G(N,n)$
of pairs
$(u(x),du(S))$ with $S\subset T_xM$. The map from $(x,S)$ to
$(u(x),du(S))$ is a homeomorphism of the Grassmann bundle over $M$ to a compact set.
Thus $W=u_\#V'$ with $V'$ an integral varifold in $u^{-1}(U)$ for which $\|V'\|=m$
in $u^{-1}(U)$. And $V_i\to V'$ as Radon measures on the Grassmann bundle over
$u^{-1}(U)\supset O_0$. The weight determines the integral varifold. Accordingly, all subsequences must converge to the same limit, and varifolds built through distinct \(O_0\) and \(O_1\) are identical in their common ranges. Thus, the sequence \((V_i)\) converges to an integral varifold \(V\) of \(\Hn\) such that \(\|V\| = m\).

\textit{The limit.} Because the tangent planes of $G_i$ belong to the closed subset of $G_n(T\Hn)$
consisting of the Legendrian planes, the approximate tangent planes of $V$ are
Legendrian $\|V\|$-almost everywhere. Since the function
$\mathrm{div}_SY$ is continuous on $G_n(T\spt Y)$ for $Y\in C^1_c(\Hn,T\Hn)$ and the masses
of the $V_i$ on $\spt Y$ are bounded, we get $\delta V(Y)=\lim_i\delta V_i(Y)=0$. Hence $V$ is
stationary for $\overline g$.
\end{proof}

The statement below gives the static part of the proof. It is the step of the proof of \cite[Theorem~4.5(iv)]{PaperI} which concerns only the limit varifold.

\begin{lemma}\label{lem:static} Let $V$ be a stationary integral varifold in $(\Hn,\overline g)$ such that,
for $V$-almost every $(x,S)$, the plane $S$ is Legendrian and
$(\overline\nabla f)^{\perp_S}=0$. Suppose that $\spt\|V\|\subset\{|z|\le Z_0\}$ for some $Z_0$, and that
$\|V\|(\{|w|<R\})\le D_0R^n$ for all $R>0$. Then there exist finitely many heights
$\bar z_1<\dots<\bar z_N$ and non-zero stationary integral Lagrangian cones
$C_1,\dots,C_N$ on $(\C^n,g_0)$ with vertex $0$ such that
\[
V=\sum_{j=1}^NC_j\times\{\bar z_j\},
\] And $C_j\times\{\bar z_j\}$ is stationary. Also, $\forall$ $s<0$,
\[
1\le\Theta(\|C_j\|,0)=\int\rho_s\,d\|C_j\|,\qquad
N\le\sum_j\Theta(\|C_j\|,0)=\int\rho_s\,d\|V\|\le\frac{2^nD_0}{\omega_n} .
\]
\end{lemma}

\begin{proof}
\emph{The slices are stationary.} We have $\nabla^Sz=4\overline\Phi\big((\overline\nabla f)^{\perp_S}\big)=0$, for $V$-almost every $(x,S)$,
according to \cite[Lemma~3.1(c)]{PaperI}. If $\varpi\in C^1(\R)$ and $Y\in C^1_c(\Hn,T\Hn)$, then
\[
0=\delta V\big((\varpi\circ z)Y\big)=\int\Big(\varpi(z)\,\mathrm{div}_SY
+\varpi'(z)\langle\nabla^Sz,Y\rangle\Big)dV=\int\varpi(z)\,\mathrm{div}_SY\,dV .
\]
Since for any interval $I\subset\R$, one can approximate its indicator function by functions $\varpi$
with respect to bounded pointwise convergence, $V_I:=V\llcorner\{(x,S):z(x)\in I\}$ is
stationary.

\emph{The projections are stationary integral Lagrangian varifolds.}
Since $\pi$ is isometric on horizontal planes and proper on $\{|z|\le Z_0\}$, the image varifold
$\pi_\#V_I$
forms an integral varifold in $\C^n$. Its multiplicity at every point is the sum of the
multiplicities of $V_I$ over the preimages, while its mass is locally finite by the inequality
$\|V\|(\{|w|<R\})\le D_0R^n$, and its approximate tangent planes are Lagrangian being the image of
Legendrian planes.
If $Y\in C^1_c(\C^n,\C^n)$, let us consider its horizontal lift $\tilde Y$ and choose $\kappa\in
C^\infty_c(\R)$ satisfying the property $\kappa=1$ on $[-Z_0-1,Z_0+1]$. For every horizontal
plane $S$, according to O'Neill's formula for a Riemannian submersion $\pi$, we get $\mathrm{div}_S\tilde Y=(\mathrm{div}_{\pi_*S}Y)\circ\pi$, and
since $\nabla^Sz=0$, for $V$-almost every $(x,S)$, we derive
that $\mathrm{div}_S(\kappa(z)\tilde Y)=\kappa(z)\,\mathrm{div}_S\tilde Y$. As $\kappa(z)=1$ on $\spt\|V_I\|$, therefore
\[
\delta(\pi_\#V_I)(Y)=\int(\mathrm{div}_{\pi_*S}Y)\circ\pi\,dV_I=\delta
V_I\big(\kappa(z)\tilde
Y\big)=0 .
\]

\emph{The projections are cones.}
We know that $\overline\nabla f=\frac12X^{\cH}$, and thus, for $V$-almost every $(x,S)$, $\overline\nabla f$
is tangent to $S$.
The Euler field $\fr=2\pi_*\overline\nabla f$ belongs to the tangent space of $\pi_\#V_I$. For any
function $\gamma\in C^1_c(\C^n)$
and scalar $\lambda>0$, one sets
$\mathcal J(\lambda):=\lambda^{-n}\int\gamma(w/\lambda)\,d\|\pi_\#V_I\|$. Since $\pi_\#V_I$ is stationary, the
variation of $\pi_\#V_I$ in the vector field $\gamma(w/\lambda)\fr$ is zero while for $P$ an $n$-dimensional plane we get that the divergence of $\fr$
equals $n$: $\mathrm{div}_P\fr=n$ as well due to the flatness of metric tensor $g_0$. Since $\fr$ is
tangent to $\pi_\#V_I$, we have
\[
0=\int\Big(n\,\gamma(w/\lambda)+\lambda^{-1}d\gamma_{w/\lambda}(w)\Big)\,d\|\pi_\#V_I\|
=-\lambda^{n+1}\mathcal J'(\lambda) .
\]
We find that the value of $\mathcal J(\cdot)$ does not depend on the scaling parameter $\lambda$: it is a constant function. Hence $\|\pi_\#V_I\|(\lambda A)=\lambda^n\|\pi_\#V_I\|(A)$ for all $\lambda>0$ and Borel sets $A$. An integral varifold is determined by its weight, so $\pi_\#V_I$ is invariant under the dilations. This is the computation \cite[(4.3)]{PaperI}.

\emph{Density and Gaussian integral of a cone.} For a non-zero stationary integral cone
$C$ in $(\C^n,g_0)$ with vertex $0$, we have $\|C\|(\{|w|<R\})=c_CR^n$, where
$c_C=\|C\|(\{|w|<1\})$. The same goes for closed balls. Using the layer-cake formula as
in the proof of Lemma~\ref{lem:tails}(a) (with equality), $\int\rho_s\,d\|C\|=2^nc_C/\omega_n$.
Since the radius-$r$-balls for $g_0$ are $|w|<2r$, we also have $\Theta(\|C\|,0)=2^nc_C/\omega_n$.
The density of $\|C\|$ at a point $x$ is $\le\lim_{r\to\infty}\|C\|(B_{r+|x|_{g_0}}(0))/(\omega_nr^n)=
\Theta(\|C\|,0)$ according to the monotonicity formula in flat space $(\C^n,g_0)$, and $\ge1$
(at almost every point for $\|C\|$). Thus, $\Theta(\|C\|,0)\ge1$.

\emph{Finitely many heights.} According to Lemma~\ref{lem:tails}(a),
$\int\rho_s\,d\|V\|\le2^nD_0/\omega_n$. Thus, $\nu_V=z_\#(\rho_s\|V\|)$ is a finite measure
on
$\R$, although $z_\#\|V\|$ is not necessarily locally finite (since non-zero cones have
infinite mass). Let $I_1,\dots,I_M$ be disjoint open intervals, intersecting the support of
$\nu_V$. Then $\nu_V(I_k)>0$. So $\pi_\#V_{I_k}$ is non-zero stationary integral cone for
every $k$.
\[
M\le\sum_{k=1}^M\int\rho_s\,d\|\pi_\#V_{I_k}\|\le\int\rho_s\,d\|V\|\le\frac{2^nD_0}{\omega_n},
\]
Because $\rho_s$ only depends on $w$. We can separate different points of the support of
$\nu_V$ by disjoint open intervals. Thus, $\nu_V$ has finitely many support points
$\bar z_1<\dots<\bar z_N$, $N\le2^nD_0/\omega_n$. Because $\rho_s>0$, $\|V\|$ is
concentrated
on $z^{-1}(\{\bar z_1,\dots,\bar z_N\})$. Set $C_j=\pi_\#V_{\{\bar z_j\}}$. Then
$V=\sum_jV_{\{\bar z_j\}}$. And $\int\rho_s\,d\|V\|=\sum_j\int\rho_s\,d\|C_j\|$.

{\em The lift.} We have that $V_{\{\bar z_j\}}$ lies in the slice $\{z=\bar
z_j\}$. Its approximate tangent planes are horizontal. The map $w\mapsto(w,\bar z_j)$ is
injective. It isometrically maps the tangent planes of $C_j$ to their horizontal
lift. Thus, $V_{\{\bar z_j\}}=C_j\times\{\bar z_j\}$. This varifold is stationary
by the first step, applied to a small interval around $\bar z_j$.
\end{proof}

The contact Gaussian vanishes for height tending to infinity and hence no Gaussian contact mass is lost as the weak limit is reached even when the height becomes very large on $\Hn$.

\begin{lemma}\label{lem:no-loss}
Let \(s<0\), and suppose that \(\fm^i_s\to\fm_s\) along a subsequence. Then, for every \(\varpi\in C^0(\R)\),
\[
\lim_{i\to\infty}\int\varpi(\theta)\rho_s(w)\chi\big(z/|s|-4\theta\big)\,d\fm^i_s
=\int\varpi(\theta)\rho_s(w)\chi\big(z/|s|-4\theta\big)\,d\fm_s .
\]
\end{lemma}

\begin{proof}
We put $h(w,z,\theta):=\varpi(\theta)\rho_s(w)\chi(z/|s|-4\theta)$. Let $\psi=\zeta^2$ be the
cut-off from Lemma~\ref{lem:cutoff}. As in the proof of Lemma~\ref{lem:every-time}, $\kappa_0(\theta)\psi h$
is continuous with compact support. Hence, $\fm^i_s(\psi h)\to\fm_s(\psi h)$. $(1-\psi)|h|$ is zero
outside of $\{|w|\ge R\}\cup\{|w|\le2R,\ |z|\ge Z\}$. For the second set and $|\theta|\le C_\theta$,
we have $\chi(z/|s|-4\theta)\le e^{-a(Z/|s|-4C_\theta)_+^2}$. $F^i$ is an ancient solution with
constants $C_\theta$, $D_0$ and Lemma~\ref{lem:tails}(c),(d) at the centre $(0,0)$ and at the time $s$.
Hence, we get
\[
\fm^i_s\big((1-\psi)|h|\big)\le\|\varpi\|_0\Big(2^{3n/2}\frac{D_0}{\omega_n}e^{-R^2/(32|s|)}
+(4\pi|s|)^{-n/2}D_0(2R)^ne^{-a(Z/|s|-4C_\theta)_+^2}\Big),
\]
uniformly in $i$. This holds also for $\fm_s$ as $\fm_s(g)\le\liminf_i\fm^i_s(g)$ for all
non-negative continuous functions $g$ on $\Hn\times\R$. The claim follows by taking $Z\to\infty$ and
then $R\to\infty$.
\end{proof}

\begin{proof}[Proof of Theorem~\ref{thm:structure}]
\emph{Step 1: Convergence at every time.} From Definition~\ref{def:blowdown} and the ensuing estimate, the family of measures $\fm^i_{-1}$ are supported in $\Hn\times[-C_\theta,C_\theta]$ and enjoy the property $\fm^i_{-1}(\{|w|<R\}\times\R)\le D_0R^n$. Therefore, there is a subsequence such that $\fm^i_{-1}\to\fm_{-1}$ weakly. By Lemma~\ref{lem:every-time}, along this subsequence $\fm^i_s\to\fm_s$ and $\mu^i_s\to\mu_s$ for all $s<0$, where $\fm_s=(\mathrm{Sh}_{s-s'})_\#\fm_{s'}$.

\emph{Step 2: Good times.} For $k\in\N$, define $g_{i,k}(s)$ as an integral of $|H_i|^2+|\cS_i|^2+|v_i\chi'(v_i)|$ over the set $(F^i_s)^{-1}\{|w|\le k\}$. In virtue of Lemma~\ref{lem:dissipation}, passing to a sub-subsequence if needed, one gets $\int_{-k}^{-1/k}g_{i,k}(s)\,ds\le2^{-i}$ for all $k\le i$. Fixing $k$, we have convergence of the sum $\sum_i\int_{-k}^{-1/k}g_{i,k}$. It implies that for almost every $s\in[-k,-1/k]$, one has convergence of the series $\sum_i g_{i,k}(s)$ and therefore $g_{i,k}(s)\to0$. Denote by $\cG$ the set of $s<0$ for which $g_{i,k}(s)\to0$ for any $k$ such that $s\in[-k,-1/k]$. Then the set $\cG$ is of full measure in $(-\infty,0)$, and for $s\in\cG$ and every $R>0$, \begin{equation}\label{eq:good}
\int_{(F^i_s)^{-1}\{|w|\le R\}}\big(|H_i|^2+|\cS_i|^2+|v_i\chi'(v_i)|\big)\,d\mu_{i,s}\to0 .
\end{equation}

\emph{Step 3: limit at a good time}. Let us fix $s\in\cG$. From Lemma~\ref{lem:varifold}
using $G_i=F^i_s$ we know that there exists a stationary integral varifold $V_s$ such that
$\|V_s\|=\mu_s$, and its almost everywhere approximate tangent planes are Legendrian, and $F^i_s$
varifolds converge to $V_s$. We have $|(\overline\nabla f)^\perp|^2\le
2|s|^2(|\cS_i|^2+|H_i|^2)$ along $F^i_s$. The function $(x,S)\mapsto|(\overline\nabla
f)^{\perp_S}(x)|^2$ is continuous on $G_n(T\Hn)$. Using \eqref{eq:good} and the
convergence of varifolds we conclude that
$(\overline\nabla f)^{\perp_S}=0$ for $V_s$-almost every $(x,S)$. Now, let us fix
$\gamma\ge0$ in
$C_c(\Hn)$. Consider a function $(w,z,\theta)\mapsto\kappa_0(\theta)\gamma(w,z)|v\chi'(v)|$,
where $v=z/|s|-4\theta$. This function is continuous and with compact support. It is
equal to $\gamma|v_i\chi'(v_i)|$ along $F^i_s$. Using \eqref{eq:good} we get that
\[
\int\gamma\,|v\chi'(v)|\,d\fm_s=\lim_{i\to\infty}\int\gamma(F^i_s)\,|v_i\chi'(v_i)|\,
d\mu_{i,s}=0 .
\]
Note that $v\chi'(v)=-2av^2\chi(v)$ is 0 only at $v=0$. Therefore the support of the
measure $\fm_s$ is in $\{z=4|s|\theta\}$. In particular
$\spt\mu_s\subset\{|z|\le4|s|C_\theta\}$. Moreover $\mu_s(\{|w|<R\})\le
D_0R^n$ by the lower semi-continuity for open sets. By Lemma~\ref{lem:static} we get that
$V_s=\sum_jC_j\times\{\bar z_j\}$ where $C_j$ are non-zero stationary integral Lagrangian
cones, and
$\fm_s=\sum_j\big(\|C_j\|\times\delta_{\bar
z_j}\big)\otimes\delta_{\bar\theta_j}$, where $\bar\theta_j=\bar
z_j/(4|s|)\in[-C_\theta,C_\theta]$.

\emph{Step 4: all times.} Let us fix $s_0\in\cG$ and denote by $C_j$ and $\bar\theta_j$ the
result from Step
3
for this $s_0$. Then we get for all $s<0$ from Step 1 $\fm_s=(\mathrm{Sh}_{s-s_0})_\#\fm_{s_0}$.
The shear $\mathrm{Sh}_{s-s_0}$ does not affect $w$ and $\theta$ and maps the slice at the
height $4|s_0|\bar\theta_j$ where $\theta=\bar\theta_j$ to the height
$4|s_0|\bar\theta_j-4(s-s_0)\bar\theta_j=4|s|\bar\theta_j$. Therefore we get (i). For all
other $s\in\cG$ we get the same cones and angles from $\fm_s$ reading them off in Step
3. The lifted cones at time $s_0$ are static, cf.
Lemma~\ref{lem:static}. The lifted cones at time $s$ are the images via the vertical
translations $\tau_{4(|s|-|s_0|)\bar\theta_j}$, which are isometries. Therefore we get
(ii) since we get the convergence of the varifolds for $s\in\cG$ from Step 3.

\emph{Step 5: density and angle measure.} By Proposition~\ref{prop:entropy}(b) and
Lemma~\ref{lem:no-loss}, for every $\varpi\in C^0(\R)$ and $s<0$,
\[
\nu(\varpi)=\int\varpi(\theta)\rho_s(w)\chi\big(z/|s|-4\theta\big)\,d\fm_s
=\sum_{j=1}^N\varpi(\bar\theta_j)\int\rho_s\,d\|C_j\| ,
\]
as $z/|s|-4\theta=0$ on the support of $\fm_s$ and $\chi(0)=1$. Lemma~\ref{lem:static}
implies that $\int\rho_s\,d\|C_j\|=m_j\ge1$. Thus,
$\nu=\sum_jm_j\delta_{\bar\theta_j}$
and $\Theta_{-\infty}=\sum_jm_j$. Since Proposition~\ref{prop:density} yields
that $\Theta_{-\infty}\ge1$, we conclude that $N\ge1$. A Lagrangian plane with multiplicity one
has density $1$. Next, assume that $m_j=1$. Then
$\|C_j\|(B_r(0))=\omega_n r^n$ for every $g_0$-ball $B_r(0)$. By Allard's regularity
theorem \cite[24.2]{si83}, $\spt\|C_j\|$ is near $0$ the graph of a $C^{1,\alpha}$
function over some $n$-plane. Moreover, as $\spt\|C_j\|$ is a cone, it is precisely the
tangent plane to the graph at $0$. Hence, the constancy theorem \cite[41.1]{si83} implies
that $C_j$ is an integer multiple of such plane; as $\|C_j\|(B_r(0))=\omega_n r^n$ we have
that such multiple equals $1$. This proves (iii). In turn, the atoms of $\nu$ are the angles
$\bar\theta_j$ and the masses associated with them equal $m_j$. Therefore, $N$, the $\bar\theta_j$ and the $m_j$ are
completely determined by $\nu$, which depends only on $F$ by
Proposition~\ref{prop:entropy}(a).
\end{proof}

\subsection{Vertical tightness}\label{subsec:vt}
The mass is visible at all heights for the transverse kernel and, in the limit, the contact kernel
is only seeing those sheets with Legendrian angles that match their heights. Hence
$\Theta^\perp_{-\infty}-\Theta_{-\infty}$ is the mass (with the transverse kernel weighting)
that runs away in the blow-downs in the direction of Reeb. It turns out that this difference
is zero if and only if there is no mass that runs away and then there is no mass running away
uniformly on compact time intervals. We prove this in this subsection.

\begin{definition}\label{def:vt}
An ancient solution $F$ is \emph{vertically tight} if $\nu=\nu^\perp$. A sequence $\lambda_i\to0$ is \emph{vertically tight at the time} $s<0$ if
\[
\lim_{Z\to\infty}\limsup_{i\to\infty}\mu^i_s\big(\{|w|\le R,\ |z|\ge Z\}\big)=0\qquad
\text{for every }R>0 .
\]
The solution $F$ is \emph{uniformly vertically tight} if, for every sequence $\lambda_i\to0$, every $R>0$ and every compact interval $J\subset(-\infty,0)$,
\[
\lim_{Z\to\infty}\limsup_{i\to\infty}\sup_{s\in J}\mu^i_s\big(\{|w|\le R,\ |z|\ge
Z\}\big)=0 .
\]
\end{definition}

\begin{proposition}\label{prop:vt}
For an ancient solution $(F,\theta)$ of $C_\theta$ and $D_0$, the next facts are equivalent.
\begin{enumerate}[(a)] 
\item the solution $F$ is vertically tight, 
\item $\Theta_{-\infty}=\Theta_{-\infty}^\perp$,  
\item the solution $F$ is uniformly vertically tight,  
\item there is such a sequence of $\{\lambda_i>0 \}$ tending to $0$ which is vertically tight at some moment $s_0<0$.
\end{enumerate} Further, consider the sequence $\lambda_i\rightarrow0$, such an interval $J=[s_1,s_2] \subset \ (-\infty,0)$, as well as such $R>0$, and define
\[
I^\perp_i(s):=\int\rho_s\,d\mu^i_s,\qquad
I_i(s):=\int\rho_s(w)\,\chi\big(z/|s|-4\theta\big)\,d\fm^i_s,\qquad
c:=(4\pi|s_1|)^{-n/2}e^{-R^2/(16|s_2|)} .
\] Then for any $Z>\big|s_1\big|\big(4C_\theta+\big({\frac{\log{2}}a}\big)^{1/2}\big)$ and every $i$ we have the inequality
\begin{equation}\label{eq:vt-bound}
\sup_{s\in J}\mu^i_s\big(\{|w|\le R,\ |z|\ge
Z\}\big)\le\frac2c\big(I^\perp_i(s_1)-I_i(s_2)\big),
\end{equation} The right-hand side tends to  $\frac{2}{c}\bigl( \Theta_{-\infty}^\perp -\Theta_{-\infty}   \bigr) $ for $i\rightarrow\infty$.
\end{proposition}

\begin{proof}
The bound.
Lemma~\ref{lem:scaling} yields that 
$I^\perp_i(s)$ and $I_i(s)$ represent the transverse and contact Gaussian integrals of $F$
at time $t=\lambda^{-2}_is$. Corollary~\ref{cor:mono}(a) implies that 
both are non-increasing in $s$. In particular, for any $s\in J$
\[
I^\perp_i(s)-I_i(s)\le I^\perp_i(s_1)-I_i(s_2) .
\]
In addition, for any $s\in J$ one gets $\rho_s(w)\ge c$ provided $|w|\le R$. Also, for any $|z|\ge Z$ and 
$|\theta|\le C_\theta$
we have $|z/|s|-4\theta|\ge Z/|s_1|-4C_\theta>(\log2/a)^{1/2}$, so that $\chi(z/|s|-4\theta)<\frac12$. Therefore
\[
c\,\mu^i_s\big(\{|w|\le R,\ |z|\ge Z\}\big)\le2\int\rho_s(w)\big(1-\chi(z/|s|-4\theta)\big)\,
d\fm^i_s=2\big(I^\perp_i(s)-I_i(s)\big),
\]
and hence \eqref{eq:vt-bound}. Proposition~\ref{prop:entropy}(b)
gives the convergence statements
$I^\perp_i(s_1)\to\Theta^\perp_{-\infty}$ and $I_i(s_2)\to\Theta_{-\infty}$.

The equivalences.
Indeed, the fact that $\nu \le \nu^\perp$
plus total mass constraints gives equivalence between (a) and (b).
The bound implies that (b) implies (c); the implication (c) implies (d) is obvious. Assume (d).
Passing to a subsequence (not relabelled),
we can assure that Theorem~\ref{thm:structure} holds
in a family ($\lambda_i$); 
we preserve vertical tightness at $s=s_0$ under such passage to subsequences. Denote by
$\psi=\zeta^2$ a function from Lemma~\ref{lem:cutoff}, and observe the convergences
$\int\rho_{s_0}\,\psi\, d\mu^i_{s_0}\to \int\rho_{s_0}\,\psi \, d\mu_{s_0}$, while
\[
\int\rho_{s_0}(1-\psi)\,d\mu^i_{s_0}\le2^{3n/2}\frac{D_0}{\omega_n}e^{-R^2/(32|s_0|)}
+(4\pi|s_0|)^{-n/2}\mu^i_{s_0}\big(\{|w|\le2R,\ |z|\ge Z\}\big),
\]
by Lemma~\ref{lem:tails}(c). Letting $i\to\infty$, then $Z\to\infty$ and then
$R\to\infty$, by Proposition~\ref{prop:entropy}(b)
and Theorem~\ref{thm:structure}(i) and (iii) we arrive at
\[
\Theta^\perp_{-\infty}=\lim_{i\to\infty}\int\rho_{s_0}\,d\mu^i_{s_0}=\int\rho_{s_0}\,d\mu_{s_0}
=\sum_jm_j=\Theta_{-\infty},
\]
which is (b).
\end{proof}

A sufficient condition with a height growth bound.

Suppose we have a growth bound for the height.

\begin{corollary}\label{cor:vt-growth}
Now let us assume $C$, the constant,
exists for $|z\circ F_t|\le C\big(1+|w\circ F_t|^2+|t|\big)$ on $\Sigma\times (-\infty,0)$.
Then $F$ is vertically tight.
\end{corollary}

\begin{proof}
Suppose now \(\lambda_i \to 0\), \(\lambda_i \leqslant 1\). From the above estimates, we find along \(F^{i}_s\) that
\(|z| \leqslant C(\lambda_i^2 +|w|^2 +|s|) \leqslant C(1+R^2+|s|)\)
for \(|w|\leqslant R\). In particular, \(\mu_s^{i}(\{|w|\leqslant R,\ |z| \geqslant Z\}) = 0\) for any \(Z>C(1+R^2+|s|)\). Hence Proposition~\ref{prop:vt}(d) holds.
\end{proof}
\section{Rigidity from the angle measure and the entropies}\label{sec:rigidity}

Here we show that the invariants from Section~\ref{sec:blowdown} detect the most elementary ancient solutions. The first result concerns the angle measure: if the transverse angle measure is a point mass, then the Legendrian angle is constant, and the motion is a minimal Legendrian immersion evolving in the Reeb direction (Proposition~\ref{prop:single}). It is the Legendrian form of the result of Lambert, Lotay and Schulze for Lagrangian ancient solutions with a special Lagrangian blow-down \cite[Proposition~4.5]{lls21}, for zero-Maslov flows under the assumptions \cite[(3.1) and~(4.3)]{lls21}. Both proofs rely on the same reasoning: the Gaussian integral weighted by $(\theta-\bar\theta)^2$ is monotone.

The second result concerns the contact entropy, which is at least $1$ by Proposition~\ref{prop:density}. We show that equality is achieved exactly by the Legendrian planes travelling in the Reeb direction (Theorem~\ref{thm:entropy-one}). Its proof uses a combination of a sharp lower bound for the density at the flow points, with the equality case being rigid according to Corollary~\ref{cor:equality}. Therefore, as another application, any ancient solution with a planar blow-down of multiplicity one is in fact a plane (Corollary~\ref{cor:planar}). With the aid of the local regularity theorem of \cite{Regularity}, the value one of the contact entropy is also isolated (Corollary~\ref{cor:gap}).

\subsection{A single Legendrian angle}\label{subsec:single}

\begin{proposition}\label{prop:single}
Let $(F,\theta)$ be an ancient solution, and assume that $\nu^\perp=m\, \delta_{\bar\theta}$ for some $m>0$ and $\bar\theta\in \R$. Then
$\theta\equiv\bar\theta$ and $H\equiv 0$ on $\Sigma\times(-\infty,0)$, and $F_t=\tau_{-4\bar\theta(t-t_0)}\circ F_{t_0}$ for all $t,t_0<0$. In particular, each of the $F_t$ is a minimal Legendrian immersion.
The assumption holds if, for some sequence $\lambda_i\to 0$ and some $s<0$, the measures $(\pi\circ F^i_s,\theta^i_s)_\# \mu_{F^i_s}$ converge weakly on $\C^n\times\R$
to a measure supported in $\C^n\times\{\bar\theta\}$.
\end{proposition}

\begin{proof}
Fix $X_*=(0,0)$, let $t_1<t_2<0$ and define $\varpi(\theta):=(\theta-\bar\theta)^2$, hence $\varpi''=2$. Using Proposition~\ref{prop:mono}(a),
\[
\int(\theta-\bar\theta)^2\rho\,d\mu_{t_2}+\int_{t_1}^{t_2}\!\!\int\Big(2|H|^2
+(\theta-\bar\theta)^2|\cS|^2\Big)\rho\,d\mu_t\,dt=\int(\theta-\bar\theta)^2\rho\,d\mu_{t_1}
.
\]
As $t_1\to-\infty$, the right-hand side tends to $\nu^\perp(\varpi)=m\,\varpi(\bar\theta)=0$, by Proposition~\ref{prop:entropy}(a). Hence both terms on the left vanish. Since $\rho>0$ and integrands are continuous, we get that $\theta=\bar\theta$ on $\Sigma\times\{t_2\}$ and $H=0$ on $\Sigma\times(-\infty,t_2]$. Since $t_2<0$ was chosen arbitrarily, we obtain that $\theta\equiv\bar\theta$ and $H\equiv0$.

Therefore, we have that $\partial_tF=-2\bar\theta\,\overline\xi=-4\bar\theta\,\partial_z$; from here one obtains an expression for $F_t$.

For the last assertion, we denote $\fm^{\perp,i}_s:=(\pi\circ F^i_s,\theta^i_s)_\#\mu_{F^i_s}$ and define $\fm^\perp_s$ as a weak limit of these sequences which is a measure with a support in $\C^n\times\{\bar\theta\}$. For $\varpi\in C^0(\R)$ the integrals $\int\varpi(\theta)\rho_s(w)\,d\fm^i_s$ and $\int\varpi(\theta)\rho_s(w)\,d\fm^{\perp,i}_s$ are equal, since $\rho_s$ depends on $w$ only. All these measures have supports in $\C^n\times[-C_\theta,C_\theta]$. By Lemma~\ref{lem:tails}(c), the contribution to such an integral of the set $\{|w|\ge R\}$ is bounded by $\|\varpi\|_0\,2^{3n/2}(D_0/\omega_n)e^{-R^2/(32|s|)}$, which is true independently of $i$. Hence, applying Proposition~\ref{prop:entropy}(b),
\[
\nu^\perp(\varpi)=\int\varpi(\theta)\rho_s(w)\,d\fm^\perp_s=\varpi(\bar\theta)\int\rho_s(w)\,
d\fm^\perp_s .
\]
Thus, $\nu^\perp=m\,\delta_{\bar\theta}$ for some $m=\Theta^\perp_{-\infty}\ge1$ (Proposition~\ref{prop:density}).
\end{proof}

\subsection{Contact entropy one}\label{subsec:entropy-one}

\begin{theorem}\label{thm:entropy-one} Suppose $(F,\theta)$ is an ancient solution. Then
$\Theta_{-\infty}\ge1$, and $\Theta_{-\infty}=1$ if and only if $\Sigma$ is
connected and we can find a Lagrangian subspace $P\subset\C^n$, $\hat
y\in\Hn$ and $\bar\theta\in\R$ such that $\theta\equiv\bar\theta$ and for all $t<0$,
$F_t$ is an embedding with range $\ell_{\hat y}\big(P\times\{-4\bar\theta t\}\big)$. Note
that when this happens we have also $\Theta^\perp_{-\infty}=1$.
\end{theorem}

\begin{proof}
Proposition~\ref{prop:density} gives the lower bound. Assume that
$\Theta_{-\infty}=1$. Given $t_*\in(-\infty,0)$ and $x_0\in\Sigma$ we set $q:=F_{t_*}(x_0)$.
The function $\sigma\mapsto\int\rho^\chi_{(q,t_*)}\,d\mu_{t_*-\sigma}$ is $\ge1$
(Proposition~\ref{prop:density}), non-decreasing (Corollary~\ref{cor:mono}(a)) and goes to
$\Theta_{-\infty}=1$ as $\sigma\to\infty$ (Proposition~\ref{prop:entropy}(a)), hence it is
constant. For any $[t_1,t_2]\subset(-\infty,t_*)$ Corollary~\ref{cor:equality} applies for
the centre $(q,t_*)$. The number of components of $\Sigma$ is $\le\lfloor\Theta_{-\infty}\rfloor=1$
(Proposition~\ref{prop:density}). Therefore there exists a Lagrangian subspace $P$ and
$\bar\theta\in\R$ such that $\theta\equiv\bar\theta$ and $F_t$ is a diffeomorphism of
$\Sigma$ onto $\ell_q\big(P\times\{4(t_*-t)\bar\theta\}\big)$ for any $t<t_*$. Set
$\hat y:=(q_w,q_z+4t_*\bar\theta)$ with $q=(q_w,q_z)$. Then $\ell_{\hat y}=\ell_q\circ\tau_{4t_*\bar\theta}$
(formula for $\ell$) and the image is $\ell_{\hat y}\big(P\times\{-4\bar\theta t\}\big)$ for
$t<t_*$. The function $\theta$ on $\Sigma\times(-\infty,0)$ does not depend on $t_*$. Any $t<0$ is
smaller than some admissible $t_*$. Therefore $\theta\equiv\bar\theta$ and
$H=\overline\Phi\nabla\theta\equiv0$ on $\Sigma\times(-\infty,0)$. Thus on
$\Sigma\times(-\infty,0)$ we have $\partial_tF=-4\bar\theta\,\partial_z$ and
$F_t=\tau_{-4\bar\theta(t-t_0)}\circ F_{t_0}$ for any $t,t_0<0$. For $t_0<t_*$ we have
exactly the same description (for the fixed $t_*$) for any $t<0$ using the same $P$, $\hat y$ and
$\bar\theta$.

On the other hand, the projection of $F_t(\Sigma)$ for such a flow is the affine plane $\hat w+P$ with $\hat y=(\hat w,\hat c)$ and $F_t$ is an isometry onto its image. If the centre is $(0,0)$ then the transverse Gaussian integral is
$\int_{\hat w+P}(4\pi|t|)^{-n/2}e^{-|w|^2/(16|t|)}\,d\cH^n_{g_0}$ which converges to
$\int\rho_{-1}\,d|P|=1$ for $t\to-\infty$. So $\Theta^\perp_{-\infty}=1$. But then
$1\le\Theta_{-\infty}\le\Theta^\perp_{-\infty}=1$.
\end{proof}

\begin{corollary}\label{cor:planar}
Assume now that $(F,\theta)$ is an ancient solution, and that $\lambda_i \rightarrow 0$. Suppose that one of the following holds:
\begin{enumerate}[(a)]
\item along a subsequence, the conclusions of Theorem~\ref{thm:structure} hold with $N=1$ and with $C_1$ a Lagrangian plane of multiplicity one;
\item for some $s_0 <0$, the measures $\pi_\# \mu^i_{s_0}$ converge weakly on $\C^n$ to $|P|$, for an $n$-dimensional linear subspace $P\subset \C^n$.
\end{enumerate}
Then $F$ will be a Legendrian plane moving along the Reeb direction as guaranteed by Theorem~\ref{thm:entropy-one}.
\end{corollary}

\begin{proof}
In Case (a), from Theorem \ref{thm:structure}(iii), $\Theta_{-\infty}=m_1=1$. For Case (b), it follows that 
$\int\rho_{s_0}\,d\mu^i_{s_0}=\int\rho_{s_0}\,d(\pi_\#\mu^i_{s_0})$. From Lemma~\ref{lem:tails}(c),
contribution from $\{|w|>R\}$ is bounded above by  
$2^{3n/2}(D_0/\omega_n)e^{-R^2/(32|s_0|)}$, uniformly in $i$. Thus, from Proposition~\ref{prop:entropy}(b)
it follows that $\Theta^\perp_{-\infty}=\int\rho_{s_0}\,d|P|=1$, and so $\Theta_{-\infty}\le1$. In both cases
Theorem~\ref{thm:entropy-one} applies.
\end{proof}

In case (b) only the projection of the blow-down is assumed to be a plane. Mass at large heights could a priori be invisible in the contact blow-down, but it is counted by the transverse entropy. This is why no vertical tightness is needed.

It must be underlined that neither Theorem~\ref{thm:entropy-one} nor its proof uses any regularity theorem. Using the local regularity theorem established by \cite{Regularity}, we may establish the isolated character of the value one.

\begin{corollary}\label{cor:gap}
Let $\displaystyle\bar\eps\in (0,\frac12]$ be the number defined in
\cite[Theorem~5.7]{Regularity},
where $\bar\eps$ is defined through $n$, $a$ and $C_\theta$ only.
Given an ancient solution $(F,\theta)$ with constants
$C_\theta$, $D_0$ and $\Theta_{-\infty}\le 1 + \bar\eps$,
it holds, as stated in Theorem~\ref{thm:entropy-one}, that $F$ is an evolving Legendrian plane
by the Reeb flow and $\Theta_{-\infty}= 1$. Thus, for every ancient solution with the constant $C_\theta$,
either $\Theta_{-\infty}= 1$ or $\Theta_{-\infty}>1+\bar\eps$.
\end{corollary}

\begin{proof}
Fix a time \(t_*<0\), and let \(F^{\le t_*}\) be the restriction of $F$ to $\Sigma\times(-\infty,t_*]$. We will confirm that it is a non-empty ancient model flow on $(-\infty,t_*]$ in the sense of \cite[Definitions~2.3 and~4.1]{Regularity}, that is, a smooth local Legendrian flow in $\Hn\times\R$ with upper end $t_*$ for the model structure, with $K=-2$.

Each $F_t$ is a normally parametrized Legendrian immersion, the inequality \(|\theta|\le C_\theta\) is just the bound contained in (H1), while the system in (H1) is \cite[(2.1)]{Regularity} with $K=-2$. Each compact $\cK\subset\Hn\times\R$ lies in $\Hn\times[t_1,t_2]$ for some $t_1 <t_2$. In case $t_1 > t_*$, its pre-image in $\Sigma\times(-\infty,t_*]$ is empty. Otherwise the pre-image is the set of $(x,t)\in\Sigma\times[t_1,\min\{t_2,t_*\}]$ with $(F(x,t), t)\in\cK$, which is compact because of (H2). Hence $(x,t)\mapsto ( F(x,t),t)$ is a proper map from $\Sigma\times(-\infty,t_*]$ to $\Hn\times\R$.

Let $X=(q,t)$ be a point of the trace of $F^{\le t_*}$, so that $t\le t_*$, and let $\sigma>0$. The kernel $\rho_X^\chi$ introduced in Section~\ref{subsec:kernels} is the kernel of \cite[Section~2.1]{Regularity} for the model structure, with the same $a$, and in the model no cut-off is used \cite[Section~5.4]{Regularity}. Therefore, in view of the non-decreasing character of \(\sigma\mapsto\int\rho^\chi_X\,d\mu_{t-\sigma}\) established in Corollary~\ref{cor:mono}(a),
and convergence to the entropy $\Theta_{-\infty}$ given by Proposition~\ref{prop:entropy}(a), we obtain \(\int\rho^\chi_X\,d\mu_{t-\sigma}\le\Theta_{-\infty}\le1+\bar\eps\) for every such $X$ and every $\sigma>0$.
Concluding, from \cite[Theorem~5.7]{Regularity} we get the existence of a Lagrangian subspace $P$, a point $\hat y\in\Hn$ and \(\bar\theta \in [-C_{\theta}, C_{\theta}] \) such that $\theta\equiv\bar\theta$ on $\Sigma\times(-\infty,t_*]$ and $F_t(\Sigma)=\ell_{\hat y}(P\times\{-4\bar\theta t\})$ for $t\le t_*$.

The function \(\theta\) does not depend on \(t_*\), so neither does \(\bar\theta\). If \(t_* < t_*'<0\), then at the times \(t \leq t_*\) the images of the planes obtained from \(t_*\) and from \(t_*'\) coincide. Both families are the translates by \(\tau_{-4\bar\theta t}\) of a fixed Legendrian plane, so they agree at every time. Hence there are \(P\), \(\hat y\) and \(\bar\theta\) such that
\(F_t(\Sigma)=\ell_{\hat y}(P \times \{-4 \bar\theta t\})\)
at any moment \(t < 0\). By Remark~\ref{rem:hypotheses}(a), the restriction of \(F_t\) to each component of \(\Sigma\) is a proper immersion into the plane, hence a covering map onto it and therefore a diffeomorphism, since the plane is simply connected. By Proposition~\ref{prop:density}, \(\Sigma\) cannot contain more than \(\lfloor\Theta_{-\infty}\rfloor=1\) component since \(\bar\eps\leq \tfrac{1}{2}\). Hence \(F_t\) is a diffeomorphism onto the plane for every \(t<0\). Consequently, \(\Theta_{-\infty}=1\) by Theorem~\ref{thm:entropy-one}.
\end{proof}

The restrictions to $(-\infty,t_*]$ are used because an ancient model flow in the sense of \cite[Definition~4.1]{Regularity} is a proper map into $\Hn\times \R$. This holds for the restrictions, by (H2), but not for $F$ on $\Sigma \times (-\infty, 0)$ when some point of the flow stays bounded as $t \to 0$, as for a plane. The constant $\bar\eps$ is not explicit.

\subsection{Compact Sasakian manifolds}\label{subsec:compact}
We end with a discussion of closed Legendrian submanifolds in compact Sasakian manifolds. In this case, a negative sign of $K+2$ is sufficient to make an ancient solution static.

\begin{remark}\label{rem:compact}
Assume that \(M\) is a compact \(\eta\)-Einstein Sasakian manifold with constant \(K\) and \(F\colon\Sigma\times(-\infty,0)\to M\) is a family of Legendrian immersions of a closed manifold \(\Sigma\) solving the equations of (F) in \cite[Section~2.2]{PaperI},
\[
H=\Phi\nabla\theta,\qquad \partial_tF=H-2\theta\xi,\qquad
(\partial_t-\Delta)\theta=(K+2)\theta,
\]
such that \(\sup|\theta|<\infty\). Then for \(K+2<0\), we have \(\theta\equiv0\), \(F_t=F_{t_0}\) is a static minimal immersion. This fact follows from \(u=e^{-(K+2)t}\theta\) satisfying \((\partial_t-\Delta)u = 0 \) and from the application of the maximum principle for a closed manifold:
\[
\max_\Sigma|u(\cdot,t)|\le\max_\Sigma|u(\cdot,t_0)|\le e^{-(K+2)t_0}\sup|\theta|\qquad
(t_0<t<0).
\]
Due to \(K+2<0\), when \(t_0\to-\infty\) the right-hand side goes to \(0\). Hence $\theta=0$\ and thus \(H=0\), \(\partial_t F=0.\) For \(K+2\ge0\) no such conclusion takes place: a closed minimal Legendrian immersion \(F_0\), moved along the Reeb flow with velocity \(-2\theta\xi\) and \(\theta=c\,e^{(K+2)t}\), solves equations (F) for every constant \(c\) and is non-static if \(c\not=0\).
\end{remark}
\section{Two transverse planes}\label{sec:twoplanes}

Indeed, Lambert, Lotay and Schulze \cite[Theorem~1.1]{lls21} proved that if an exact, almost calibrated ancient solution to the Lagrangian mean curvature flow in $\C^n$ has uniformly bounded area ratios and a bounded Lagrangian angle, then, up to rigid motions, it must be a pair of transverse planes or a Lawlor neck, if one of its blow-downs consists of two transverse planes with multiplicity one. Furthermore, for two Lagrangian planes intersecting along a line and having distinct Lagrangian angles, Lotay, Schulze and Sz\'ekelyhidi \cite{lss24} showed that an exact, zero-Maslov ancient solution with uniformly bounded area ratios and a Lagrangian angle of uniformly bounded variation must be a translator, if its blow-down is the union of those two planes and, additionally, it is almost calibrated whenever $n\ge3$. Note that the Lagrangian angle of both planes is part of the data encoded by their blow-down in this setting.

For an ancient solution to the Heisenberg flow, the analogous data is that of the contact blow-down, which is comprised of sheets, their heights and the Legendrian angles of these sheets. The most straightforward piece of information here is the transverse data which is the weak limit of projected, rescaled area measures at a fixed time. This projection counts the number of sheets over any point on the contact distribution for all heights, yet does not contain the information on heights or angles of the sheets, and in addition the mass of contact blow-down may escape in the Reeb direction in principle. As for the finite-time singularity, the case of two-plane tangent flows was considered in \cite[Section~3]{TwoPlane} where the contact tangent flow is provided together with the Legendrian angles of the two planes.

Now we prove that a transverse blow-down consisting of two
transverse planes of multiplicity one, at one time and along one sequence, is enough. First, there is no mass
leakage: the contact blow-downs are pairs of Legendrian planes at the heights determined by their
respective Legendrian angles. And the angles come from the flow (Theorem~\ref{thm:retention}). We use the
contact blow-downs structure (Theorem~\ref{thm:structure}), entropies (Propositions~\ref{prop:entropy}
and~\ref{prop:vt}) and rigidity of contact entropy one (Theorem~\ref{thm:entropy-one}) in the proof of
this part, without any regularity theorem and any curvature bound. Then we classify the flow:
if angles are equal, then the flow is a pair of planes or a Lawlor neck (Reeb direction flow)
lifted (Theorem~\ref{thm:equal-angles}). We use the Lawlor necks uniqueness theorem here
\cite[Theorem~5.3]{lls21}. And if angles are different, then the flow is a pair of planes
(Theorem~\ref{thm:distinct-angles}). We use the \cite{Regularity} local regularity theorem
here. In Corollary~\ref{cor:two-planes} we combine these two cases. And we classify exact
Lagrangian ancient solutions with (L1)--(L4) with this kind of blow-down with the lift
(Section~\ref{subsec:lift}) (Corollary~\ref{cor:lagrangian}).

In the whole section we will fix $n\ge2$. We also fix $P_1,P_2\subset\C^n$, Lagrangian
subspaces, $P_1\cap P_2=\{0\}$. We write for an ancient solution $(F,\theta)$ and a sequence
$\lambda_i\to0$, as in Definition~\ref{def:blowdown}, and denote
\[
\fm^{\perp,i}_s:=\big(\pi\circ F^i_s,\theta^i_s\big)_\#\mu_{F^i_s},\qquad s<0 ,
\]
a Radon measure on $\C^n\times\R$ with support on $\C^n\times[-C_\theta,C_\theta]$.

\subsection{Mass retention}\label{subsec:retention}

\begin{theorem}\label{thm:retention}
Let $(F,\theta)$ be an ancient solution with parameters $C_\theta$ and $D_0$. Assume, further, that
for a suitable sequence $\lambda_i\to0$ and a fixed $s_0<0$
\begin{equation}\label{eq:two-planes}
\pi_\#\mu^i_{s_0}\to|P_1|+|P_2|\qquad\text{weakly as Radon measures on }\C^n .
\end{equation}
Then:
\begin{enumerate}[(a)]
\item $\Theta_{-\infty}=\Theta^\perp_{-\infty}=2$. In particular, $F$ is vertically tight and also uniformly vertically tight.
\item There are $\theta_1,\theta_2\in[-C_\theta,C_\theta]$ such that $\nu=\nu^\perp=\delta_{\theta_1}+\delta_{\theta_2}$. Furthermore, there is a subsequence along which, for every $s<0$,
\[
\fm^i_s\to\sum_{k=1}^2\big(|P_k|\times\delta_{4|s|\theta_k}\big)\otimes\delta_{\theta_k},
\qquad
\fm^{\perp,i}_s\to\sum_{k=1}^2|P_k|\otimes\delta_{\theta_k}
\]
weakly in $\Hn\times\R$ and in $\C^n\times\R$, respectively.
\item Along the subsequence chosen in (b), for almost every $s<0$ the varifolds of $F^i_s$ converge to the sum of the multiplicity-one varifolds of the Legendrian planes $P_k\times\{4|s|\theta_k\}$, $k=1,2$.
\end{enumerate}
\end{theorem}

\begin{proof}
We turn to the subsequence of Theorem~\ref{thm:structure}. Along this
sequence, we still have~\eqref{eq:two-planes}. We keep the notation of
that theorem. According to Theorem~\ref{thm:structure}(i), we have
$\pi_\#\mu_s=\sum_j\|C_j\|$ for all $s<0$.

\emph{Domination.} Choose a function $\varphi\in C_c(\C^n)$ with
$\varphi\ge0$, and choose functions $\zeta_Z\in C_c(\R)$, $Z>0$, such that
$0\le\zeta_Z\le1$ and $\zeta_Z=1$ on $[-Z,Z]$ (with
$\zeta_Z$ increasing in $Z$). The function $\varphi(w)\zeta_Z(z)$ is compactly
supported in $\Hn$.
\[
\int\varphi(w)\zeta_Z(z)\,d\mu_{s_0}=\lim_{i\to\infty}\int\varphi(w)\zeta_Z(z)\,
d\mu^i_{s_0}\le\lim_{i\to\infty}\int\varphi\,d\big(\pi_\#\mu^i_{s_0}\big)
=\int\varphi\,d\big(|P_1|+|P_2|\big).
\]
We now take $Z\to\infty$ and conclude by monotone convergence.
\begin{equation}\label{eq:domination}
\sum_{j=1}^N\|C_j\|=\pi_\#\mu_{s_0}\le|P_1|+|P_2| .
\end{equation}
No properness of $\pi\circ F_t$ is used here.

\emph{Constancy.} For a given $j$, \eqref{eq:domination} implies that $\|C_j\|$
vanishes on $\C^n\setminus(P_1\cup P_2)$ and on $\{0\}$. For $k=1,2$
we define
\[
U_k:=\big\{w\ne0:\ \mathrm{dist}(w,P_k)<\mathrm{dist}(w,P_{3-k})\big\} .
\]
The sets $U_k$ are disjoint and open. And we have $P_k\cap U_k=P_k\setminus\{0\}$
since $P_1\cap P_2=\{0\}$. The restriction of $C_j$ to $U_k$ is a stationary
integral varifold of $U_k$, supported on $P_k\setminus\{0\}$, which is a connected $n$-dimensional submanifold (since
$n\ge2$) and closed in $U_k$. Then the constancy theorem \cite[41.1]{si83} implies
that the restriction of $C_j$ to $U_k$ is constant times the multiplicity one
varifold of $P_k\setminus\{0\}$. Let us denote this constant by $a_{jk}$. It is a
non-negative integer, since $C_j$ is integral. We have
$(P_1\cup P_2)\setminus(U_1\cup U_2)=\{0\}$, so that we conclude
\begin{equation}\label{eq:layers}
\|C_j\|=a_{j1}|P_1|+a_{j2}|P_2|,\qquad a_{jk}\in\Z_{\ge0},\qquad a_{j1}+a_{j2}\ge1 ,
\end{equation}
The last inequality follows from $C_j\ne0$.

\emph{Counting.} The measures $|P_1|$ and $|P_2|$ are mutually singular.
Then \eqref{eq:domination} and \eqref{eq:layers} imply $\sum_ja_{jk}\le1$ for
$k=1,2$. Moreover $\int\rho_s\,d|P_k|=1$. From Theorem~\ref{thm:structure}(iii),
we conclude
\[
\Theta_{-\infty}=\sum_{j=1}^Nm_j=\sum_{j=1}^N\int\rho_s\,d\|C_j\|
=\sum_{j=1}^N(a_{j1}+a_{j2})\in\{1,2\} .
\]

\emph{Transverse entropy.} We consider the measures $\mu^i_{s_0}$, which are in the ancient solutions $F^i$ from Lemma~\ref{lem:symmetries}(c). From Lemma~\ref{lem:tails}(c) we see that the contribution to the integral
$\int\rho_{s_0}\,d\mu^i_{s_0}$ from the set $\{|w|\ge R\}$ is bounded by
\[
2^{3n/2}(D_0/\omega_n)\,e^{-R^2/(32|s_0|)} ,
\]
uniformly for $i$. The function $\rho_{s_0}$ depends on $w$ only. So
Proposition~\ref{prop:entropy}(b) and \eqref{eq:two-planes} give
\[
\Theta^\perp_{-\infty}=\lim_{i\to\infty}\int\rho_{s_0}\,d\big(\pi_\#\mu^i_{s_0}\big)
=\int\rho_{s_0}\,d\big(|P_1|+|P_2|\big)=2 .
\]

\emph{The contact entropy.} Note that if $\Theta_{-\infty}=1$, then $\Theta^\perp_{-\infty}=1$
(Theorem~\ref{thm:entropy-one}), which is impossible. Thus $\Theta_{-\infty}=2$. Also,
$\sum_ja_{jk}=1$ for $k=1,2$. We see that $\Theta_{-\infty}=\Theta^\perp_{-\infty}$.
Also, we see that $F$ is vertically tight and uniformly vertically tight (Proposition~\ref{prop:vt}). This shows (a).

\emph{Contact blow-down.} For $k=1,2$, we let $j(k)$ stand for the only index satisfying
$a_{j(k)k}=1$ and write $\theta_k:=\bar\theta_{j(k)}$. From \eqref{eq:layers} it follows
that $\|C_j\|=\sum_{k:\,j(k)=j}|P_k|$. Consequently, due to Theorem~\ref{thm:structure}(i)
\[
\fm_s=\sum_{k=1}^2\big(|P_k|\times\delta_{4|s|\theta_k}\big)\otimes\delta_{\theta_k}
\qquad\text{for every }s<0 ,
\]
and furthermore, using Theorem~\ref{thm:structure}(iii), we get that
$\nu=\sum_jm_j\delta_{\bar\theta_j}=\delta_{\theta_1}+\delta_{\theta_2}$. Vertical tightness
entails that $\nu^\perp=\nu$. Suppose that $\theta_1=\theta_2$. Then $N=1$ and $\|C_1\|=
|P_1|+|P_2|$, and in the other case $N=2$. In any case $C_j$ is integral and hence is
determined by its weight. So condition (c) follows from Theorem~\ref{thm:structure}(ii).

\emph{Transverse joint measures.} Fix $s<0$. On $\{|w|<R\}\times\R$ all the measures
$\fm^{\perp,i}_s$ have mass bounded by $D_0R^n$. Let $\fm^\perp$ be the weak limit along
a subsequence. For any $Q\in C_c(\C^n\times\R)$ with $Q\ge0$ application of the proof
from the domination step to test functions $Q(w,\theta)\zeta_Z(z)$ on $\Hn\times\R$ implies
that
\[
(\pi\times\mathrm{id})_\#\fm_s\le\fm^\perp .
\]
By the formula for $\fm_s$ the left hand side is
$\sum_k|P_k|\otimes\delta_{\theta_k}$ and the integral of this against $\rho_s(w)$ is $2$.
Combining the bound in Lemma~\ref{lem:tails}(c) with Proposition~\ref{prop:entropy}(b) and (a)
gives us that
\[
\int\rho_s(w)\,d\fm^\perp=\lim_{i\to\infty}\int\rho_s\,d\mu^i_s=\Theta^\perp_{-\infty}=2 .
\]
It follows that the non-negative measure $\fm^\perp-(\pi\times\mathrm{id})_\#\fm_s$ integrates against
the positive function $\rho_s(w)$ to give zero. Hence it is zero and each
subsequential limit of $(\fm^{\perp,i}_s)$ is $\sum_k|P_k|\otimes\delta_{\theta_k}$. So
the whole subsequence selected at the start of the proof converges. This proves (b).
\end{proof}

The hypotheses apply at time \(s_0\) only and are related only to the projection of the blow down. Transversality applies through \(P_k\cap U_k=P_k\setminus\{0\}\), while \(n\ge2\) implies connectedness of that set, and both are needed at the constancy step. Multiplicity one applies through \eqref{eq:domination} that yields \(\sum_j a_{jk}\le1\) at the counting step. The fact that (H3) counts the area at all heights is applied in the tail estimates and in Proposition~\ref{prop:entropy}. In case the hypothesis \eqref{eq:two-planes} is given with angle labels, i.e.\ \(\fm^{\perp,i}_{s_0}\to\sum_k|P_k|\otimes\delta_{\theta'_k}\), (b) gives \(\theta'_k=\theta_k\). The unordered pair \(\{\theta_1,\theta_2\}\) depends on \(\nu\) only and does not depend on the sequence. Section~\ref{subsec:equal} deals with the case \(\theta_1=\theta_2\), Section~\ref{subsec:distinct} with the other case.

Both cases happen. In case of the pairs of transverse planes in Example~\ref{ex:planes} for \(N=2\), \eqref{eq:two-planes} holds for every sequence and for every \(s_0<0\), and \(\theta_1,\theta_2\) are the required angles and may coincide. The lifts of the Lawlor necks as described in Example~\ref{ex:slag}, being asymptotic to a pair of transverse planes, satisfy the hypotheses (with \(\theta_1=\theta_2\) given by the neck’s angle).

\subsection{Equal angles}\label{subsec:equal}
Theorem \ref{thm:retention}, in particular when the two angles agree, together with Proposition~\ref{prop:single}, ensures that the solution moves by flow in the Reeb direction and that the projection of the solution is a minimal Lagrangian immersion. We prove that the solution is either a pair of Legendrian planes or the lift of a Lawlor neck. This is precisely the case when the Lagrangian angles of the components agree of \cite[Theorem~1.1]{lls21}, where the fact that the flow is special Lagrangian is proved; in turn, the Uniqueness theorem \cite[Theorem~5.3]{lls21} may be applied. In order to apply the latter theorem, we need to verify a priori that the projection is embedded and proper apart from the case when the solution is composed of two planes.

\begin{lemma}\label{lem:proj-proper}
Consider a proper minimal Legendrian immersion $G\colon\Sigma\to\Hn$ fulfilling, for all
$w_0\in\C^n$ and $R>0$, 
\[
\mu_G\big(G^{-1}\{|w-w_0|<R\}\big)\le D_0R^n .
\]
Then $\phi:=\pi\circ G$ is a proper minimal Lagrangian immersion into $(\C^n,g_0)$, isometric for the induced metric of $G$, and its varifold is a stationary integral varifold with weight $\phi_\#\mu_G$.
\end{lemma}

\begin{proof}
The immersion $\phi$ is isometric for the induced metric of $G$, since the tangent planes of $G$ are horizontal. It is Lagrangian, since $d\overline\eta=\pi^*\omega_0$ vanishes on Legendrian planes, so that $\phi^*\omega_0=G^*d\overline\eta=0$. It is also a minimal immersion, due to its mean curvature vector being $\pi_*H_G=0$ (Section~\ref{subsec:model}). The induced metric is complete by Remark~\ref{rem:hypotheses}(a).

\emph{A lower bound for the intrinsic balls.} Choose $p\in\Sigma$ and let $d$ be the distance from $p$ for the induced metric. Put then $u:=|\phi-\phi(p)|^2_{g_0}$. As $\phi$ is minimal, $\Delta u=2n$. Also, $|\nabla u|\le2|\phi-\phi(p)|_{g_0}\le2d$. Let now $\varrho\in C^1([0,\infty))$ be non-increasing, with $\varrho=1$ on $[0,\frac12]$ and $\varrho=0$ on $[1,\infty)$. Denote by $I$ the function $I(r):=\int\varrho(d/r)\,d\mu_G$, $r>0$.
Closed intrinsic balls are compact, so $\varrho(d/r)$ is a Lipschitz function with compact support, and $I$ is of class $C^1$. As $-\varrho'\ge0$ and $|\nabla d|\le1$,
\[
2n\,I(r)=\int\Delta u\;\varrho(d/r)\,d\mu_G
=\int\big(-\varrho'(d/r)\big)\frac{\langle\nabla u,\nabla d\rangle}r\,d\mu_G
\le2\int\big(-\varrho'(d/r)\big)\frac dr\,d\mu_G=2r\,I'(r).
\]
Therefore $r^{-n}I(r)$ is non-decreasing, and normal coordinates around $p$ give, as $r\to0$,
\[
r^{-n}I(r)\to\int_{\R^n}\varrho(|y|)\,dy\ge2^{-n}\omega_n .
\]
Concluding from the above facts, the intrinsic balls satisfy
\begin{equation}\label{eq:intrinsic-ball}
\mu_G\big(B^\Sigma_r(p)\big)\ge I(r)\ge2^{-n}\omega_nr^n\qquad\text{for all }p\in\Sigma,\
r>0 .
\end{equation}

\emph{Properness.} Take now some compact $K\subset\C^n$ and consider the possibility for $\phi^{-1}(K)$ to be not compact. Then this closed set meets infinitely many components of $\Sigma$, or the Hopf--Rinow theorem allows us to assert that it is unbounded in one of them; in both cases there exist points $p_1,p_2,\dots\in\phi^{-1}(K)$ separated from one another by a distance at least two.
Each of the balls $B^\Sigma_1(p_k)$ does not intersect any other, and $\phi$ maps all of them into the set of points at $g_0$-distance at most $1$ from $K$. All the points in this set are contained in some horizontal ball $\{|w-w_0|<R\}$. Using \eqref{eq:intrinsic-ball}, we get $\mu_G(G^{-1}\{|w-w_0|<R\})=\infty$, contrary to the area bound. Thus we prove that $\phi$ is proper.

\emph{The varifold.} The weight $\phi_\#\mu_G$ is locally finite by the area bound, and the multiplicity at a point is the number of its preimages, which is finite. The function $Y\circ\phi$ has compact support for $Y\in C^1_c(\C^n,\C^n)$; and the first variation is $-\int\langle H_\phi,Y\circ\phi\rangle\,d\mu_G$.
This expression vanishes, since $H_\phi=0$ identically.
\end{proof}

\begin{theorem}\label{thm:equal-angles}
Suppose that $(F,\theta)$ satisfies the assumptions of Theorem~\ref{thm:retention}, and that 
$\theta_1=\theta_2=:\bar\theta$. Then, $\theta\equiv\bar\theta$, $H\equiv0$, and
$F_t=\tau_{-4\bar\theta(t+1)}\circ F_{-1}$ for all $t<0$. Furthermore, the map
$\phi:=\pi\circ F_{-1}$ is proper, and precisely one of the alternatives below occurs.
\begin{enumerate}[(a)]
\item $\Sigma$ has two connected components, and there exists $\hat w\in\C^n$ for which $\phi$ gives an isometric correspondence between the two components of $\Sigma$ and the two affine planes $\hat w+P_1$ and $\hat w+P_2$. In other words, $F$ is made up of a pair of planes of type as in Example~\ref{ex:planes}, with $N=2$ and $\bar\theta_1=\bar\theta_2=\bar\theta$.
\item $\Sigma$ is connected, $\phi$ is a proper embedding, and the image $L$ of
$\zeta\circ\phi=\pi_\zeta\circ F_{-1}$ is an exact special Lagrangian submanifold of $\C^n$ that, up to a rigid motion of $\C^n$, is a Lawlor neck \cite[Example~2.24]{lls21}. In particular, $F_{-1}$ is a Legendrian lift of $L$, and $F$ moves in the Reeb direction with speed $-4\bar\theta\,\partial_z$.
\end{enumerate}
\end{theorem}

\begin{proof}
Theorem~\ref{thm:retention}(b) implies $\nu^\perp=2\delta_{\bar\theta}$ and Proposition~\ref{prop:single}
yields $\theta\equiv\bar\theta$, $H\equiv0$ and $F_t=\tau_{-4\bar\theta(t+1)}\circ F_{-1}$, so that
$\pi\circ F_t=\phi$ and $\mu_{F_t}=\mu_{F_{-1}}$ for all $t<0$. Applying
Lemma~\ref{lem:proj-proper} to $G=F_{-1}$ we infer that the immersion $\phi$ is proper and the varifold
$V$ of $\phi$ is stationary and integral with $\|V\|=\phi_\#\mu_{F_{-1}}$. Let
$\eta_\lambda(w):=\lambda w$ for $\lambda>0$. The weights of the varifolds $(\eta_{\lambda_i})_\#V$
approach $|P_1|+|P_2|$ by \eqref{eq:two-planes}, since
$\pi\circ F^i_s=\lambda_i\phi$.

\emph{Double points.} Let $x_1,x_2\in\Sigma$ with $x_1\ne x_2$ and suppose that $\phi(x_1)=\phi(x_2)=:\hat w$. Choose $t_*\in(-\infty,0)$ and define $q:=F_{t_*}(x_1)$ such that $\pi(q)=\hat w$. For $t<t_*$
and $k=2$
Proposition~\ref{prop:density} yields $\int\rho_{(q,t_*)}\,d\mu_t\ge2$. This
$t\mapsto \int\rho_{(q,t_*)}\,d\mu_t$
is non-increasing by Corollary~\ref{cor:mono}(a) and it approaches $\Theta^\perp_{-\infty}=2$ as
$t\to-\infty$ by Proposition~\ref{prop:entropy}(a) and Theorem~\ref{thm:retention}(a), so that it must be constant, namely $2$.
Corollary~\ref{cor:mono}(c)
implies that $(\overline\nabla f_q)^\perp=-\tau H=0$ on $F_t$ for all
$t<t_*$. The vector $\overline\nabla f_q=(\ell_q)_*\overline\nabla f$ is the horizontal lift of $\frac12(w-\hat w)$.
The map $\pi$ sends the tangent planes of $F_t$ isometrically onto those of $\phi$, so the vector field
$w-\hat w$ is tangent to $\phi$ at each point.

Just as in the step ``the projections are cones'' in the proof of Lemma~\ref{lem:static}, the varifold $V$ is invariant under dilations with respect to $\hat w$ and the associated Euler field. For $k=1,2$ let $T_k$ be the tangent plane to $\phi$ at $x_k$. Locally around $x_k$, the mapping $\phi$ is an embedding into the graph $\{\hat w+v+g_k(v)\}$ of a smooth map $g_k\colon T_k\to T_k^\perp$, locally defined near $0$ and such that $g_k(0)=0$ and $dg_k(0)=0$. Since $v+g_k(v)$ is tangent to this graph, one has $g_k(v)=dg_k(v)v$. Thus $\frac d{d\sigma}\big(\sigma^{-1}g_k(\sigma v)\big)=0$ for $\sigma\in(0,1]$, and hence $g_k(v)=\lim_{\sigma\to0}\sigma^{-1}g_k(\sigma v)=0$. Then for a ball $B$ centred at $\hat w$, $\phi$ maps disjoint neighbourhoods of $x_1$ and $x_2$ onto $(\hat w+T_1)\cap B$ and $(\hat w+T_2)\cap B$ respectively, and $\|V\|\ge |\hat w+T_1|\llcorner B+|\hat w+T_2|\llcorner B$.
By dilational invariance, $\|V\|\ge|\hat w+T_1|+|\hat w+T_2|$, where $|\hat w+T|$ is the translation of $|T|$. Since $\int\rho_{(q,t_*)}\,d\mu_t=\int\rho_{t-t_*}(w-\hat w)\,d\|V\|=2$ for all $t<t_*$, and each plane makes the contribution of $1$, the non-negative measure $\|V\|-|\hat w+T_1|-|\hat w+T_2|$ vanishes on integration with a strictly positive function. Hence
\begin{equation}\label{eq:two-affine}
\|V\|=|\hat w+T_1|+|\hat w+T_2| .
\end{equation}
It is seen that dilation by $\lambda_i\to0$ implies $|T_1|+|T_2|=|P_1|+|P_2|$. Then $T_1$ and $T_2$ are $P_1$ and $P_2$ in some order; by reordering we may assume $T_k=P_k$.

Let $\Sigma'$ be any component of $\Sigma$. By \eqref{eq:two-affine}, $\phi(\Sigma')\subset(\hat w+P_1)\cup(\hat w+P_2)$, where the two affine planes intersect in a single point $\hat w$. Since $\phi$ is a proper immersion, $\phi^{-1}(\hat w)$ is a finite set. Since $n\ge2$, removal of a finite number of points keeps a connected manifold connected. This means that $\phi(\Sigma')$ lives on one of the two affine planes. Then a local isometry from a complete, connected Riemannian manifold to $\R^n$ is a covering map and therefore an isometry. This implies that $\phi$ maps each component isometrically onto one of $\hat w+P_1$ and $\hat w+P_2$. According to \eqref{eq:two-affine}, there is exactly one component of each kind. As above in the proof of Lemma~\ref{lem:lift-translator}, for a connected manifold, two Legendrian immersions of it having the same projection differ by a vertical shift. This shows that $F_{-1}$ maps each component onto a Legendrian plane lying over $\hat w+P_k$, proving (a).

\emph{No double points.} Now let $\phi$ be injective. Then both $\phi$ and $\zeta\circ\phi$ are proper injective immersions, and $\zeta\circ\phi$ is an embedding onto a closed submanifold $L$ of $\C^n$. Suppose that $\Sigma$ is disconnected. Then according to Proposition~\ref{prop:density}, it contains at most $\lfloor \Theta_{-\infty}\rfloor=2$ connected components, and therefore, there exist precisely two, namely $\Sigma_1$ and $\Sigma_2$. The restrictions $F|_{\Sigma_l}$ are ancient solutions (see Remark~\ref{rem:hypotheses}(c)). Their transverse entropies are not smaller than their contact entropies, not smaller than one (see Propositions~\ref{prop:entropy}(a) and~\ref{prop:density}), and the sum of their transverse entropies equals $\Theta^\perp_{-\infty}=2$. Therefore, each entropy of $F|_{\Sigma_l}$ equals one, and by Theorem~\ref{thm:entropy-one}, $\phi$ is an embedding of $\Sigma_l$ onto an affine plane $w_l+T_l$. As above, $|T_1|+|T_2|=|P_1|+|P_2|$ and $\{T_1,T_2\}=\{P_1,P_2\}$. But then the two affine planes meet because $P_1\oplus P_2=\C^n$, which contradicts the injectivity of $\phi$. Thus, $\Sigma$ must be connected.

Being minimal, \(L\) has locally constant Lagrangian angle, up to an integer multiple of \(2\pi\), via \(H=J\nabla\vartheta\) \cite[(2.3)]{lls21}. Hence, the angle mod \(\pi\), which is invariant under change of orientation, is a constant on the connected manifold \(L\). This shows that \(e^{-i\psi}\Omega\) defines a real volume form on \(L\) for some \(\psi\). This implies that \(L\) is orientable and special Lagrangian in the terminology of \cite[Definition~2.5]{lls21}. In addition, \(L\) is exact: \(\overline\beta=-\pi_\zeta^*\lambda\) and \(F_{-1}\) is Legendrian imply that \((\zeta\circ\phi)^*\lambda=\frac12d(z\circ F_{-1})\). By virtue of the condition (H3), \(L\) has bounded area ratios in the sense of \cite[(2.8)]{lls21} since a Euclidean ball of radius \(r\) with respect to \(\zeta\) coordinates corresponds to a horizontal ball of radius \(2r\).

The varifolds \((\eta_{\lambda_i})_\#V\) are stationary and integral, their weight measures converge to \(|P_1|+|P_2|\). According to Allard’s compactness theorem \cite[42.7, 42.8]{si83}, since an integral varifold is uniquely defined by its weight measure, they converge as varifolds to \(P_1\cup P_2\) with multiplicity one on each plane. Due to the linear isometry property of \(\zeta\), the blow-down of \(L\) with respect to \(\sigma_i=\lambda_i^{-1}\), see \cite[(2.9)]{lls21}, is the union \(\zeta(P_1)\cup\zeta(P_2)\) of transversely intersecting planes, each having multiplicity one.

According to \cite[Theorem~5.3]{lls21}, \(L\) is, up to rigid motions, either a Lawlor neck or the union of transversely intersecting planes. As two transverse planes do not form a submanifold around the point of their intersection, while \(L\) is an embedded submanifold, \(L\) is, up to a rigid motion, a Lawlor neck. Therefore, the statement (b) is true.
\end{proof}

For instance (case (a)), both planes have the same Legendrian angle which merely implies they travel in the same rate within the Reeb direction. Although, being special Lagrangian planes, their phases can still be different. Both cases do take place, by Examples~\ref{ex:planes} and~\ref{ex:slag}.

\subsection{Distinct angles}\label{subsec:distinct}
If the two angles of Theorem~\ref{thm:retention} are not equal, the flow is a pair of
planes. For exact Lagrangian ancient solutions the corresponding statement is
\cite[Proposition~4.1]{lls21}. In its proof the
two sheets of the rescaled flows have to be separated within a ball in $\C^n$ where they intersect. This
separation is achieved using \cite[Theorem~3.5]{lls21}, which rests on an isoperimetric
inequality and requires the almost calibrated condition for $n>2$. The two planes of the
contact blow-down in $\Hn$ do not intersect at negative times. So at a time $s$, they
are at different heights, namely $4|s|\theta_1$ and $4|s|\theta_2$. The lower bound of
contact density, see Proposition~\ref{prop:density}, is valid everywhere for the flow at
all scales. So at a fixed negative time, every point of the rescaled flows over
a horizontal ball is close to one of the two heights. This
separates the flow into two. The two planes are far apart in $\C^n$ away from the
origin. The flow has bounded curvature within an annulus. So there is no point moving
inside a smaller ball from outside. Therefore each piece is its own flow up to the time
$0$. The Gaussian density of each piece is at most slightly larger than one. Therefore, the local
regularity theorem from \cite{Regularity} controls the curvature up to time $0$. After
rescaling, the mean curvature of $F$ vanishes. The plan is that of \cite[Theorem~3.25]{TwoPlane},
which concerns a closed flow with a two-plane contact tangent flow at a finite time.

Let us use the regularity theorem as follows. Let $A\subset\C^n$ be open such that
$A\ne\C^n$. Let $t_1<t_2$. Let $\Sigma$ be an $n$-manifold with no boundary, and
$\mathcal N\subset\Sigma\times(t_1,t_2)$ be an open set. Consider the slices of $\mathcal N$
$\mathcal N_t:=\{x:(x,t)\in\mathcal N\}$. By a \emph{local flow over $A\times(t_1,t_2)$} we mean a
smooth map $G\colon\mathcal N\to\Hn$ and a smooth function $\theta\colon\mathcal N\to\R$ such
that every $G_t:=G(\cdot,t)$ is a Legendrian immersion of $\mathcal N_t$, (H1) is satisfied on
$\mathcal N$, and the map $(x,t)\mapsto(G(x,t),t)$ is proper from $\mathcal N$ to
$\pi^{-1}(A)\times(t_1,t_2)$. Let $\rho^\chi_{(G(x,t),t)}$ be the contact kernel of the centre
$(G(x,t),t)$ along $G$, for $(x,t)\in\mathcal N$ as in
Section~\ref{subsec:kernels}, and let
\[
d(x,t):=\min\big\{\dist\big(\pi(G(x,t)),\C^n\setminus A\big),\ (t-t_1)^{1/2}\big\},
\]
where $w$ are the coordinates and the distance is the Euclidean one.

\begin{proposition}\label{prop:local-reg}
There are constants $\eps_0\in(0,\frac12]$ and $C_0$, depending only on $n$, $a$ and $C_\theta$, with the following property.
Let $(G,\theta)$ be a local flow over $A\times(t_1,t_2)$ such that
\[
\int_{\mathcal N_{t-\sigma}}\rho^\chi_{(G(x,t),t)}\,d\mu_{G_{t-\sigma}}\le1+\eps_0
\qquad\text{for all }(x,t)\in\mathcal N\text{ and all }0<\sigma<d(x,t)^2 .
\]
Then the second fundamental form $B$ and the mean curvature vector $H$ of $G_t$ satisfy
\[
|B|(x,t)\le\frac{C_0}{d(x,t)},\qquad |H|(x,t)\le\frac{\sqrt n\,C_0}{d(x,t)}
\qquad\text{for all }(x,t)\in\mathcal N .
\]
\end{proposition}

\begin{proof}
The proof proceeds like in \cite[Corollary~2.16]{Regularity} using the theorem for the model \cite[Theorem~5.6]{Regularity} instead of the theorem for the compact manifolds. The terminology used is as in \cite[Section~2.2]{Regularity}. A local flow over $A\times(t_1,t_2)$ is a smooth local Legendrian flow in the open set $\cU:=\pi^{-1}(A)\times(t_1,t_2)$ for the model structure \cite[Definition~2.3]{Regularity}. Choose $(x,t)\in\mathcal N$ and set $X:=(G(x,t),t)$. The restriction $G^{\le t}$ of $G$ to $\mathcal N\cap\{t'\le t\}$ is a smooth local Legendrian flow with upper end $t$ in $\cU_t:=\cU\cup\{t'>t\}$ \cite[Remark~2.4(2)]{Regularity}. Given points $Y=(q',t')$ and $Y''=(q'',t'')$, the quasi-distance of \cite[Section~2.2]{Regularity} is
\[
\|Y''-Y\|=\max\big\{|w(q'')-w(q')|,\ \mathsf b^{-1}|z_{q'}(q'')|^{1/2},\
|t''-t'|^{1/2}\big\},\qquad\mathsf b^2=8C_\theta+4 ,
\]
and the distance $d(Y,\cU_t)$ is the infimum of $\|Y''-Y\|$ over the points $Y''\notin\cU_t$. Such a point has $t''\le t$, and either
(1)~$\pi(q'')\notin A$ or
(2)~$t''\le t_1$.
Let $Y=(G(y,t'),t')$ with $(y,t')\in\mathcal N$ and $t'\le t$. The points $Y''$ of type (1) give the infimum $\dist(\pi(G(y,t')), \C^n\setminus A)$, which is attained with $t''=t'$ and $z_{q'}(q'')=0$, and those of type (2) give $(t'-t_1)^{1/2}$, attained with $q''=q'$ and $t''=t_1$. In other words $d(Y,\cU_t)=d(y,t')$.
The slices of $G^{\le t}$ before the time $t'$ are those of $G$. Hence the hypothesis says that $G^{\le{t}}$ satisfies the density bound of \cite[Theorem~5.6]{Regularity} in $\cU_t$, where $\eps_0$ is the constant $\eps$ of that theorem for the exponent $\alpha=\frac{1}{2}$. By that theorem, the regularity scale of the trace of $G^{\le t}$ at $X$ is at most $C/d(x,t)$,
with a constant $C\ge3$. Hence the radius $r:=d(x,t)/(2C)$ is admissible at $X$ \cite[Lemma~2.12(a)]{Regularity}, and the cylinder of radius $3r<d(x,t)$ about $X$ lies in $\cU_t$. Applying \cite[Lemma~3.5(iii)]{Regularity}, we obtain $|B|(x,t)\le C_1/r=2CC_1/d(x,t)$. The constants $C$ and $C_1$
depend only on $n$, $a$, and $C_\theta$. The desired estimation for $H$ follows from $|H|\le\sqrt n\,|B|$.
\end{proof}

We shall compare Gaussian integrals of converging measures at varying centres and scales.
For \(w_0\in\C^n\) and \(\tau>0\), the function \(\rho_{-\tau}(w-w_0)\) is the transverse kernel of a centre \((\hat y,t_*)\) with \(\pi(\hat y)=w_0\), at the time \(t_*-\tau\).
For \(P\subset\C^n\) as \(n\)-dimensional linear subspace,
\begin{equation}\label{eq:gauss-plane}
\int\rho_{-\tau}(w-w_0)\,d|P|(w)=e^{-\dist(w_0,P)^2/(16\tau)} ,
\end{equation}
as \(|w-w_0|^2=|w-p_0|^2+\dist(w_0,P)^2\) for \(w\in P\) when \(p_0\in P\) lies closest to \(w_0\), and \(\int\rho_s\,d|P|=1\).

\begin{lemma}\label{lem:uniform}
Let $m_i$ and $m$ be Radon measures on $\C^n$ such that
$m_i(\{|w-w_0|<R\}) \le D_0 R^n$ for all $i$, $w_0\in \C^n$ and $R > 0$.
Let $O\subset\C^n$ be open, and suppose that
$\int\varphi\,d m_i\to\int\varphi\,dm$ for every $\varphi\in C_c(O)$.
Let $\psi\in C(\C^n)$ with $0\le\psi\le1$, and suppose that
$O=\C^n$ or that $\psi$ has compact support in $O$.
Then, for every compact set $\cK\subset\C^n\times(0,\infty)$,
\[
\sup_{(w_0,\tau)\in\cK}\Big|\int\psi(w)\,\rho_{-\tau}(w-w_0)\,dm_i(w)
-\int\psi(w)\,\rho_{-\tau}(w-w_0)\,dm(w)\Big|\to0 .
\]
\end{lemma}

\begin{proof}
Otherwise there are $\eps>0$, a subsequence and points $(w_i,\tau_i)\in\cK$, converging to
some $(w_0,\tau)\in\cK$, for which the difference is at least $\eps$. As $\tau>0$, we find the uniform
convergence of the $\rho_{-\tau_i}(\cdot-w_i)$ to $\rho_{-\tau}(\cdot-w_0)$ on $\C^n$. Taking
$\kappa\in C_c(\C^n)$ with $0\le\kappa\le1$, we have
$\psi\kappa\,\rho_{-\tau}(\cdot-w_0)\in C_c(O)$ and the $m_i(\spt\kappa)$ bounded. Then
\begin{gather*}
\int\psi\kappa\,\rho_{-\tau_i}(w-w_i)\,dm_i\to\int\psi\kappa\,\rho_{-\tau}(w-w_0)\,dm,\\
\int\psi\kappa\,\rho_{-\tau_i}(w-w_i)\,dm\to\int\psi\kappa\,\rho_{-\tau}(w-w_0)\,dm .
\end{gather*}
If $\spt\psi$ is compact subset of $O$ we may take $\kappa=1$ on $\spt\psi$, contradicting the
subsequence choice. If $O=\C^n$ the $m$ has the same bound on balls as the $m_i$. Set
$\bar r,\bar\tau$ so that for $(w_0',\tau')\in\cK$, $|w_0'|\le\bar r$,
$\tau'\le\bar\tau$. Take $\kappa=1$ on $\{|w|\le r\}$ for $r>\bar r$. Then as in the proof of
Lemma~\ref{lem:tails}(c), the integrals of $\rho_{-\tau_i}(\cdot-w_i)$ over
$\{|w|\ge r\}$ with $m_i$ and $m$ are $\le2^{3n/2}(D_0/\omega_n)e^{-(r-\bar r)^2/(32\bar\tau)}$,
and this is $<\eps/4$ for sufficiently large $r$. Contradiction again.
\end{proof}

\begin{theorem}\label{thm:distinct-angles}
Let $(F,\theta)$ satisfy hypotheses in Theorem~\ref{thm:retention}, and let
$\theta_1\ne\theta_2$. Then the only two components of $\Sigma$ are $\Sigma_1,\Sigma_2$,
and $\hat y_1,\hat y_2\in\Hn$ exist for which for $k=1,2$ and all $t<0$
$\theta\equiv\theta_k$ on $\Sigma_k$, and $F_t$ is a diffeomorphism from $\Sigma_k$ to
the Legendrian plane
$\ell_{\hat y_k}\big(P_k\times\{-4\theta_kt\}\big)$. So $F$ is Example~\ref{ex:planes}
with planes and $N=2$.
\end{theorem}

\begin{proof}
We pass to the subsequence given by Theorem~\ref{thm:retention}(b). Each $(F^i,\theta^i)$ is an ancient solution, according to Lemma~\ref{lem:symmetries}(c), with the constants $C_\theta$, $D_0$, which do not depend on $i$.
The mean curvature vector of $F^i_s$ is denoted $H^i$, while $z$ stands for the height coordinate. We put $\varkappa:=|\theta_1-\theta_2|>0$.

\noindent{\it{Constants.}} Let $\eps_0$ and $C_0$ be the constants occurring in Proposition~\ref{prop:local-reg}.
Since $P_1\cap P_2=\{0\}$, the function $w\mapsto\max_k\dist(w,P_k)$ is positive at every point from the unit sphere of $\C^n$ being simultaneously homogeneous of degree one. Therefore, there exists $c_0>0$ such that
\begin{equation}\label{eq:c0}
\max_{k=1,2}\dist(w,P_k)\ge c_0|w|\qquad\text{for all }w\in\C^n .
\end{equation}
Take the function $\varsigma_0$ appearing in Lemma~\ref{lem:cutoff}, and
set, for every $R>0$, $\psi_R:=\varsigma_0(|w|/R)$.
Then, by the proof of that lemma, there holds along every flow satisfying (H1), with a constant $C_\zeta=C_\zeta(n,\varsigma_0)$,
\begin{equation}\label{eq:cutoff-error}
\big|(\partial_t-\Delta)\psi_R\big|\le C_\zeta R^{-2}\,1_{\{R\le|w|\le2R\}} .
\end{equation}
Now take $R_0\ge1$ such that $e^{-c_0^2R_0^2/64}\le\eps_0/4$, and $R_1\ge\max\{R_0+1,\ 2\sqrt n\,C_0,\ 4\}$ so that
\begin{equation}\label{eq:R1}
C_*D_0R_1^{-2}\le\frac{\eps_0}4,\qquad C_*:=2^{n+1}C_\zeta\Big(\frac{8n}{\pi e}\Big)^{n/2} .
\end{equation}

{\noindent\it{Step 1: Curvature bound in an annulus.}} For large $i$ we will show that there holds
\begin{equation}\label{eq:annulus}
|H^i|(x,s)\le\sqrt n\,C_0\qquad\text{whenever }s\in[-2,0)\text{ and }
2R_1\le|w(F^i_s(x))|\le4R_1 .
\end{equation}
Let us denote $A:=\{R_0<|w|<8R_1\}$.
The set $\mathcal N^i$ is defined as the set consisting of the points $(x,s)\in\Sigma\times(-3,0)$ for which $\pi(F^i_s(x))\in A$.
By (H2) the flow $F^i$, restricted to $\mathcal N^i$, is a local one over $A\times(-3,0)$. Pick up $(x,s)\in\mathcal N^i$, $q:=F^i_s(x)$, and $0<\sigma<d(x,s)^2$. Hence $\sigma<s+3$. From this, applying Corollary~\ref{cor:mono}(a) to the ancient solution $F^i$ and the centre $(q,s)$, where we take into account that $\chi\le1$,
there results
\[
\int_{\mathcal N^i_{s-\sigma}}\rho^\chi_{(q,s)}\,d\mu_{F^i_{s-\sigma}}
\le\int\rho_{(q,s)}\,d\mu_{F^i_{s-\sigma}}\le\int\rho_{(q,s)}\,d\mu_{F^i_{-4}}
=\int\rho_{-\tau}(w-\pi(q))\,d\big(\pi_\#\mu^i_{-4}\big)(w),
\]
with $\tau:=s+4\in(1,4)$,
whereas $\pi_\#\mu^i_{-4}\to|P_1|+|P_2|$ weakly on $\C^n$ by virtue of Theorem~\ref{thm:retention}(b).
From Lemma~\ref{lem:uniform} with $O=\C^n$ and $\psi\equiv1$, combined with \eqref{eq:gauss-plane} and \eqref{eq:c0}, we conclude that
\begin{multline*}
\limsup_{i\to\infty}\ \sup\Big\{\int\rho_{-\tau}(w-w_0)\,d\big(\pi_\#\mu^i_{-4}\big)(w):\
R_0\le|w_0|\le8R_1,\ 1\le\tau\le4\Big\}\\
\le1+e^{-c_0^2R_0^2/64}\le1+\frac{\eps_0}4 .
\end{multline*}
Consequently for large $i$ the hypothesis of Proposition~\ref{prop:local-reg} is met in $\mathcal N^i$ with the upper estimate $|H^i|\le \sqrt{n}\, C_0/d$.
It follows further that for $s\in[-2,0)$ and $2R_1\le|w(F^i_s(x))|\le4R_1$ there holds
$d(x,s)=\min\{|w(F^i_s(x))|-R_0,\ 8R_1-|w(F^i_s(x))|,\ (s+3)^{1/2}\}\ge1$,
since $R_1\ge R_0+1$. This gives \eqref{eq:annulus}.

Step~2: \emph{two heights at time~$-2$.} We claim that for all sufficiently large~$i$, every $x\in\Sigma$ with
$|w(F^i_{-2}(x))|\le4R_1+1$ satisfies
\begin{equation}\label{eq:bands}
\big|z(F^i_{-2}(x))-8\theta_k\big|<2\varkappa\qquad\text{for some }k\in\{1,2\} .
\end{equation}
Here $[8\theta_k-2\varkappa,8\theta_k+2\varkappa]$, $k=1,2$,
are disjoint intervals. Thus, $k$ is determined uniquely. Suppose for contradiction that our
claim does not hold; after passing to a subsequence if needed we then have points $q_i=F^i_{-2}(x_i)$
with $|w(q_i)|\le4R_1+1$ and
$|z(q_i)-8\theta_k|\ge2\varkappa$ for $k=1,2$.
From Proposition~\ref{prop:density}, applied to the ancient solution $F^i$, we obtain
\begin{equation}\label{eq:density-qi}
\int\rho^\chi_{(q_i,-2)}\,d\mu_{F^i_{-2-\sigma}}\ge1\qquad\text{for every }\sigma>0 .
\end{equation}
For any point $q\in\Hn$ and any $\sigma>0$, let
\[
\Gamma^\sigma_q(p,\vartheta):=\rho_{-\sigma}\big(w(p)-w(q)\big)\,
\chi\big(z_q(p)/\sigma-4\vartheta\big),\qquad(p,\vartheta)\in\Hn\times\R ,
\]
which is a real-valued continuous function, attaining its values between~$0$ and
$(4\pi\sigma)^{-n/2}$. The integral in~\eqref{eq:density-qi} is
$\int\Gamma^\sigma_{q_i}\,d\fm^i_{-2-\sigma}$, and by Lemma~\ref{lem:tails}(c) and~(d) the set
$\{|w-w(q_i)|\ge r\}\cup\{|z_{q_i}|\ge Z\}$ contributes to it at most
\[
\tail_\sigma(r,Z):=2^{3n/2}\frac{D_0}{\omega_n}\,e^{-r^2/(32\sigma)}
+(4\pi\sigma)^{-n/2}D_0r^n\,e^{-a(Z/\sigma-4C_\theta)_+^2}\qquad(r,Z>0).
\]

In the first case, assume first that heights $z(q_i)$ are unbounded. Re-indexing, we can assume
that $|z(q_i)|\to+\infty$. Let $\sigma=1$ and choose $r$ and $Z$ with
$\tail_1(r,Z)\le \frac12$. On the region where
$\{|w-w(q_i)|\le r,\ |z_{q_i}|\le Z\}$ we have $|w|\le R':=4R_1+1+r$ as well
as, according to~\eqref{eq:centred},
$|z-z(q_i)|\le Z+R'^2$,
and in view of~\eqref{eq:density-qi} we obtain
\[
\tfrac12\le(4\pi)^{-n/2}\,\mu^i_{-3}\big(\{|w|\le R',\ |z|\ge|z(q_i)|-Z-R'^2\}\big) .
\]
The expression on the right tends to zero as $i\to\infty$, because $F$ is uniformly vertically tight by
Theorem~\ref{thm:retention}(a). This is a contradiction.

We conclude that the heights \(z(q_i)\) are bounded. Passing to a subsequence, assume that \(q_i\to q\) and \(|z(q)-8\theta_k|\ge 2\varkappa\) for \(k=1,2\). For any choice of \(\sigma>0\) and \(r,Z>0\), there is \(\hat\psi\in C_c(\Hn)\), \(0\le\hat\psi\le1\), such that
\(\hat\psi=1\) on a neighbourhood of the compact set
\(\ell_q(\{|w|\le r,\ |z|\le Z\})\).
For sufficiently large \(i\),
\(\hat\psi=1\)
on \(\ell_{q_i}(\{|w|\le r,\ |z|\le Z\})=\{|w-w(q_i)|\le r,\ |z_{q_i}|\le Z\}\),
and \eqref{eq:density-qi} gives
\[
1-\tail_\sigma(r,Z)\le\int\hat\psi\,\Gamma^\sigma_{q_i}\,d\fm^i_{-2-\sigma} .
\]
The functions \(\hat\psi\,\Gamma^\sigma_{q_i}\) converge uniformly on \(\Hn\times[-C_\theta,C_\theta]\) to \(\hat\psi\,\Gamma^\sigma_q\), and the measures \(\fm^i_{-2-\sigma}\), which are supported in the same set, converge weakly to \(\fm_{-2-\sigma}\) by Theorem~\ref{thm:retention}(b). Hence we have
\(1-\tail_\sigma(r,Z)\le\int\Gamma^\sigma_q\,d\fm_{-2-\sigma}\).
Sending now \(Z\to\infty\) and then \(r\to\infty\), and using the expression for \(\fm_{-2-\sigma}\), we note first that, on the \(k\)th plane, the corresponding height is \(4(2+\sigma)\theta_k\) and the angle is \(\theta_k\). Next,
\(z_q\big((w,4(2+\sigma)\theta_k)\big)/\sigma-4\theta_k=g_k(w)/\sigma\).
Here
\(g_k(w):=z_q\big((w,8\theta_k)\big)\).
This means that
\begin{equation}\label{eq:static-density}
1\le\sum_{k=1}^2\int\rho_{-\sigma}\big(w-w(q)\big)\,\chi\big(g_k(w)/\sigma\big)\,d|P_k|(w)
\qquad\text{for every }\sigma>0 .
\end{equation}
By \eqref{eq:centred}, \(g_k\) is affine, \(g_k(w(q))=8\theta_k-z(q)\)
and, moreover,
\(|g_k(w)-g_k(w(q))|\le\frac12|w(q)|\,|w-w(q)|\).
In particular, on
\(\{|w-w(q)|\le r_0\}\), where \(r_0:=2\varkappa/(1+|w(q)|)\),
we have \(|g_k|\ge \varkappa\);
in which case we get
\(\chi(g_k/\sigma)\le e^{-a\varkappa^2/\sigma^2}\),
whereas by \eqref{eq:gauss-plane}
\(\int\rho_{-\sigma}(w-w(q))\,d|P_k|\le1\).
On the complement of this set we use \(\chi\le1\) and proceed as in the proof of Lemma~\ref{lem:tails}(c), with the bound \(|P_k|(\{|w-w_0|<R\})\le2^{-n}\omega_nR^n\).
We arrive at the estimate of the \(k\)th integral in \eqref{eq:static-density} by
\(e^{-a\varkappa^2/\sigma^2}+2^{n/2}e^{-r_0^2/(32\sigma)}\),
which tends to \(0\) as \(\sigma\downarrow  0\).
This is in contradiction to
\eqref{eq:static-density}, completing the proof
of \eqref{eq:bands}.

\emph{Step 3: two parts, and no entry.} From here on $i$ is so large that \eqref{eq:annulus} and the claim of Step~2 are true. For $k=1,2$ let
\[
\cQ^i_k:=\big\{x\in\Sigma:\ |w(F^i_{-2}(x))|<4R_1,\
\big|z(F^i_{-2}(x))-8\theta_k\big|<2\varkappa\big\} .
\]
These are disjoint open subsets of $\Sigma$ whose closures are compact as $F_{-2}^i$ is proper; also, by Step 2 any $x$ such that $|w(F^i_{-2}(x))|<4R_1$ lies in $\cQ^i_1\cup\cQ^i_2$. If $x\in\overline{\cQ^i_k}$, then $|w(F^i_{-2}(x))|\le4R_1$ and $|z(F^i_{-2}(x))-8\theta_k|\le2\varkappa$.
Since Step 2 is true by assumption from here on, and, furthermore, two closed segments do not overlap, for every such $x$ the condition in \eqref{eq:bands} holds as well with the same $k$. We have shown that
\begin{equation}\label{eq:part-boundary}
|w(F^i_{-2}(x))|=4R_1\qquad\text{for }x\in\overline{\cQ^i_k}\setminus\cQ^i_k .
\end{equation}
We claim that for every $x \in \Sigma$ the following is satisfied:
\begin{equation}\label{eq:no-entry}
|w(F^i_{-2}(x))|\ge4R_1\quad\Longrightarrow\quad|w(F^i_s(x))|>2R_1\ \text{ for all }
s\in[-2,0) .
\end{equation}
Indeed suppose that, in addition to $|w(F^i_{-2}(x))| \geq 4 R_1$, there exists $s \in (-2,0)$ satisfying $|w(F^i_s(x))| \leq 2 R_1$. Let us denote by $s_b$ the last time in $[-2,s]$ with $|w(F^i_{s_b}(x))|\ge4R_1$, and by $s_a$ the first time in $[s_b,s]$ with $|w(F^i_{s_a}(x))|\le2R_1$.
Then $|w(F^i_{s_b}(x))|=4R_1$, $|w(F^i_{s_a}(x))|=2R_1$, and $2R_1\le|w(F^i_{s'}(x))|\le4R_1$ for $s'\in[s_b,s_a]$.
Applying (H1), we have $\partial_s(\pi\circ F^i)=\pi_*H^i$, and the Euclidean norm of this vector in the coordinates $w$ is $2|H^i|$, so by \eqref{eq:annulus} we get
\[
2R_1\le\int_{s_b}^{s_a}2\,|H^i|(x,s')\,ds'\le2\sqrt n\,C_0\,(s_a-s_b)<4\sqrt n\,C_0 ,
\]
a contradiction with the assumption $R_1\geq 2 \sqrt{n}\cdot C_0$, which completes the argument for the inequality \eqref{eq:no-entry}.

We are going to make use of its two consequences.
Namely, if $|w(F^i_s(x))| \leq 2 R_1$, $s \in [-2,0)$, then $|w(F^i_{-2}(x))| <4R_1$, and thus $x \in \cQ^i_1\cup\cQ^i_2$. Secondly, applying \eqref{eq:part-boundary}, \eqref{eq:no-entry}, for every $s_1\in(-2,0)$ the compact set
\begin{equation}\label{eq:part-support}
\big\{(x,s)\in\overline{\cQ^i_k}\times[-2,s_1]:\ |w(F^i_s(x))|\le2R_1\big\}
\quad\text{is contained in }\cQ^i_k\times[-2,s_1] .
\end{equation}

\emph{Step 4: Density of each part.} Set $\psi:=\psi_{R_1}$; thus, $\psi$ equals~1 when
$\{|w|\le R_1\}$ and equals 0 when $\{|w|\ge2R_1\}$. Pick any fixed number~$k$ and any centre $X_*=(\hat y,s_*)$
such that $|\pi(\hat y)|\le R_1/2$ and $s_*\in(-1,0)$. Also, as always, let $\rho$ and $\cS$ be the corresponding
quantities for $F^i$. For $s\in[-2,s_*)$ define the quantity $I(s)$ to be that given below:
\[
I(s):=\int_{\cQ^i_k}\psi(F^i_s)\,\rho\,d\mu_{F^i_s} .
\]
By \eqref{eq:part-support}, for $s\le s_1<s_*$ the integrand vanishes outside a compact subset of
$\cQ^i_k$ which does not depend on $s$. We may therefore differentiate under the integral
and integrate by parts, as in Step~1 of the proof of Proposition~\ref{prop:mono}.
Since $\partial_s\,d\mu_{F^i_s}=-|H^i|^2d\mu_{F^i_s}$ and $(\partial_s+\Delta-|H^i|^2)\rho =-\,\!|\cS|^2\!\rho$,
we then get
\[
I'(s)=\int_{\cQ^i_k}\Big(\rho\,(\partial_s-\Delta)\psi-\psi\,|\cS|^2\rho\Big)\,d\mu_{F^i_s}
\le C_\zeta R_1^{-2}\int_{\{R_1\le|w|\le2R_1\}}\rho\,d\mu^i_s ,
\]
via estimate \eqref{eq:cutoff-error}.
On $\{|w|\ge R_1\}$ holds $|w-\pi(\hat y)|\ge R_1/2$ and consequently $\rho\le \max\limits_{\tau>0}(4\pi\tau)^{-n/2}
 e^{-R_1^2/(64\tau)}=(8n/(\pi e))^{n/2}R_1^{-n}.$ Besides, in view of (H3) we have
$\mu^i_s(\{|w|\le2R_1\})\le \,D_0(2R_1)^n$. Also because $s_*+2\le2$ the inequality~\eqref{eq:R1} implies
\begin{equation}\label{eq:part-mono}
I(s)\le I(-2)+C_*D_0R_1^{-2}\le I(-2)+\frac{\eps_0}4\qquad\text{for }s\in[-2,s_*) .
\end{equation}
At the time~$-2$ set $m^i_k:=(\pi\circ F^i_{-2})_\#\big(\mu_{F^i_{-2}}\llcorner\cQ^i_k\big)$.
Then
\[
I(-2)=\int\psi(w)\,\rho_{-\tau}\big(w-\pi(\hat y)\big)\,dm^i_k(w),\qquad
\tau:=s_*+2\in(1,2) .
\]
Let $\zeta^{(k)}\in C_c(\R)$ with $0\le \zeta^{(k)}\le 1$ be identically equal to $1$ on the interval $[8\theta_k-2\varkappa,8\theta_k+2\varkappa]$ and
equal to $0$ on $[8\theta_{3-k}-2\varkappa,8\theta_{3-k}+2\varkappa]$. Then by Theorem~\ref{thm:retention}(b)
and Step~3,
\[
\int\varphi\,dm^i_k=\int\varphi(w)\,\zeta^{(k)}(z)\,d\mu^i_{-2}\ \longrightarrow\
\int\varphi(w)\,\zeta^{(k)}(z)\,d\mu_{-2}=\int\varphi\,d|P_k| ,
\]
for $\varphi\in C_c(\{|w|<4R_1\})$, where $\mu_{-2}=\sum_j|P_j|\times\delta_{8\theta_j}$.
The measures $m^i_k$ satisfy the bound on balls of Lemma~\ref{lem:uniform}, by (H3). By that lemma
with $O=\{|w|<4R_1\}$, and by \eqref{eq:gauss-plane},
\[
\limsup_{i\to\infty}\ \sup\Big\{\int\psi(w)\,\rho_{-\tau}(w-w_0)\,dm^i_k(w):\
|w_0|\le R_1/2,\ 1\le\tau\le2\Big\}\le1 .
\]
With \eqref{eq:part-mono} we conclude that, for sufficiently large~$i$,
\begin{equation}\label{eq:part-density}
\int_{\cQ^i_k}\psi(F^i_s)\,\rho_{X_*}\,d\mu_{F^i_s}\le1+\frac{\eps_0}2
\end{equation}
for $k=1,2$, for all centres $X_*=(\hat y,s_*)$ with $|\pi(\hat y)|\le R_1/2$ and $s_*\in(-1,0)$, and for all $s\in[-2,s_*)$.

\emph{Step 5: a bound on the curvature up to the time $0$.} Set
$A':=\{|w|<R_1/2\}$,
and define $\mathcal N^i_k$ as $(x,s)\in\cQ^i_k\times(-1,0)$ such that $\pi(F^i_s(x))\in A'$
(which is an open subset of $\Sigma\times(-1,0)$). Then the restriction of $F^i$ to
$\mathcal N^i_k$
is a local flow on $A'\times(-1,0)$. In fact if $\cK\subset\pi^{-1}(A')\times(-1,0)$ is
compact then the preimage of $\cK$ in $\Sigma\times(-1,0)$ under $(x,s)\mapsto(F^i_s(x),s)$ is
compact
(by (H2)), and its intersection with $\overline{\cQ^i_k}\times(-1,0)$ is compact and belongs
to $\cQ^i_k\times(-1,0)$ (by \eqref{eq:part-support}),
therefore to
$\mathcal N^i_k$. If $(x,s)\in\mathcal N^i_k$, $q:=F^i_s(x)$ and $0<\sigma<d(x,s)^2$, then
$\sigma<s+1$. From $\psi=1$ on $\pi^{-1}(A')$ and $\chi\le1$, \eqref{eq:part-density} with
$X_*=(q,s)$ yields
\[
\int_{(\mathcal N^i_k)_{s-\sigma}}\rho^\chi_{(q,s)}\,d\mu_{F^i_{s-\sigma}}
\le\int_{\cQ^i_k}\psi(F^i_{s-\sigma})\,\rho_{(q,s)}\,d\mu_{F^i_{s-\sigma}}\le1+\frac{\eps_0}2 .
\]

On $\mathcal N^i_k$ we have $|H^i|\le\sqrt n\,C_0/d$ by Proposition~\ref{prop:local-reg},
with
$d(x,s):=\min\{R_1/2-|w(F^i_s(x))|,~(s+1)^{1/2}\}$. The first consequence in Step~3 ensures
that
any $(x,s)\in\Sigma\times[-\frac12,0)$ such that $|w(F^i_s(x))|\le R_1/4$ belongs to
$\mathcal N^i_1\cup\mathcal N^i_2$. And $d(x,s)\ge2^{-1/2}$ on these $(x,s)$ (provided
$R_1\ge4$). Therefore for $i$ large:
\begin{equation}\label{eq:curv-zero}
|H^i|(x,s)\le\sqrt{2n}\,C_0\qquad\text{whenever }s\in[-\tfrac12,0)\text{ and }
|w(F^i_s(x))|\le R_1/4 .
\end{equation}

\emph{Step 6: conclusion.} Fix $(x,t)\in\Sigma\times(-\infty,0)$. For large $i$, we have
$s_i:=\lambda_i^2t\in[-\frac12,0)$ and $|w(F^i_{s_i}(x))|=\lambda_i|w(F_t(x))|\le
R_1/4$. According to Lemma~\ref{lem:scaling} and \eqref{eq:curv-zero},
$|H|(x,t)=\lambda_i|H^i|(x,s_i)\le\lambda_i\sqrt{2n}\,C_0$. Therefore, by passing to the
limit as $i\to\infty$, $H\equiv0$ on $\Sigma\times(-\infty,0)$. Now we deduce from (H1) and
injectivity of $\overline\Phi$ for horizontal vectors that $\nabla\theta=0$
and $\partial_t\theta=\Delta\theta=0$. This implies that $\theta$ is constant on
$\Sigma'\times(-\infty,0)$ for any component $\Sigma'$ of $\Sigma$. Assuming that $\Sigma$ is
connected, it follows that $\theta$ must be constant, $\bar\theta$, and definition of
$\nu^\perp$ implies that $\nu^\perp=\Theta^\perp_{-\infty}\,\delta_{\bar\theta}$. This
contradicts $\nu^\perp=\delta_{\theta_1}+\delta_{\theta_2}$ with $\theta_1\ne\theta_2$
(Theorem~\ref{thm:retention}(b)). Proposition~\ref{prop:density} shows that $\Sigma$ has
at most $\lfloor\Theta_{-\infty}\rfloor=2$ components. Therefore, it has two
components, say $\Sigma_1$ and $\Sigma_2$. Similar to the proof of
Theorem~\ref{thm:equal-angles}, we get that $F|_{\Sigma_l}$ are ancient solutions with
contact entropies $\ge 1$ whose sum is $\Theta_{-\infty}=2$. Thus, the contact entropies of
$F|_{\Sigma_l}$ are $1$. Theorem~\ref{thm:entropy-one} implies that there exist Lagrangian
subspaces $P_l'$ and points $\hat y_l\in\Hn$ with constant $\bar\theta_l$ such that
$\theta\equiv\bar\theta_l$ on $\Sigma_l$ and $F_t$ is a diffeomorphism from $\Sigma_l$ to
$\ell_{\hat y_l}\big(P_l'\times\{-4\bar\theta_lt\}\big)$ for any $t<0$. In this case, for
any $s<0$ we have for such a flow and $\hat w_l:=\pi(\hat y_l)$ that
\[
\fm^{\perp,i}_s=\sum_{l=1}^2|\lambda_i\hat w_l+P_l'|\otimes\delta_{\bar\theta_l}
\ \longrightarrow\ \sum_{l=1}^2|P_l'|\otimes\delta_{\bar\theta_l} ,
\]
with $|P|+\hat w$ being the translation of $|P|$. From comparison with
Theorem~\ref{thm:retention}(b) and the fact that $\theta_1\ne\theta_2$ we see that by
relabelling the components, we can assume that $\bar\theta_l=\theta_l$ and $P_l'=P_l$ for
$l=1,2$.
\end{proof}

The only time that the heights are used in the proof is at the times $s\le-2$ of the
rescaled flows. In Step~2, for the fact that the angles are different, the heights are used in
the contact densities at the centres $(q_i,-2)$ that use the slices at the times $-2-\sigma$ and
the vertical tightness at the time $-3$. Also they are used in the height at the time $-2$ that
determines the parts $\cQ^i_k$ (Step~3) and the cut-off $\zeta^{(k)}$ (Step~4). Then
for $s\in(-2,0)$ we follow the parts as parameter sets and in Steps~3--5 we only use the
transverse kernel and cut-off functions of $w$, and we check the contact kernel hypothesis of
Proposition~\ref{prop:local-reg} by $\chi\le1$. Thus we do not need any control on the heights of
the rescaled flows for $s\to0$ where the two planes of the blow-down meet. The transversality is
used in Step~1 by \eqref{eq:c0} and by Theorem~\ref{thm:retention}. The hypothesis \eqref{eq:two-planes}
is only used by Theorem~\ref{thm:retention}(a) and~(b). The two parts cannot be split in Step~2 for
equal angles, and the lifts of the Lawlor necks show that the conclusion fails.

We combine Theorems~\ref{thm:retention}, \ref{thm:equal-angles}
and~\ref{thm:distinct-angles}.

\begin{corollary}\label{cor:two-planes}Let us have an ancient solution $(F,\theta)$.
If for some sequence $\lambda_i\to0$,
some $s_0<0$ and for measures $\pi_\#\mu^i_{s_0}$ we have weak convergence to $|P_1|+|P_2|$ on $\C^n$,
then either: \begin{enumerate}[(a)]
\item $\Sigma$ has two components, there are some $\hat w\in\C^n$ and $\theta_1,\theta_2\in\R$
such that for any $t<0$ the components are diffeomorphic to Legendrian
planes over affine planes $\hat w+P_1$, $\hat w+P_2$ by the map $F_t$, the $k$-th plane moves
in Reeb direction with velocity $-4\theta_k\,\partial_z$ and
with Legendrian angle $\theta_k$ for any $t<0$.
\item $\Sigma$ is connected,
$\theta$ is constant, $F_{-1}$ is a Legendrian lift of some
submanifold in $\C^n$ up to a rigid motion of $\C^n$ equal to Lawlor neck and $F$
moves it in the Reeb direction (cf. Theorem~\ref{thm:equal-angles}(b)).
\end{enumerate}
\end{corollary}

\begin{proof}
Let \(\theta_1,\theta_2\) be the angles from Theorem~\ref{thm:retention}. If \(\theta_1=\theta_2\), Theorem~\ref{thm:equal-angles} is applied and gives either (a) or (b).
Otherwise, if \(\theta_1\ne\theta_2\), by applying Theorem~\ref{thm:distinct-angles}, we have that the two Legendrian planes project onto the affine planes \(\hat w_1+P_1\) and \(\hat w_2+P_2\). 
Since \(P_1\oplus P_2=\C^n\), the latter intersect at only one point, \(\hat w\), and \(\hat w_k+P_k=\hat w+P_k\).
\end{proof}

\subsection{Lagrangian ancient solutions}\label{subsec:lagrangian}
Through the lift of Section~\ref{subsec:lift}, the classification applies to exact Lagrangian ancient solutions of $\C^{n}$ which satisfy (L1)--(L4). Here $\C^{n}$ carries the coordinates $\zeta$ and the Euclidean metric $|d\zeta|^{2}$ of Section~\ref{subsec:lift}. Given any $n$-dimensional linear subspace $P$, $|P|_{\zeta}$ denotes its $n$-dimensional Euclidean Hausdorff measure, and similarly $|S|_{\zeta}$ for an embedded $n$-dimensional submanifold $S$. The map $w$ is a linear isometry from $(\C^{n},|d\zeta|^{2})$ onto $(\C^{n},g_{0})$. This implies
$w_{\#}|P|_{\zeta}=|w(P)|$.
Additionally, in view of $w^{*}\omega_{0}=-2\omega$, the subspace $P$ is Lagrangian for $\omega$ if and only if $w(P)$ is Lagrangian for $\omega_{0}$.

\begin{corollary}\label{cor:lagrangian}
Suppose now that $n\ge2$, and let $\phi\colon L \times (-\infty, 0) \rightarrow \C^n$ be a smooth family of Lagrangian immersions meeting all of the hypotheses of Proposition~\ref{prop:lift}. Let $P_1, P_2 \subset \C^n$ be Lagrangian subspaces with $P_1 \cap P_2 =\{0\}$, and suppose that for some sequence $\sigma_i \rightarrow \infty$ and some $s_0<0$ the push-forwards $m_i$ of the area measures of the immersions $\sigma_i^{-1}\phi_{\sigma_i^2 s_0}$ converge weakly to $|P_1| _\zeta+|P_2|_\zeta$. Then $\phi_t= \phi_{-1}$ for all $t < 0$, and one of the following holds.
\begin{enumerate}[(a)]
\item $L$ has two components, and there is $\hat\zeta\in\C^n$ such that $\phi _{-1}$ maps them diffeomorphically onto the affine planes $\hat\zeta +P_1$ and $\hat\zeta+P_2$. The Lagrangian angle is constant on each component.
\item $L$ is connected, and $\phi_{-1}$ embeds it properly onto an exact special Lagrangian submanifold of $\C^n$ which, up to a rigid motion of $\C^n$, is a Lawlor neck \cite[Example~2.24]{lls21}.
\end{enumerate}
\end{corollary}

\begin{proof}
Take $(F,\theta)$, with $\theta=\vartheta$, to be a lift of $\phi$ constructed by Proposition~\ref{prop:lift}, which is an ancient solution, $\pi_\zeta\circ F_t=\phi_t$, such that the induced metrics of $F_t$ and $\phi_t$ coincide. Denote $\lambda_i=\sigma_i^{-1}$; then $F^i=F^{1/\sigma_i}$. Applying the last identity in Proposition~\ref{prop:lift} results in
$\pi_\zeta\circ F^i_{s_0}=\sigma_i^{-1}\phi_{\sigma_i^2s_0}$. 
The area measure of $F^i_{s_0}$ equals that of $\sigma_i^{-1}\phi_{\sigma_i^2s_0}$, both metrics being multiplied by $\lambda_i^2$. Hence, $(\pi_\zeta)_\#\mu^i_{s_0}=m_i$, and
\[
\pi_\#\mu^i_{s_0}=w_\#m_i\ \longrightarrow\ w_\#\big(|P_1|_\zeta+|P_2|_\zeta\big)
=|w(P_1)|+|w(P_2)|
\]
weakly, because $w$ is a linear homeomorphism. Since the subspaces $w(P_1)$ and $w(P_2)$ are Lagrangian with respect to the form $\omega_0$ and their intersection is trivial, we see that~\eqref{eq:two-planes} takes place with $w(P_k)$ in place of $P_k$. By Corollary~\ref{cor:two-planes}, either $L$ has two components mapped diffeomorphically by $F_t$ into two Legendrian planes over the affine planes $\hat w+w(P_1)$ and $\hat w+w(P_2)$, with constant Legendrian angles, respectively, or $L$ is connected, $\theta$ is constant and $\pi\circ F_{-1}$ falls under the description in Theorem~\ref{thm:equal-angles}(b). In both cases, $\theta$ is constant on each component of $L$; therefore, $H=\overline\Phi\nabla\theta=0$ and
$\partial_t\phi=(\pi_\zeta)_*H=0$. It follows immediately that
$\phi_t=\phi_{-1}=\pi_\zeta\circ F_{-1}$ for all $t<0$. In the first case, since $\zeta$ is linear, it easily follows that $\phi_{-1}$ maps the components of $L$ onto the affine planes $\hat\zeta+P_1$ and $\hat\zeta+P_2$, where $\hat\zeta:=\zeta(\hat w)$; this proves assertion (a). If the second case holds, (b) follows from Theorem~\ref{thm:equal-angles}(b).
\end{proof}

Assuming that the flow is almost calibrated
\cite[Definition~2.9]{lls21}, in the uniform form \cite[(3.6)]{lls21} of a positive lower bound
for $\cos\vartheta$ as $t\to-\infty$, Lambert, Lotay and Schulze classified the
exact Lagrangian ancient solutions with such a
blow-down \cite[Theorem~1.1]{lls21}.
For different Lagrangian angles on planes, the almost calibrated condition is assumed for
$n>2$
\cite[Proposition~4.1]{lls21}.
In \cite{lls21} the almost calibrated condition appears in the proof of
\cite[Proposition~4.1]{lls21} via \cite[Theorem~3.5]{lls21} which it uses, and
via the range of Lagrangian angle in
\cite[Proposition~4.5]{lls21}, provided by the bound \cite[(4.3)]{lls21}. The Lagrangian angle
is simply assumed to be bounded in
Corollary~\ref{cor:lagrangian}.
In contrast,
in the corollary we assume spacetime properness (L3) and area bound (L4) for all centres and
times, and convergence of area measures
at a time for a sequence.
The almost calibrated condition is replaced by heights of lift. The different Legendrian angles
divide the sheets
(Theorem~\ref{thm:distinct-angles}). With equal angles the flow is up to vertical
translation static
(Proposition~\ref{prop:single}).

Two cases of the dichotomy,
also without the almost calibrated condition, follow from \cite{lls21} for the
hypotheses of
Corollary~\ref{cor:lagrangian}. If the angles of \cite[Theorem~3.1]{lls21}
at the two planes are the same, there is a unique angle at the blow-down, and using the
monotonicity argument in the proof of
\cite[Proposition~4.5]{lls21}, we deduce, without the bound
\cite[(4.3)]{lls21},
that the flow is special Lagrangian (compare \cite[Proposition~19]{LiSz24}),
hence in all dimensions we can use
\cite[Theorem~5.3]{lls21}.
If the angles are different for $n=2$, the result is
\cite[Proposition~4.1]{lls21},
up to a translation.
\section{Limits at the curvature scale}\label{sec:limits}
In this section, we show that the ancient solutions in the sense of Definition~\ref{def:ancient} appear as a limit of the
Legendrian mean curvature flow on a closed manifold at a singular time scaled by the
curvature scale. For scaling at a fixed point of a Type~I singularity we have compactness
\cite[Lemma~4.9 and
Section~4.6]{ChangWuZhang2026ContactBlowup}. Now the centres travel with points with maximal curvature. We define the limit only up to the closed upper
end $s=0$. We need to show (H2) and (H3). The area bound (H3) is obtained from the projected area ratio bound
\cite[Lemma~2.4]{PaperI}, counting all heights in the chart. We obtain Theorem~\ref{thm:limit}.

In Section~\ref{subsec:hl} we assume $n=3$ and prove that no ancient solution has the Harvey--Lawson cone, with multiplicity one, as a transverse blow-down (Theorem~\ref{thm:no-hl}); in particular this holds for the limits of Theorem~\ref{thm:limit}, irrespective of the type of the singularity (Corollary~\ref{cor:no-hl-limit}). For almost calibrated Lagrangian mean curvature flows with uniformly bounded area ratios in Calabi--Yau $3$-folds, Lambert, Lotay and Schulze showed that the blow-down of a Type~II blow-up cannot be this cone \cite[Theorem~1.2]{lls21}. Our proof first shows that the flow is static up to a vertical translation and that its projection to $\C^3$ is special Lagrangian and exact, and that this projection is embedded and belongs to the class $\mathcal W_{1+\alpha}$ of \cite[Section~4]{imagi17}; we verify the rate of convergence to the cone directly. In \cite{lls21} the special Lagrangian property comes from \cite[Proposition~4.5]{lls21}, which assumes a bound on the range of the Lagrangian angle satisfied by almost calibrated flows, and the exactness from \cite[Proposition~7.1]{lls21}, which concerns Type~II blow-ups. Here both come from the contact structure: no mass of the blow-down escapes in the Reeb direction, a single Legendrian angle makes the flow static up to a vertical translation (Proposition~\ref{prop:single}), and the projection of a Legendrian immersion is exact. The projection is embedded because the transverse entropy of the cone is less than $2$ (Proposition~\ref{prop:density}). The rate follows from \cite[Theorem~5.1]{lls21}, once the Jacobi fields of the link of the cone are shown to be integrable (Lemma~\ref{lem:hl-jacobi}). As in \cite{lls21}, the last step is Imagi's classification of the special Lagrangian varifolds asymptotic to the cone \cite[Theorem~4.1]{imagi17}, and we show that none of them is both smooth and exact.

We consider the case where $n=2$ and classify ancient solutions such that the transverse blow-down is the double plane and Legendrian angles limit to a constant (see Theorem~\ref{thm:double}) in Section~\ref{subsec:double}. Using the lift from Proposition~\ref{prop:lift}, Theorems~\ref{thm:no-hl} and~\ref{thm:double} also give classification theorems about Lagrangian ancient solutions (see Corollaries~\ref{cor:lag-hl} and~\ref{cor:lag-double}). We investigate the curvature-scale limits of the Lagrangian mean curvature flow of a zero Maslov closed, rational manifold in $\C^n$ in Section~\ref{subsec:lag-limits} and prove they satisfy assumptions in Proposition~\ref{prop:lift} (Lemma~\ref{lem:lag-limit}). Using the above corollaries and Corollary~\ref{cor:lagrangian} on those limits gives Corollary~\ref{cor:lag-limit}.

\subsection{The limit flow}\label{subsec:limit-flow}
Let $(M,\eta,\xi,\Phi,g)$ be a compact $\eta$-Einstein Sasakian manifold of dimension $2n+1$ with constant $K$, and let $\Sigma$ be a closed $n$-manifold. Let $F\colon\Sigma\times[0,T)\to M$, $T<\infty$, be a solution of \cite[(1.1)]{ChangWuZhang2026ContactBlowup} by Legendrian immersions with exact mean curvature form, defined on its maximal time interval, with the Legendrian angle $\theta$ normalized by \cite[(2.2)]{ChangWuZhang2026ContactBlowup}. Then the hypotheses (S) and (F) of \cite[Section~2.2]{PaperI} are satisfied, $|\theta|\le C_\theta:=e^{|K+2|T}\max|\theta(\cdot,0)|$ by \cite[Section~2.2]{PaperI}, and $\max_\Sigma|B|(\cdot,t)\to\infty$ as $t\to T$ by \cite[Theorem~1.1(2)]{chw-v1}.

We consider times \(t_k'\to T\) and the sequence of points \((x_k,t_k)\in\Sigma\times[0,t_k']\) where
\[
\Lambda_k:=|B|(x_k,t_k)=\max_{\Sigma\times[0,t_k']}|B| .
\]
Then \(|B|\le\Lambda_k\) over \(\Sigma\times[0,t_k]\), \(\Lambda_k\to\infty\) and \(t_k\to T\), since \(|B|\) is bounded over \(\Sigma\times[0,T']\) for all $T'<T$. Let
\(p_k:=F(x_k,t_k)\);
then, set \(\kappa_k:=\Lambda_k^2\) and define the charts \(\Upsilon_{p_k}\colon U_{p_k}\to\{|w|<r_0,\ |z|<z_0\}\) of \cite[Lemma~2.3]{PaperI}, which possess uniform constants regardless of their centres; for
\(s\in[-\Lambda_k^2t_k,0]\),
take
\[
F^k(x,s):=\delta_{\Lambda_k}\circ\Upsilon_{p_k}\circ F(x,t_k+\Lambda_k^{-2}s),\qquad
\theta^k(x,s):=\theta(x,t_k+\Lambda_k^{-2}s),
\]
over
\(x\in\Sigma^k_s:=F_{t_k+\Lambda_k^{-2}s}^{-1}(U_{p_k})\).
These mappings take values in the boxes
\(\mathcal Q_k:=\{|w|<\Lambda_kr_0,\ |z|<\Lambda_k^2z_0\}\), which exhaust \(\Hn\), and they are Legendrian with respect to the structures
\(\sigma_k:=\sigma_{\Lambda_k}\) of \cite[Lemma~2.7(b)]{PaperI}. Structures \(\sigma_k\) are convergent in \(C^\infty_{\mathrm{loc}}(\Hn)\) to the model structure, uniformly in the centre. Moreover, in view of \cite[Section~2.3]{ChangWuZhang2026ContactBlowup},
\(s\mapsto F_{t_k+\kappa_k^{-1}s}\) solves \cite[(1.1)]{ChangWuZhang2026ContactBlowup} for the \(\cD\)-homothetic structure with \(\kappa=\kappa_k\), and
this structure is $\eta$-Einstein with the constant \(K_{\kappa_k}\), \(K_{\kappa_k}+2=(K+2)\kappa_k^{-1}\). Thus,
\[
\partial_sF^k=H^k-2\theta^k\xi_k,\qquad H^k=\Phi_k\nabla^k\theta^k,\qquad
(\partial_s-\Delta^k)\theta^k=(K+2)\Lambda_k^{-2}\theta^k ,
\]
and \(|B^k|(x,s)=\Lambda_k^{-1}|B|(x,t_k+\Lambda_k^{-2}s)\le1\), where \(|B^k|(x_k,0)=1\) and \(F^k(x_k,0)=0\). Under the \(\cD\)-homothety the induced metric of a Legendrian immersion gets multiplied by \(\kappa_k\) \cite[Section~2.3]{ChangWuZhang2026ContactBlowup}; hence the area measure \(\mu^k_s\) of \(F^k_s\) is \(\Lambda_k^n\) times the one of \(F_{t_k+\Lambda_k^{-2}s}\) on \(\Sigma^k_s\). For small \(s>0\) the flows \(F^k\) exist too, but there the choice of the points gives no bound for \(|B^k|\), and below we use the times \(s\le0\) only.

\begin{theorem}\label{thm:limit} In this situation there are a subsequence, an $n$-manifold $\Sigma_\infty$ with no boundary (not necessarily connected), smooth maps $F_\infty\colon\Sigma_\infty\times(-\infty,0]\to\Hn$, $\theta_\infty\colon\Sigma_\infty\times(-\infty,0]\to\R$
(with one-sided derivatives at $s=0$), open subsets $V_k\subset\Sigma_\infty$
(with $\overline V_k$ compact, $\overline V_k\subset V_{k+1}$ and $\bigcup_kV_k=\Sigma_\infty$), and diffeomorphisms
$\varphi_k$ of $V_k$ onto open subsets of $\Sigma^k_0$, such that for every compact set
$\mathcal K\subset\Sigma_\infty\times(-\infty,0]$ the maps
$(y,s)\mapsto\big(F^k(\varphi_k(y),s),\theta^k(\varphi_k(y),s)\big)$ are defined on
$\mathcal K$ for $k$ large, and converge to $(F_\infty,\theta_\infty)$ smoothly on $\mathcal K$.
Furthermore: \begin{enumerate}[(a)] \item the restriction of $(F_\infty,\theta_\infty)$ to
$\Sigma_\infty\times(-\infty,0)$ is an ancient solution (with constants $C_\theta$, $D_0$
where $D_0$ is the constant in \cite[Lemma~2.4]{PaperI}), the equalities (H1) and the
inequality (H3) are satisfied also at $s=0$, $(y,s)\mapsto(F_\infty(y,s),s)$ is proper
on $\Sigma_\infty\times[s_1,0]$ for every $s_1<0$ (in particular $F_\infty$ is an ancient
model flow with upper end 0 in the sense of \cite[Definitions~2.3 and~4.1]{Regularity}),
\item $|B_\infty|\le1$, there exists $y_\infty\in\Sigma_\infty$ such that
$F_\infty(y_\infty,0)=0$ and $|B_\infty|(y_\infty,0)=1$, \item the metrics induced by
the immersions $F_{\infty,s}$, $s\le0$, are complete, and $\Sigma_\infty$ has at most $\lfloor2^nD_0/\omega_n\rfloor$
components, \item for every $s\le0$ the push-forwards of the area measures
of $F^k_s$ converge weakly, as Radon measures on $\Hn$, to that of $F_{\infty,s}$.
\end{enumerate}
\end{theorem}

\begin{proof}
Let us use $d$ to denote the distance arising from the metric $\overline g$ used in the
model. Since $\overline g$ is complete, it follows that every closed $d$-bounded set is
compact. Let us put $c:=\sqrt n+2C_\theta$.

\emph{Step 1: bounds.} The proof of the derivative bounds in
\cite[Lemma~4.17]{ChangWuZhang2026ContactBlowup} uses only a bound $|B|\le C_B$ on
$\Sigma\times[s_0-\tau,s_0]$ for the flow of the closed manifold $\Sigma$ in a
$\cD$-homothetic structure with $\kappa\ge1$, together with the evolution inequalities
\cite[(3.4)]{chw-v1}, whose constants are uniform in $\kappa\ge1$ by the argument in the
proof of \cite[Lemma~4.17]{ChangWuZhang2026ContactBlowup}. This proof gives
$|\nabla^mB|\le C_m$ at the time $s_0$, with $C_m$ depending only on $n$, $m$, $C_B$,
$\tau$ and $(M,\eta,g)$. We apply it with $C_B=\tau=1$ at every $s_0\in[-S,0]$, for
$S\ge1$ and $k$ so large that $-\Lambda_k^2t_k\le-S-1$. This uses only the times $s\le
s_0\le0$, and gives $|\nabla^mB|\le C_m$ on all of $\Sigma$ at each such time $s_0$, in the
$\cD$-homothetic structure. Here $\nabla$ is the connection on $\Phi(T\Sigma)$ of
\cite[Section~2.2]{ChangWuZhang2026ContactBlowup}. This structure is again Sasakian,
so its Levi-Civita connection $\nabla^M$ satisfies $\nabla^M_X\xi=-\Phi X$. Hence, under the
splitting of the normal bundle into $\Phi(T\Sigma)$ and $\R\xi$, the full normal connection
$\nabla^\perp$ differs from $\nabla\oplus d$ by a parallel bundle map of order zero, built
from $\Phi$ and the induced metric, and by induction bounds of the same form hold for
$|(\nabla^\perp)^mB|$. Through the isometries $\delta_{\Lambda_k}\circ\Upsilon_{p_k}$ they give
$|(\nabla^\perp)^mB^k|\le C_m$, with new constants $C_m$ depending on the same quantities,
at every point $(x,s)$ with $s\in[-S,0]$ and $x\in\Sigma^k_s$, in the metrics of $\sigma_k$.
By (D) of \cite[Lemma~2.4]{PaperI} at the centre $p_k$, for $R\le\Lambda_kr_0$
and $t=t_k+\Lambda_k^{-2}s$,
\begin{equation}\label{eq:D-rescaled}
\mu^k_s\big((F^k_s)^{-1}\{|w|<R\}\big)
=\Lambda_k^n\,\mu_t\big(F_t^{-1}(U_{p_k}\cap\{|w|<R/\Lambda_k\})\big)\le D_0R^n ,
\end{equation}
where all heights in $\mathcal Q_k$ are counted. Finally
$|\partial_sF^k|\le|H^k|+2|\theta^k|\le c$ in the metrics of $\sigma_k$, since $\xi_k$
has length one.

{\em Step 2: the limit for $s=0$.} We can assume, by a subsequence and relabelling, that
$R_k:=\frac13\min\{\Lambda_kr_0,\Lambda_k^2z_0\}>k$, so that the
Euclidean ball $B_{3R_k}$ in $\R^{2n+1}$ is contained in
$\mathcal Q_k$ (this holds after a subsequence and relabelling). For $\Psi_k(v):=h_k(|v|)\,v/|v|$
where $h_k$ is a smooth function such that $h_k'>0$, $h_k(r)=r$ if $r\le R_k$, $h_k(r)\to\infty$
as $r\to3R_k$, we have that $\Psi_k$ is a diffeomorphism of $B_{3R_k}$ onto
$\R^{2n+1}$. Moreover, $h_k(r)>R_k$ for $r>R_k$, so
$\Psi_k^{-1}(B_R)=B_R$ for $R\le R_k$. Because $\Sigma$ is closed, the map $F^k_0$
from $\Sigma^k_0$ to $\mathcal Q_k$ is proper. So $f_k:=\Psi_k\circ F^k_0$ is on the preimage of $B_{3R_k}$
a proper immersion into $\R^{2n+1}$ such that $f_k(x_k)=0$. Moreover $f_k^{-1}(B_R)=(F^k_0)^{-1}(B_R)$,
$f_k^{-1}(\overline B_R)=(F^k_0)^{-1}(\overline B_R)$ for $R\le R_k$, where on these sets
$f_k=F^k_0$.

Choose $R>0$. We can estimate the area of $F^k_0$ on $B_R$ with respect to the metric of $\sigma_k$ by
$D_0R^n$ for $k\ge k(R)$ using \eqref{eq:D-rescaled}. The metrics of the $\sigma_k$
and their inverses and their Christoffel symbols converge on $\overline B_R$
(together with all their derivatives) to those of $\overline g$.
The metrics of $\overline g$ and Euclidean metric are uniformly equivalent on
$\overline B_R$. So for $k\ge k(R)$ after increasing $k(R)$ the Euclidean area of $F^k_0$ on $B_R$
is bounded by $C(n,R)D_0R^n$. The Euclidean second fundamental form of $F^k_0$ is
the Euclidean normal part of the second fundamental form for $\sigma_k$ with a correction for
the difference of connections. Using Step 1, it is bounded on $B_R$ (together with all its derivatives)
as in \cite[Lemma~4.9]{ChangWuZhang2026ContactBlowup}. For finite number of $k<k(R)$ where $R<R_k$
these values are finite (since $f_k$ is proper, so $(F^k_0)^{-1}(\overline B_R)=f_k^{-1}(\overline B_R)$
is compact). So we have hypotheses of \cite[Theorem~1.3]{breuning-v1} (formulation with
estimates on $B_R$ for $R<R_k$ only which is before \cite[Corollary~7.13]{breuning-v1}) for $(f_k)$.
We get (after taking further subsequence) a proper immersion $f\colon\Sigma_\infty\to\R^{2n+1}$ for
$n$-manifold without boundary, open sets $V_k$ as in theorem, and diffeomorphisms
$\varphi_k\colon V_k\to f_k^{-1}(B_k)=(F^k_0)^{-1}(B_k)$ such that
$\|F^k_0\circ\varphi_k-f\|_{C^0(V_k)}\to0$, $F^k_0\circ\varphi_k\to f$
smoothly on compact sets of $\Sigma_\infty$. Since $\sigma_k$ converges to the model structure, $f$ is Legendrian with respect to
that structure. We have $x_k=\varphi_k(y_k)$. We have $|f(y_k)|\le
\|F^k_0\circ\varphi_k-f\|_{C^0(V_k)}\to0$. So since $f$ is proper we get that subsequence of
$(y_k)$ converges to some $y_\infty$ so that $f(y_\infty)=0$.

Step 3: Confinement. Given compact \(\mathcal C\subset\Hn\) and \(S\ge1\), set 
\(W:=\{v:d(v,\mathcal C)<2cS+1\}\) with compact closure. There exists \(k_0\) 
such that \(\overline W\subset\mathcal Q_k\) and \(\sigma_k\) has the metric no smaller
than \(\frac14\overline g\) in \(\overline W\) for all \(k\ge k_0\). Consider \(x\in\Sigma\)
and \(s_2\in[-S,0]\) satisfying \(x\in\Sigma^k_{s_2}\) and \(F^k(x,s_2)\in\mathcal C\). 
Let \(I\subset[-S,0]\) be the largest subinterval of \([-S,0]\) containing \(s_2\) such that \(F^k(x,s)\) 
is defined and belongs to \(W\) for all \(s\in I\). Because \(U_{p_k}\) and \(W\) are open
sets, the set \(I\) is relatively open in \([-S,0]\). The speed of \(s\mapsto F^k(x,s)\)
in metric \(\overline g\) does not exceed \(2c\), so that the curve stays inside the
compact set \(\{d(\cdot,\mathcal C)\le2cS\}\subset W\). Thus, the points
\(F(x,t_k+\Lambda_k^{-2}s)\) for \(s\in I\) belong to a compact subset of \(U_{p_k}\).
By continuity of \(F\), their limits at the boundary of \(I\) also belong to this subset,
so that the interval \(I\) is also closed. It means that \(I=[-S,0]\). Thus \(x\in\Sigma^k_s\)
and \(d(F^k(x,s),\mathcal C)\le2cS\) for all \(s\in[-S,0]\).

Step 4: Derivatives in fixed coordinates. Given \(j\ge1\) and \(S\ge1\), for sufficiently large \(k\)
the image of the mapping \(F^k_0\circ\varphi_k\) on \(V_{j+1}\) is contained in the compact
set \(\mathcal C\) which consists of points no farther from \(f(\overline V_{j+1})\) than 
one in the Euclidean metric. According to step 3, \(F^k(\varphi_k(y),s)\) is defined on 
\(V_{j+1}\times[-S,0]\) and lies in some compact set \(\mathcal C'\) depending neither 
on \(k\) nor on \(s\in[-S,0]\). Denote by \(g^k(s)\) the metric on \(V_{j+1}\) 
induced by the immersion \(F^k(\varphi_k(\cdot),s)\). The velocity vector \(H^k-2\theta^k
\xi_k\) is normal to this immersion. Besides, \(\xi_k\) is orthogonal to the second 
fundamental form of the Legendrian immersion, since the covariant derivative of 
the Reeb field of a Legendrian immersion takes values in the normal bundle of
this immersion. Then

\[
\partial_sg^k=G^k:=-2\langle H^k,B^k\rangle,\qquad|G^k|_{g^k(s)}\le2|H^k||B^k|\le2\sqrt n,
\]

Consequently, for any \((y,s)\in V_{j+1}\times[-S,0]\) one obtains the bounds 
\(e^{-2\sqrt nS}g^k(0)\le g^k(s)\le e^{2\sqrt nS}g^k(0)\). By Step 1, the covariant
derivatives of \(B^k\), \(H^k\), and \(G^k\) of any order are bounded in
the metrics \(g^k(s)\) uniformly in \(k\) and \(s\in[-S,0]\).

Cover $\overline V_j$ by a finite number of relatively compact coordinate charts
$O$ of $\Sigma_\infty$ whose closures are subsets of a coordinate chart contained in
$V_{j+1}$ and let $\partial$ denote coordinate derivatives in $O$. As in Step 2,
coefficients of $g^k(0)$ converge uniformly, all derivatives on $\overline O$, to the
coefficients of the metric induced by $f$ and thus the coefficients are uniformly
bounded, all derivatives, as $k$ varies, and $g^k(0)$ is bounded below by a constant
multiple of the Euclidean metric of the chart. From the equivalence, there are then
the same two-sided bounds for $g^k(s)$, $s\in[-S,0]$. The
Christoffel symbols of $g^k(s)$ are $\Gamma^k(s)$ and
\[
\partial_s(\Gamma^k)^c_{ab}=\tfrac12(g^k)^{cd}\big(\nabla_aG^k_{bd}+\nabla_bG^k_{ad}
-\nabla_dG^k_{ab}\big).
\]
The coordinate derivative of order $m$ of a tensor is its covariant derivative of order
$m$ plus products of covariant derivatives of lower order times coordinate derivatives of
$\Gamma^k$ of order at most $m-1$. So $\partial g^k=\Gamma^k*g^k$. Then, by induction on
$m$ there are bounds, uniform in $k$, on $\partial^mg^k(s)$ and $\partial^m\Gamma^k(s)$
on $\overline O\times[-S,0]$: if derivatives of order less than $m$ are bounded, then
$\partial^mg^k$ is bounded; by the formula for $\partial_s\Gamma^k$, $\partial_s\partial^m\Gamma^k$
is bounded, and $\partial^m\Gamma^k$ is bounded by integration from $s=0$.

In the coordinates of $O$ and of the coordinates $(w,z)$ of $\Hn$ we have the Gauss formula
\[
\partial_a\partial_bF^\alpha=(\Gamma^k)^c_{ab}\,\partial_cF^\alpha
-(\overline\Gamma^k)^\alpha_{\beta\gamma}(F)\,\partial_aF^\beta\partial_bF^\gamma
+(B^k_{ab})^\alpha ,
\]
for $F=F^k(\varphi_k(\cdot),s)$ where Christoffel symbols for the metric of $\sigma_k$ are
$\overline\Gamma^k$. The metric of $\sigma_k$ and its inverse are bounded on $\mathcal C'$
and so are all derivatives of their coefficients and of the $\overline\Gamma^k$ uniformly in $k$.
Then $|B^k|\le1$ and we have bounded first derivatives of $F$ as $|\partial_aF|^2=g^k_{aa}$
for the metric of $\sigma_k$ so we bound the second derivatives using the formula.
Differentiating, we can express the derivatives of the normal vectors $B^k_{ab}$ along $F$ as
normal covariant derivatives plus tangential (given by the shape operator) and thus bound all
$\partial^mF$ using induction. $H^k=\Phi_k\nabla^k\theta^k$, $\nabla^k\theta^k$ horizontal
and $\Phi_k^2=-1$ for the horizontal vectors thus $\nabla^k\theta^k=-\Phi_kH^k$ and
$|\nabla^k\theta^k|=|H^k|\le\sqrt n$, also we bound the higher derivatives of $\theta^k$.
In this way $|\theta^k|\le C_\theta$.

\emph{Step 5: Time derivatives and the limit flow.} Consider the quantity $H^k=(g^k)^{ab}B^k_{ab}$. Via the Gauss formula, the system
\[
\partial_sF^k=H^k-2\theta^k\xi_k,\qquad
\partial_s\theta^k=\Delta^k\theta^k+(K+2)\Lambda_k^{-2}\theta^k
\]
expresses the first time derivatives of $F^k(\varphi_k(\cdot),\cdot)$ and $\theta^k(\varphi_k(\cdot),\cdot)$ in terms of smooth expressions involving only their spatial derivatives of order at most two, $(g^k)^{-1}$, $\Gamma^k$, and the coefficients of $\sigma_k$ at the point $F$. By differentiating with respect to $s$, using $\partial_sg^k=G^k$ and the expression for $\partial_s \Gamma^k$ and reapplying the equation, for each integer $l\geq 1$, we obtain by induction, uniform bounds in $k$ for all higher mixed derivatives $\partial_s^l\partial^m$ of these two functions on $\overline O\times[-S,0]$. We interpret the time derivatives as one-sided when $s=0$, no bound in times $s>0$ being needed. Using the Arzelà-Ascoli theorem and taking a subsequence by a diagonal argument in $l$, $m$, the coordinates, $j$ and $S$, the maps converge smoothly to $(F_\infty,\theta_\infty)$ on compact subsets of $\Sigma_\infty\times(-\infty,0]$, with the time derivatives at $s=0$ also one-sided, satisfying $F_{\infty,0}=f$. Since $\sigma_k$ converges to the model structure and $(K+2)\Lambda_k^{-2}\rightarrow 0$, equations (H1) are satisfied on $\Sigma_\infty\times(-\infty,0]$, with $|\theta_\infty|\le C_\theta$ and $|B_\infty|\le 1$. Moreover, the smooth convergence implies at $(y_\infty,0)$ that $|B_\infty|(y_\infty,0)=1$. We thus proved (b).

\emph{Step 6: The sheets at negative times.} Given any $s<0$, let us consider a compact subset $\mathcal C\subset \Hn$. We choose $S=\max\{1,|s|\}$. Let $R\in\N$ be sufficiently large so that $\{d(\cdot, \mathcal C)\le 2cS\}\subset B_R$. Suppose that $x\in \Sigma_s^k$ and $F^k(x,s)\in \mathcal C$. Then, from Step 3 (with $s_2=s$), for sufficiently large $k$, $F^k(x,0)\in B_R$. When $k>R$, it follows that $x\in(F^k_0)^{-1}(B_k)$ and hence there is $y\in V_k$ such that $x=\varphi_k(y)$. The uniform convergence on all of $V_k$ implies $|f(y)|<R+1$ for sufficiently large $k$. Since $f$ is proper, we may assume that there is $j$, independent of both $k$ and $x$, such that $f^{-1}(\overline B_{R+1})\subset V_j$. Likewise, since the time curves of $F_\infty$ have $\overline g$-speed at most $c$, it follows that $F_\infty(y,s)\in \mathcal C$ implies $f(y)\in B_R$. Hence for any $\psi\in C_c(\Hn)$ supported in $\mathcal C$,
\begin{align*}
\int\psi\circ F^k_s\,d\mu^k_s&=\int_{V_j}\psi\big(F^k(\varphi_k(y),s)\big)\,
d\mu_{g^k(s)}(y)\\
&\longrightarrow\int_{V_j}\psi\big(F_\infty(y,s)\big)\,d\mu_{g_\infty(s)}(y)
=\int\psi\circ F_{\infty,s}\,d\mu_{\infty,s} ,
\end{align*}
with $g_\infty(s)$ the induced metric of $F_{\infty,s}$. When $s=0$, it is clear how to do this without using Step 3.

\emph{Step 7: Properness, completeness, and model flow properties.} Let $s_1<0$, let $\mathcal C\subset\Hn$ be compact, and assume $(y_i,s_i)\in\Sigma_\infty\times[s_1,0]$ such that $F_\infty(y_i,s_i)\in\mathcal C$. Then since $F_\infty$ is $\overline g$-Lipschitz with speed at most $c$, $F_\infty(y_i,0)$ belongs to the compact set $\{d(\cdot,\mathcal C)\le c|s_1|\}$. Then because $F_{\infty,0}=f$ is a proper map, there exists a converging subsequence of $(y_i,s_i)$ in $\Sigma_\infty\times[s_1,0]$. This proves the properness property claimed in part (a), and hence (H2). See the proof of \cite[Lemma~4.3]{Regularity}. Any compact subset of $\Hn\times\R$ is contained in $\mathcal C\times[s_1,s_2]$ for some compact $\mathcal C\subset\Hn$ and some $s_1<0$.
It follows that the map $(y,s)\mapsto(F_\infty(y,s),s)$ is proper between
$\Sigma_\infty\times(-\infty,0]$ and $\Hn\times\R$. In addition to (H1) for $s\le0$,
using $K=-2$ and $|\theta_\infty|\le C_\theta$, we deduce that $F_\infty$, together with $\theta_\infty$, is an ancient model flow with $0$ upper end in the sense of \cite[Definitions~2.3 and~4.1]{Regularity}.
The induced metric of the properly immersed manifold $F_{\infty,0}$ in a complete
manifold must itself be complete. The equivalence of the induced metrics on $\overline V_j\times[s_1,0]$,
for all $j$, with constant $e^{2\sqrt n|s_1|}$ provides us with the completeness in (c).

\emph{Step 8: The bounded area.} Let \(s\le0\), \(\hat w\in\C^n\), \(R>0\) and \(Z>0\). Define \(R':=|\hat w|+R+1\). For sufficiently large \(k\), let \(q_k:=\Upsilon_{p_k}^{-1}\delta_{\Lambda_k}^{-1}(\hat w,0)\). The horizontal coordinates of the charts at \(p_k\) and \(q_k\) are coordinates on a local leaf space, and both have Reeb field \(2\partial_z\) \cite[Lemma~2.3(i),(iii)]{PaperI}. Let \(r:=\max\{R',Z^{1/2}\}\). By \cite[Lemma~2.7(c)]{PaperI} with \(r\), for \(k\) large enough the transition map \(\delta_{\Lambda_k}\Upsilon_{q_k}\Upsilon_{p_k}^{-1}\delta_{\Lambda_k}^{-1}\) is defined on \(\{|w|<r,\ |z|<r^2\}\supset\{|w|<R',\ |z|<Z\}\). On that domain it can be written as a map of the form \((w,z)\mapsto(\Psi'_k(w),z+h_k(w))\). More than that, there are \(A_k\in U(n)\) such that \(|\Psi'_k(w)-A_k(w-\hat w)|\le C(r)\Lambda_k^{-2}\) and \(|h_k(w)|\le C(r)\) for \(|w|<R'\). In particular, any point satisfying \(|w-\hat w|<R\) and \(|z|<Z\) will by \((\delta_{\Lambda_k}\Upsilon_{p_k})^{-1}\) map into the subset \(U_{q_k}\cap\{|w|<\rho_k\}\) of coordinates of \(\Upsilon_{q_k}\), where \(\rho_k:=\Lambda_k^{-1}(R+C(r)\Lambda_k^{-2})\le r_0\). As in \eqref{eq:D-rescaled}, condition (D) at the centre \(q_k\) then yields
\[
\mu^k_s\big((F^k_s)^{-1}\{|w-\hat w|<R,\ |z|<Z\}\big)\le\Lambda_k^nD_0\rho_k^n .
\]

Let \(E\subset F_{\infty,s}^{-1}\{|w-\hat w|<R,\ |z|<Z\}\) be a compact set. Then \(E\subset V_j\) for some \(j\) and, by the smooth convergence, for \(k\) large enough \(F^k_s(\varphi_k(E))\) will lie in the same open set, while the areas of \(\varphi_k(E)\) converge to the area of \(E\). Hence \(\mu_{\infty,s}(F_{\infty,s}^{-1}\{|w-\hat w|<R,\ |z|<Z\})\le\lim_k\Lambda_k^nD_0\rho_k^n=D_0R^n\). Since this estimate is independent of \(Z\) taking \(Z\to\infty\) establishes (H3) at time \(s\).

\emph{Step 9: Components.} Using Lemma~\ref{lem:tails}(b) and \(\rho^\chi\le\rho\) the contact entropy of the ancient solution in (a) does not exceed \(2^nD_0/\omega_n\). Applying to it Proposition~\ref{prop:density} bounds the number of connected components of \(\Sigma_\infty\) by the integer part of this number.
\end{proof}

\begin{remark}\label{rem:typeII}
No assumptions have been made regarding the nature of the singularity, and there is no flow under consideration given $s>0$ in the theorem. If $\Lambda_k^2(T-t_k)\rightarrow\infty$, the rescaled solutions exist over intervals which exhaust $\mathbb{R}$. However, the choice of the points gives no bound for $|B^k|$ if $s>0$, so the compactness argument does not yield an eternal solution.
\end{remark}

\subsection{The Harvey--Lawson cone}\label{subsec:hl}
We note that a transverse blow-down, which is a cone of multiplicity one having a regular 
part connected, has all of its mass contained in one contact layer. The proof follows 
Theorem~\ref{thm:retention}. Let $\cC\subset\C^n$ be a closed, dilation-invariant 
subset of $\C^n$ (under the dilations $w\mapsto tw$, $t>0$). Let $\cC\setminus\{0\}$ be 
a non-empty embedded $C^2$ submanifold of $\C^n\setminus\{0\}$ (dimension $n$).

As for subspaces, let $|\cC|:=\cH^n_{g_0}\llcorner\cC$ and let
\[
\Theta(\cC):=\int\rho_s\,d|\cC| .
\]
The value is independent of $s<0$ (because $\cC$ is a cone). It equals the area of the 
link of $\cC$ in the unit sphere of $(\C^n,g_0)$ (divided by the area of the unit 
sphere of dimension $n-1$).

\begin{lemma}\label{lem:one-cone} For $n\ge2$, let $(F,\theta)$ be an ancient solution of constants $C_\theta,D_0$
and let $\cC$ be a cone as above with $\cC\setminus\{0\}$ connected, such that
for some $\lambda_i\to0$, $s_0<0$.
\begin{equation}\label{eq:one-cone}
\pi_\#\mu^i_{s_0}\to|\cC|\qquad\text{weakly as Radon measures on }\C^n .
\end{equation} Then we have $\Theta_{-\infty}=\Theta^\perp_{-\infty}=\Theta(\cC)$.
There exists a $\bar\theta\in[-C_\theta,C_\theta]$ such that $\nu=\nu^\perp=\Theta(\cC)\,\delta_{\bar\theta}$. Hence $\theta\equiv\bar\theta$, $H\equiv0$ and $F_t=\tau_{-4\bar\theta(t+1)}\circ F_{-1}$ for all $t<0$.
\end{lemma}

\begin{proof}
Moving to the subsequence of Theorem~\ref{thm:structure} on which \eqref{eq:one-cone}
remains valid, using the notation of that theorem. (As in the first step
of the proof of Theorem~\ref{thm:retention} with $|\cC|$ instead of $|P_1|+|P_2|$.)
\[
\sum_{j=1}^N\|C_j\|=\pi_\#\mu_{s_0}\le|\cC| .
\]
Let $j$ be fixed. Note that $\|C_j\|$ is zero outside $\cC$ and at $\{0\}$. In the set
$U:=\C^n\setminus\{0\}$ the restriction of $C_j$ is a stationary integral varifold with
support contained in $\cC\setminus\{0\}$, which is a closed in $U$ connected $n$-dimensional
$C^2$-submanifold. By constancy theorem \cite[41.1]{si83} it is equal to a constant
multiple $a_j$ of the multiplicity one varifold on $\cC\setminus\{0\}$. Since $a_j$ is an
integer (because $C_j$ is integral) and $C_j\ne0$ we have $a_j\ge1$. So $\|C_j\|=a_j|\cC|$
and the inequality above is valid, using $|\cC|\ne0$, $\sum_ja_j\le1$. So $N=1$ and
$\|C_1\|=|\cC|$. By Theorem~\ref{thm:structure}(iii) we have $\nu=\Theta(\cC)\,\delta_{\bar\theta_1}$
and $\Theta_{-\infty}=\Theta(\cC)$. As in the step about transverse entropy of the proof of
Theorem~\ref{thm:retention}, Lemma~\ref{lem:tails}(c) tail bound, Proposition~\ref{prop:entropy}(b)
and \eqref{eq:one-cone} imply
\[
\Theta^\perp_{-\infty}=\lim_{i\to\infty}\int\rho_{s_0}\,d\big(\pi_\#\mu^i_{s_0}\big)
=\int\rho_{s_0}\,d|\cC|=\Theta(\cC) .
\]
So $\Theta_{-\infty}=\Theta^\perp_{-\infty}$. Proposition~\ref{prop:vt} implies $\nu^\perp=\nu$.
Let $\bar\theta:=\bar\theta_1$. We can claim the last statement by
Proposition~\ref{prop:single}.
\end{proof}

Let \(n=3\). As in Section~\ref{subsec:lagrangian}, the space \(\C^3\) with coordinates \(\zeta\)
carries the Euclidean metric $|d\zeta|^2$, with the inner product $\langle\cdot,\cdot\rangle$. For the closed cone $\cC \subset \C^3$ as above, write $|\cC|_\zeta$ for the $3$-dimensional Hausdorff measure in Euclidean metrics on the cone $\cC$ so that  \(w_\#|\cC|_\zeta=|w(\cC)|\). Then  \emph{the Harvey--Lawson cone}  is
\[
C_{\mathrm{HL}}:=\big\{\zeta\in\C^3:\ |\zeta_1|=|\zeta_2|=|\zeta_3|,\
\zeta_1\zeta_2\zeta_3\in[0,\infty)\big\}
\]
cf. \cite[Chapter~III.3.A]{hl82} and references \cite[(2.28)]{lls21}, \cite[(1.1)]{imagi17}.
 It is the closed cone over the torus
\[
\Sigma_{\mathrm{HL}}:=C_{\mathrm{HL}}\cap S^5=\big\{\sigma(a,b):=3^{-1/2}\big(e^{ia},e^{ib},
e^{-i(a+b)}\big):\ a,b\in\R/2\pi\Z\big\} ,
\]
and $ C_{\mathrm{HL}}\backslash  \{0\}$ is the connected embedded submanifold parametrized by $(r,a,b)\mapsto r\sigma(a,b)$. It is special Lagrangian  \cite[Chapter~III.3.A, Theorem~3.1 and the remark after it]{hl82}. Under this parametrization,
$\Omega(\partial_r,\partial_a,\partial_b)=-3^{-1/2}r^2$,
therefore $\Omega$ restricts to $\pm$ the volume form on the tangent planes.
The metric on the surface \( \Sigma_{\rm HL} \) is \(\frac23(da^2+da\,db+db^2)\),
which is  flat, the area on \( \Sigma_{\rm HL} \)
is   \( 4\pi^2 /  \sqrt3  \), and
\begin{equation}\label{eq:hl-spectrum}
\Delta_{\Sigma_{\mathrm{HL}}}e^{i(ka+lb)}=-2(k^2-kl+l^2)\,e^{i(ka+lb)},\qquad k,l\in\Z .
\end{equation}
Furthermore,
because \( w\) is the linear isometry from \((\C^3,|d\zeta|^2)\) onto \((\C^3,g_0)\),
\begin{equation}\label{eq:hl-density}
\Theta\big(w(A(C_{\mathrm{HL}}))\big)=\frac{4\pi^2/\sqrt3}{4\pi}=\frac\pi{\sqrt3}<2
\qquad\text{for every }A\in U(3) .
\end{equation}

The next lemma allows us to use the asymptotics of \cite[Theorem~5.1]{lls21} for minimal submanifolds whose blow-down is $C_{\mathrm{HL}}$. A minimal cone is called Jacobi integrable in \cite[Section~5.1]{lls21} if the Jacobi fields of its link, as a minimal submanifold of the unit sphere, are integrable.

\begin{lemma}\label{lem:hl-jacobi}
All Jacobi fields on the surface $\Sigma_{\mathrm{HL}}$, being considered as a minimal submanifold of $S^5$, are the normal parts of restrictions to $\Sigma_{\mathrm{HL}}$ of Killing fields of the type $\zeta\mapsto\Xi\zeta$ where $\Xi\in\mathfrak{so}(6)$. This means that these Jacobi fields are integrable along the flow of $\exp(t\Xi)\Sigma_{\mathrm{HL}}$ consisting of minimal submanifolds in $S^5$, so that the cone $C_{\mathrm{HL}}$ is Jacobi integrable.
\end{lemma}

\begin{proof}
In what follows, we let $\Sigma:=\Sigma_{\mathrm{HL}}$ and $C'=C_{\mathrm{HL}}\setminus\{0\}$, choose an orientation of $C'$ and, for $\mu\ge0$, let $E_\mu$ denote the linear space of all functions $f:\Sigma\to\R$ with $\Delta_\Sigma f=-\mu f$. See~\eqref{eq:hl-spectrum}. The space $E_0$ coincides with the space of the constant functions whereas $E_2$ and $E_6$ are six-dimensional and are spanned by $\Re e^{i(ka+lb)}$ and $\Im e^{i(ka+lb)}$ for $(k,l)\in\{(1,0),(0,1),(1,1)\}$ and $(k,l)\in\{(1,-1),(2,1),(1,2)\}$, respectively. By definition, $\omega=\langle J\cdot, \cdot\rangle$.

\emph{Jacobi fields and $1$-forms}. Take a minimal Lagrangian submanifold $N$ of $\C^3$ with the second fundamental form denoted by $B$. In the case of a normal vector field $V$ of $N$, put $\gamma_V :=\left.\langle JV, \cdot \right\rangle|_{TN}$. Since the endomorphism $J$ on $N$ is parallel and identifies its normal bundle isometrically with its tangent bundle, we have $\nabla (JV) =J\nabla^\perp V$. The cubic form $\langle B(X,Y),JZ\rangle$ turns out to be symmetric and according to the Gauss equation, $\mathrm{Ric}(X,Y) =-\displaystyle\sum_i \langle B(X,e_i),B(Y,e_i)\rangle$ for an orthonormal frame $(e_i)$ of $N$. Thus,
$\displaystyle\sum_{i,j} \left\langle B (e_i, e_j), V \right\rangle \left\langle JB (e_i, e_j), X\right\rangle=-\mathrm{Ric} (JV,X) $
for all tangent to $N$ vectors $X$. The Weitzenb\"ock formula for $1$-forms gives
\[
\Big\langle J\Big(\Delta^\perp V+\sum_{i,j}\langle B(e_i,e_j),V\rangle B(e_i,e_j)\Big),
\cdot\Big\rangle\Big|_{TN}=-(dd^*+d^*d)\gamma_V .
\]
One concludes that a normal vector field $V$ of $N$ is a Jacobi field of $N$ if and only if $(dd^* + d^* d)\gamma_V = 0$.

\emph{The cone}. The normal spaces for $C'$ are constant in its ray directions, while on $\Sigma$ these ones can be identified with those ones for the normal spaces to $\Sigma$ in $S^5$. Second fundamental form for $C'$ equals to 0 in the ray directions and in the case of tangent vectors to $r\Sigma$ it equals $r^{-1}$ times the second fundamental form of $\Sigma$ in $S^5$. For normal to $C'$ vector fields,
$\Delta^{\bot} = (\partial_r)^2 + 2r^{-1}\partial_r +r^{-2} \Delta^{\bot}_{\Sigma}.$
Thus for every normal vector field $\mathsf w$ of $\Sigma$ in $S^5$, if $V(r\sigma) := r\,\mathsf w (\sigma)$, the Jacobi operator of $C'$ applied to $V$ is $r^{-1}$ times the Jacobi operator of $\Sigma$ in $S^5$ applied to $\mathsf w$; the latter operator contains the additional term $2\mathsf w$. In this situation we let $\fr:=r\partial_r$ be the Euler field and
$\mathfrak h$ be the space of $1$-forms $\gamma$ on $C'$
satisfying
\[
(dd^*+d^*d)\gamma=0,\qquad\cL_{\fr}\gamma=2\gamma .
\]
Due to our considerations, the map $\mathsf w\mapsto\gamma_V$ is a linear isomorphism from the space of Jacobi fields of $\Sigma$ onto $\mathfrak h$.

\emph{An upper bound.} Let $\gamma\in\mathfrak h$. The function $d^*\gamma$ is homogeneous
of degree $0$ and harmonic because $d^*d(d^*\gamma)=-d^*d^*d\gamma=0$. Thus it is the pull-back of a harmonic function of $\Sigma$. Therefore,
$d^*\gamma=c$ is constant. So $d^*d\gamma=-dd^*\gamma=0$. Thus,
$\varkappa=*d\gamma$ is a closed and co-closed $1$-form. And
$\cL_{\fr}\varkappa=\varkappa$ because the dilation by $t$ acts on the metric of $C'$ by multiplying by $t^2$. Thus, the function $u:=\iota_{\fr}\varkappa$ is such that
$du=\cL_{\fr}\varkappa-\iota_{\fr}d\varkappa=\varkappa$. It is also homogeneous of degree $1$
and $\Delta u=-d^*\varkappa=0$. Since for $m\in\R$ and functions $f$ on $\Sigma$
\[
\Delta\big(r^mf\big)=r^{m-2}\big(\Delta_\Sigma f+m(m+1)f\big),
\]
we have $u=rf_1$ for $f_1\in E_2$. Let us define the linear map $\mathcal
T\colon\mathfrak h\to E_2$ by $\mathcal T\gamma=f_1$. If $\mathcal T\gamma=0$ then
$d\gamma=0$ and
$p:=\frac12\iota_{\fr}\gamma$ is such that $dp=\gamma$. It is homogeneous of degree $2$ and
$\Delta p=-d^*\gamma=-c$. We then have $p=r^2f_2$ and
$\Delta_\Sigma f_2+6f_2=-c$ so $f_2\in E_6\oplus E_0$. Thus,
$\dim\ker \mathcal T\le7$
and
$\dim\mathfrak h\le13$.

\emph{Killing fields.} Let $\Xi\in\mathfrak{so}(6)$. The normal part $w_\Xi$ of
$\zeta\mapsto\Xi\zeta$ along $\Sigma$ is a Jacobi field of $\Sigma$. It is the normal
part of the initial velocity of $\exp(t\Xi)\Sigma$. Its homogeneous extension is the normal
part of $\Xi\zeta$ along $C'$. Since the map $J$ sends the tangent vectors of $C'$ to normal vectors, the corresponding form is
\[
\gamma_\Xi=\langle J\Xi\zeta,\cdot\rangle|_{TC'}=(\iota_{\Xi\zeta}\,\omega)|_{C'} .
\]
We will show that the forms $\gamma_\Xi$ form a space of dimension at least $13$. Then the upper bound tells us that all $\gamma\in \mathfrak h$ are of the form $\gamma_\Xi$. And all Jacobi fields of $\Sigma$ are of the form $w_\Xi$.

First take $\Xi\in\mathfrak u(3)$, i.e. $\Xi J=J\Xi$. Then $J\Xi$ is symmetric, and $p_\Xi:=\frac12\langle J\Xi\zeta,\zeta\rangle$ is a function such that $dp_\Xi=\langle J\Xi\zeta,\cdot\rangle$ and $\gamma_\Xi=d(p_\Xi|_{C'})$ is in $\ker
\mathcal T$.
For $\Xi=J$ we have $p_\Xi=-\frac12r^2$. And for $\Xi\zeta=(-\bar c\zeta_2,c\zeta_1,0)$, where $c\in\C$, we have $p_\Xi=-\mathrm{Im}(c\,\zeta_1\bar\zeta_2)$, which on $C'$ is
$-\frac13r^2\,\mathrm{Im}(c\,e^{i(a-b)})$. Similarly, we find the functions $-\frac13r^2\,\mathrm{Im}(c\,e^{i(2a+b)})$ from the coordinates pair $(1,3)$ and $-\frac13r^2\,\mathrm{Im}(c\,e^{i(a+2b)})$ from the coordinates pair $(2,3)$. So the functions $r^{-2}p_\Xi|_{C'}$, where $\Xi\in\mathfrak u(3)$, span $E_6\oplus E_0$.

And the forms $\gamma_\Xi$, where $\Xi\in\mathfrak u(3)$, form a $7$-dimensional subspace in $\ker \mathcal T$.

Let us now suppose that $\Xi\in\mathfrak p:=\{\Xi\in\mathfrak{so}(6):\ \Xi J=-J\Xi\}$ (space of dimension $6$). We have
\[
d\gamma_\Xi=(\cL_{\Xi\zeta}\,\omega)|_{C'}=2\eta_\Xi|_{C'},\qquad
\eta_\Xi:=\langle J\Xi\,\cdot,\cdot\rangle .
\]
$\eta_\Xi$ is a skew form with $\eta_\Xi(J\cdot,J\cdot)=-\eta_\Xi$. So, it is the real part of a constant $(2,0)$ form (i.e. $\eta_\Xi=\mathrm{Re}(\iota_b\Omega)$ with a unique $b=b(\Xi)\in\C^3$ and $b(\Xi)=0$ only if $\Xi=0$). If $P$ is a tangent plane to $C'$ then $\C^3=P\oplus JP$ and $\Omega|_P=\pm\mathrm{vol}_P$. This implies that $\mathrm{Re}\,\Omega(b,X,Y)=\pm\mathrm{vol}_P(b^T,X,Y)$, for $X,Y\in P$, where $b^T$ is the orthogonal projection of $b$ on $P$. We therefore deduce that $d\gamma_\Xi=\pm2\,\iota_{b^T}\mathrm{vol}_{C'}$, with $b^T$ the tangential part along $C'$ of the constant vector field $b$. If $\mathcal T\gamma_\Xi=0$ then $d\gamma_\Xi=0$ and so $b^T=0$ on $C'$. Therefore, $\langle b,\zeta\rangle=0$, for all $\zeta\in C'$, because $\zeta$ is tangent to $C'$ in $\zeta$. Since the real and imaginary parts of coordinates $\zeta_1,\zeta_2,\zeta_3$ are linearly independent functions on $\Sigma$, this implies $b=0$ and $\Xi=0$. This means that $\mathcal T$ is injective on the $6$-dimensional space of forms $\gamma_\Xi$ with $\Xi\in\mathfrak p$. Thus, (this together with the previous paragraph) the forms $\gamma_\Xi$ with $\Xi\in\mathfrak{so}(6)$ span a space of dimension $\ge7+6=13$.
\end{proof}

\begin{theorem}\label{thm:no-hl}
If $n=3$, then there are no ancient solution $(F,\theta)$, unitary map $A\in U(3)$,
sequence $\lambda_i\to0$, and time $s_0<0$ for which
\begin{equation}\label{eq:hl-blowdown}
(\pi_\zeta)_\#\mu^i_{s_0}\to|A(C_{\mathrm{HL}})|_\zeta\qquad\text{weakly as Radon measures
on }\C^3 .
\end{equation}
\end{theorem}

\begin{proof}
Assume that \eqref{eq:hl-blowdown} holds for some ancient solution $(F,\theta)$
with constants $C_\theta$ and $D_0$.

\textbf{Step 1.} Flow is static, up to a vertical translation. Projection is an embedding.
As $\pi=w\circ\pi_\zeta$, then \eqref{eq:hl-blowdown} is \eqref{eq:one-cone} for cone
$\cC:=w(A(C_{\mathrm{HL}}))$, that satisfies conditions from Lemma~\ref{lem:one-cone}.
We get from this Lemma and \eqref{eq:hl-density}, that $\Theta_{-\infty}=\Theta^\perp_{-\infty}=\pi/\sqrt3<2$. Also,
there exists $\bar\theta$ such that $\theta\equiv\bar\theta$, $H\equiv0$ and $F_t=\tau_{-4\bar\theta(t+1)}\circ F_{-1}$ for all $t<0$.
By Proposition~\ref{prop:density} we have that $\Sigma$ is connected, all Reeb orbits have at
most 1 preimage through $F_{-1}$. Thus $\phi:=\pi\circ F_{-1}$ is injective. From Lemma~\ref{lem:proj-proper} (applied for $G=F_{-1}$) we have that $\phi$ is proper minimal Lagrangian immersion. Therefore, we have that $\pi_\zeta\circ F_{-1}=\zeta\circ\phi$ is a proper embedding onto a closed, connected, minimal Lagrangian submanifold
$L$ in $\C^3$.

\textbf{Step 2.} About the submanifold $L$.
Similarly to the proof of Theorem~\ref{thm:equal-angles}, we have that there exists $\psi\in\R$ such that $e^{-i\psi}\Omega$ restricts to $\pm$ volume form on tangent planes to $L$.
$L$ is exact. In fact, $(\zeta\circ\phi)^*\lambda=\frac12d(z\circ F_{-1})$.
From (H3), we have that for all $\zeta_0\in\C^3$, for all $r>0$,
$\cH^3(L\cap B_r(\zeta_0))\le8D_0r^3$. The balls are Euclidean. By
$\pi_\zeta\circ F^i_{s_0}=\lambda_i\,(\pi_\zeta\circ F_{-1})$ we have, from \eqref{eq:hl-blowdown} that weights for multiplicity one varifolds of submanifolds $\lambda_iL$ converge to $|A(C_{\mathrm{HL}})|_\zeta$. They are stationary and integral varifolds.
By Allard's compactness theorem \cite[42.7,42.8]{si83}, and since integral varifolds are
characterized by weight, we have convergence of varifolds to multiplicity one varifold of $A(C_{\mathrm{HL}})$.

\emph{Step 3: the phase.}
Let us set $q(P):=\Omega(e_1,e_2,e_3)^2$, for $P$ a $3$-dimensional real subspace of $\C^3$
with orthonormal basis $(e_1,e_2,e_3)$;
the latter definition does not depend on the particular basis chosen, and $q$ is continuous
on the Grassmannian. The tangent planes of $\lambda_iL$ yield $q=e^{2i\psi}$ and those of
$A(C_{\mathrm{HL}})\setminus\{0\}$ yield $q=(\det A)^2$, as $A^*\Omega=(\det A)\,\Omega$ and,
furthermore, $\Omega=\pm\mathrm{vol}$ on the tangent planes of $C_{\mathrm{HL}}$. The testing
of the varifold convergence on $(\zeta,P)\mapsto\varphi(\zeta)\,q(P)$ with
$\varphi\in C_c(\C^3)$ implies $e^{2i\psi}=(\det A)^2$, which means that $\Omega$ restricts
to $\pm$ the volume form on the tangent planes of $L':=A^{-1}(L)$. The submanifold $L'$ is
closed, connected, minimal and exact due to the fact that $A$ preserves $|d\zeta|^2$ and
$\lambda$; moreover, it satisfies the same area bound as $L$, and the multiplicity-one
varifolds of $\lambda_iL'$ converge to that of $C_{\mathrm{HL}}$.

\emph{Step 4: asymptotics.}
Consequently, $L'$ is a minimal submanifold of $\R^6$ which admits bounded area ratios, and
one of its blow-downs, along $\sigma_i:=\lambda_i^{-1}$, is the cone $C_{\mathrm{HL}}$ with
multiplicity one. Due to Lemma~\ref{lem:hl-jacobi}, this cone, which is smooth away from $0$,
is Jacobi integrable. According to \cite[Theorem~5.1]{lls21} and to its proof, there are
$R>0$, $\alpha\in(0,1)$ and a smooth normal vector field $v$ on
$C_{\mathrm{HL}}\setminus\overline B_R$ such that
\[
f(\zeta):=\big(1+|v(\zeta)|^2/|\zeta|^2\big)^{-1/2}\big(\zeta+v(\zeta)\big)
\]
maps $C_{\mathrm{HL}}\setminus\overline B_R$ onto $L'\setminus\overline B_R$
\cite[(5.5)]{lls21}, and such that the following holds for the section
$u(\sigma,t):=e^{-t}v(e^t\sigma)$, $(\sigma,t)\in\Sigma_{\mathrm{HL}}\times(t_0,\infty)$,
$t_0:=\log R$, of the normal bundle of $C_{\mathrm{HL}}\setminus\{0\}$, which is constant
along the rays \cite[(5.6)]{lls21}: $\|u\|_{C^3}\le\eps_0$ for a given small $\eps_0>0$,
$u$ satisfies the equation \cite[(5.10)]{lls21}, and $\|u(\cdot,t)\|_{C^0}\le
C_1e^{-(1-\alpha)t}$. Since $u$ is small in $C^1$, $f$ is a diffeomorphism onto
$L'\setminus\overline B_R$, and $|f(\zeta)|=|\zeta|$.

We show that all derivatives of $u$ decrease at equal rates. We write $\partial$ for the
derivatives in $(\sigma,t)$, in finitely many coordinate charts of $\Sigma_{\mathrm{HL}}$
with orthonormal frames of the normal bundle. Let us write the equation
\cite[(5.10)]{lls21} in the form $\mathcal F(\sigma,u,\partial u,\partial^2u)=0$, where
$\mathcal F$ is smooth, does not depend on $t$ and is affine in $\partial^2u$; it also
vanishes for $u=0$, since the cone is minimal. The second-order terms of the linearization
at $u=0$ coincide with those of $\partial_t^2+\Delta^\perp$, where $\Delta^\perp$ stands for
the Laplacian of the normal bundle of $\Sigma_{\mathrm{HL}}$ in $S^5$: it acts diagonally on
the components of $u$. Since $u$ and $0$ are solutions,
\[
0=\int_0^1\frac d{d\tau}\,\mathcal F(\sigma,\tau u,\tau\partial u,\tau\partial^2u)\,
d\tau=:L_uu ,
\]
where $L_u$ is a linear system whose coefficients are smooth functions of
$(\sigma,u,\partial u,\partial^2u)$. Its second-order coefficients depend on
$(\sigma,u,\partial u)$ only and are slightly different from those of
$\partial_t^2+\Delta^\perp$; their discrepancy is bounded by $C\eps_0$. Thus, if $\eps_0$ is
sufficiently small, then $L_u$ is uniformly elliptic, and its off-diagonal second-order
terms have coefficients of size at most $C\eps_0$. For $T\ge t_0+3$ let
$Q_T:=\Sigma_{\mathrm{HL}}\times[T-1,T+1]$ and $Q'_T:=\Sigma_{\mathrm{HL}}\times[T-2,T+2]$.
The interior Schauder estimates for the quasilinear system \cite[(5.10)]{lls21}, used in the
proof of \cite[Theorem~5.1]{lls21} and applied on such slabs to $u$ and to its derivatives,
bound $\|u\|_{C^m(Q'_T)}$ for every $m$ independently of $T$, since the system does not
depend on $t$. This implies that the coefficients of $L_u$ are bounded in every
$C^m(Q'_T)$, uniformly in $T$. The interior Schauder estimates for $L_uu=0$, applied to each
component of $u$ with the off-diagonal second-order terms moved to the right-hand side and
absorbed for $\eps_0$ small, first in $C^{2,\beta}$ and then, by induction, for the
derivatives of $u$, which satisfy systems with the same principal part, give, for every $k$,
\[
\|u\|_{C^k(Q_T)}\le C_k\|u\|_{C^0(Q'_T)}\le C_kC_1e^{2(1-\alpha)}e^{-(1-\alpha)T},
\]
where $\eps_0$ is fixed once and the constant $C_k$ depends on $k$, but not on $T$.

On the cone, $v(r\sigma)=r\,u(\sigma,\log r)$. Define $T:=\log r$ for $r\ge e^{t_0+3}$.
We have $v_r(\zeta):=r^{-1}v(r\zeta)$, which is the field on
$C_{\mathrm{HL}}\cap\{e^{-1}\le|\zeta|\le e\}$,
and $v_r(\rho\sigma)=\rho\,u(\sigma,T+\log\rho)$ for $\sigma\in\Sigma_{\mathrm{HL}}$, $\rho\in[e^{-1},e]$.
Thus the $C^k$ norm of $v_r$ is bounded by $r$-independent multiples of $\|u\|_{C^k(Q_T)}$.
We have $(\nabla_C^kv)(r\zeta)=r^{1-k}(\nabla_C^kv_r)(\zeta)$ where $\nabla_C$ is the Levi-Civita
connection of the cone and the connection of the normal bundle of the cone. Thus for all $k$,
$|\nabla_C^kv|\le C_k'r^{\alpha-k}$. Also the derivatives of Euclidean components of $v$ along the
cone are, by the Weingarten formula, different from $\nabla_C^kv$ by sums of products of the lower
order derivatives of $v$ with the second fundamental form $B_C$ of the cone and its derivatives.
We have $|\nabla^jB_C|\le C_jr^{-1-j}$ by homogeneity. So derivatives of order $k$ of the Euclidean
components of $v$ are bounded by $C_k'r^{\alpha-k}$ as well. $k$-th derivatives of $|v|^2/|\zeta|^2=|u(\sigma,\log r)|^2$
are of the order $r^{-k}r^{2(\alpha-1)}$, so that the part $(1+|v|^2/|\zeta|^2)^{-1/2}-1$ in $f-i_C$ (where
$i_C$ is the inclusion $C_{\mathrm{HL}}$) gives us terms with $k$-th derivatives of the order
$r^{2\alpha-1-k}\le r^{\alpha-k}$. Thus derivatives along the cone $\nabla_C^k$ of the Euclidean
components of $f-i_C$ are \begin{equation}\label{eq:hl-rate}
\big|\nabla_C^k(f-i_C)\big|\le C_k''\,r^{\alpha-k}\qquad\text{for every }k\ge0 ,
\end{equation}
which means that $f-i_C=O(r^\alpha)$ as defined in \cite[Section~4]{imagi17} (with the
corresponding decay bounds for all derivatives). Also the multiplicity-one varifolds of $\sigma^{-1}L'$ are converging to
that of $C_{\mathrm{HL}}$ as $\sigma\to\infty$ for all $\sigma$, not just the sequence of Step~1. Outside
every ball around $0$, this is seen from \eqref{eq:hl-rate}. But inside the ball $B_\delta(0)$, the
masses of all these varifolds are bounded by $8D_0\delta^3$ uniformly in
$\sigma$, because $L'$ has the area bound of $L$, and the mass of the
cone there is $O(\delta^3)$ as well.

\emph{Step 5: Classification.} We orient $L'$ so that $\mathrm{Re}\,\Omega$ is positive on it. According to Steps~3 and~4, a multiplicity-one varifold arising from $L'$ is a special Lagrangian integral varifold with no boundary in $(\R^6,\omega,J,\Omega)$, in the context of \cite[Section~2]{imagi17}. It has multiplicity one along its tangent asymptotics and is thus asymptotic at infinity to $C_{\mathrm{HL}}$ with multiplicity one. More precisely, \eqref{eq:hl-rate} means it lies in the class $\mathcal W_{1+\alpha}$ defined in \cite[Section~4]{imagi17}. Due to \cite[Theorem~4.1]{imagi17}, there are $\varrho>0$, $b\in\C^3$, and $L_0\in\{C_{\mathrm{HL}},L_1,L_2,L_3\}$ such that $L'$ and $\varrho L_0+b$ have the same area measure. Therefore, since $L'$ and $\varrho L_0+b$ are closed, we conclude that $L'=\varrho L_0+b$, where
\[
L_1:=\big\{\zeta\in\C^3:\ |\zeta_1|^2-1=|\zeta_2|^2=|\zeta_3|^2,\
\zeta_1\zeta_2\zeta_3\in[0,\infty)\big\}
\]
and $L_2$, $L_3$ are just other permutations of coordinates in $L_1$ \cite[(1.2)--(1.4)]{imagi17}. First suppose that $L_0=C_{\mathrm{HL}}$. Then, by \eqref{eq:hl-density}, $L'$ has at $b$ density $\pi/\sqrt3$, whereas at any point the density of an embedded submanifold is always $1$. Secondly, if $L_0=L_j$, then $L'$ contains the loop $t\mapsto b+\varrho e^{it}e_j$, $t\in[0,2\pi]$, with $e_j$ the $j$-th basis vector. Given that $\lambda=\mathrm{Im}\sum_k\bar\zeta_k\,d\zeta_k$, integration of $\lambda$ over that loop gives us
\[
\int_0^{2\pi}\mathrm{Im}\big((\bar b_j+\varrho e^{-it})\,i\varrho e^{it}\big)\,dt
=2\pi\varrho^2\ne0 ,
\]
which contradicts the exactness of $L'$.
\end{proof}

\begin{corollary}\label{cor:no-hl-limit}
Suppose $n=3$, and let $(F_\infty,\theta_\infty)$ be a limit as in Theorem~\ref{thm:limit}.
The ancient solution obtained by restricting $(F_\infty,\theta_\infty)$ to
$\Sigma_\infty\times(-\infty,0)$ has no transverse blow-down which is a
Harvey--Lawson cone with multiplicity one: \eqref{eq:hl-blowdown} does not hold for any
$A\in U(3)$, any sequence $\lambda_i\to0$, and any $s_0<0$.
\end{corollary}

\begin{proof}
By Theorem~\ref{thm:limit}(a) the restriction is an ancient solution, and Theorem~\ref{thm:no-hl} applies.
\end{proof}

The result (Theorem~\ref{thm:no-hl}) refers to any ancient solutions (in the sense of
Definition~\ref{def:ancient}). The corollary (Corollary~\ref{cor:no-hl-limit}) has no condition on
the nature of the singularity. It is about convergence of the transverse measures for a
single time along a single sequence. There is no condition on the Legendrian angle of the
cone or the heights of the blow-down.

The lift of the Proposition~\ref{prop:lift} shows that the result of
Theorem~\ref{thm:no-hl} is a statement about Lagrangian ancient solutions, similarly to
Corollary~\ref{cor:lagrangian}.

\begin{corollary}\label{cor:lag-hl}
Assume that \(n=3\). Take \(\phi\colon L\times(-\infty,0)\to\mathbb{C}^3\) to be a smooth one-parameter family of Lagrangian immersions that satisfies the assumptions in Proposition~\ref{prop:lift}. Then there are no \(A\in U(3)\), sequence \(\sigma_i\to\infty\) and \(s_0<0\) such that the push-forwards of the area measures of the immersions \(\sigma_i^{-1}\phi_{\sigma_i^2s_0}\) converge weakly to \(|A(C_{\mathrm{HL}})|_\zeta\).
\end{corollary}

\begin{proof}
Let $(F,\theta)$ be a lift of $\phi$ from Proposition~\ref{prop:lift} and let $\lambda_i=\sigma_i^{-1}$. As in the proof of Corollary~\ref{cor:lagrangian}, $(\pi_\zeta)_\#\mu^i_{s_0}$ is the push-forward of the area measure of $\sigma_i^{-1}\phi_{\sigma_i^2s_0}$. The convergence would therefore imply \eqref{eq:hl-blowdown} for $(F,\theta)$, contradicting Theorem~\ref{thm:no-hl}.
\end{proof}

\subsection{A plane with multiplicity two}\label{subsec:double}
In this subsection \(n=2\). Lambert, Lotay and Schulze considered almost calibrated ancient solutions of the Lagrangian mean curvature flow in \(\C^2\) whose blow-down is a plane \(P\) with multiplicity two, with a single Lagrangian angle. They showed that such a flow is static and that, up to rigid motions, it consists of planes parallel to \(P\) or is one of the special Lagrangians of \cite[Example~2.23]{lls21}; see \cite[Theorem~1.3]{lls21} for the precise hypotheses and the proof of \cite[Theorem~6.8]{lls21} for the disconnected case. Their proof ends with the classification of the special Lagrangians in \(\C^2\) with bounded area ratios whose blow-down consists of two planes counted with multiplicity \cite[Theorem~6.8]{lls21}. This classification rests on the description of such special Lagrangians, after a hyperk\"ahler rotation, as algebraic curves \cite[Section~6.2]{lls21}, and it describes them as subsets of \(\C^2\). However, for an ancient solution in \(\Hn\) the projection is in general only an immersion, and two components of \(\Sigma\) may have the same image. We therefore keep track of the multiplicity of the parametrization. Following \cite{lls21}, we use the arguments of the proofs of \cite[Proposition~6.1, Lemma~6.2]{lls21} and \cite[Proposition~6.3]{lls21}, and the examples of special Lagrangians taken from \cite[Example~2.23]{lls21}.

The coordinates \(\zeta_j=\xi_j+i\upsilon_j\) and the forms \(\omega\), $\lambda$, and $\Omega$ (see Section~\ref{subsec:lift}) will be considered together with the measures \(|\cdot|_\zeta\) (cf. Section~\ref{subsec:lagrangian}) and with the group \(U(2)\) of linear maps of $\C^2$ which preserve \(|d\zeta|^2\) and \(\omega\). For a fixed constant $\kappa\in\C\setminus\{0\}$, the surface $L(\kappa)$ of Example~\ref{ex:slag} is represented as the image of the embedding
\[
u\mapsto\big(\mathrm{Re}(\kappa u)+i\,\mathrm{Re}(u^2),\ \mathrm{Im}(\kappa u)
-i\,\mathrm{Im}(u^2)\big),\qquad u=u_1+iu_2\in\C .
\]

\begin{theorem}\label{thm:double}
For $n=2$, let $(F,\theta)$ be an ancient solution with constants $C_\theta$, $D_0$,
and suppose that for $\lambda_i\to0$, $s_0<0$, a Lagrangian subspace $P$ of
$(\C^2,\omega)$, $\bar\theta\in\R$ we have
\begin{equation}\label{eq:double}
\big(\pi_\zeta\circ F^i_{s_0},\theta^i_{s_0}\big)_\#\mu_{F^i_{s_0}}\to
2|P|_\zeta\otimes\delta_{\bar\theta}\qquad\text{weakly as Radon measures on }\C^2\times\R .
\end{equation}
Then $\theta\equiv\bar\theta$, $H\equiv0$ and we have $F_t=\tau_{-4\bar\theta(t+1)}\circ F_{-1}$
for all $t<0$. With $\phi:=\pi_\zeta\circ F_{-1}$ one of the following two alternatives
holds:
\begin{enumerate}[(a)]
\item We have two components $\Sigma_1,\Sigma_2$ of $\Sigma$ and $b_1,b_2\in\C^2$
such that $\phi$ is a diffeomorphism of $\Sigma_k$ onto the affine plane $b_k+P$
$(k=1,2)$. These planes may be identical.
\item We have a connected $\Sigma$. There are $A\in U(2)$, $b\in\C^2$,
$\kappa\in\C\setminus\{0\}$ such that $\phi$ is a diffeomorphism from $\Sigma$ onto
$A(L(\kappa))+b$.
\end{enumerate}
In both cases all components of $\Sigma$ are diffeomorphic to $\R^2$. For every component
$F_{-1}$ is a Legendrian lift of its image under $\phi$. The image of $F_{-1}$ on each component
is unique up to a vertical translation. Each of these alternatives appears.
\end{theorem}

The value of $\bar\theta$ for this solution corresponds to its Legendrian angle and lies in $\mathbb{R}$; it is not determined by the projections. By Lemma~\ref{lem:symmetries}(b), for every $c\in\R$ the pair $(\tau_{-4ct}\circ F_t,\theta+c)$ is again an ancient solution, with the same projections. The special Lagrangian phase of $\phi$, which appears in the proof, is a different quantity, and there it is only determined modulo $\pi$.

\begin{proof}
\textit{Step 1: the flow is static up to a vertical translation.} As a consequence of $\pi=w\circ\pi_\zeta$ one concludes from \eqref{eq:double} that $(\pi\circ F^i_{s_0},\theta^i_{s_0})_\#\mu_{F^i_{s_0}}$ converges to $2|w(P)|\otimes\delta_{\bar\theta}$ supported in $\C^2\times\{\bar\theta\}$. From Proposition~\ref{prop:single}, it follows that $\theta\equiv\bar\theta$, $H\equiv0$ and $F_t=\tau_{-4\bar\theta(t+1)}\circ F_{-1}$ for all $t\in(-\infty,0)$. Using Lemma~\ref{lem:symmetries}(c) together with Remark~\ref{rem:hypotheses}(c), the restrictions of $(F,\theta)$ and $(F^i,\theta^i)$ to a non-empty union $\Sigma'$ of components of $\Sigma$ are ancient solutions, static up to vertical translations, with constants $C_\theta$, $D_0$. Hence the restrictions of $F_{-1}$ and $F^i_{s_0}$ to $\Sigma'$ are proper minimal Legendrian immersions satisfying (H3).

For $F_{s_0}^i=\delta_{\lambda_i}\circ F_{\lambda^{-2}_{i}s_0}$ note $\pi_\zeta\circ F^i_{s_0}=\lambda_i\phi$, since the vertical translations preserve $\pi_\zeta$. Using the isometry property of $\zeta$ together with Lemma~\ref{lem:proj-proper}, the restrictions to $\Sigma'$ of $\phi$ and $\lambda_i\phi$ are proper minimal Lagrangian immersions into $(\C^2,|d\zeta|^2)$, isometric for the induced metrics of $F_{-1}$ and $F_{s_0}^i$, respectively, and their varifolds are stationary and integral. Let $V^i$ be the varifold of $\lambda_i\phi$. Its weight is $\|V^i\|=(\pi_\zeta\circ F^i_{s_0})_\#\mu_{F^i_{s_0}}$. Choose $\kappa_0\in C_c(\R)$ so that $\kappa_0=1$ on $[-C_\theta,C_\theta]$. By (H1), $|\theta^i_{s_0}|\le C_\theta$, and $|\bar\theta|\le C_\theta$, since $\theta\equiv\bar\theta$. By testing \eqref{eq:double} with the functions $(\zeta,\theta)\mapsto\varphi(\zeta)\kappa_0(\theta)$, $\varphi\in C_c(\C^2)$, one sees $\|V^i\|\to2|P|_\zeta$ weakly as Radon measures on $\C^2$.

\emph{Step 2: components and phase.} Consider the components $\Sigma_1,\Sigma_2,\dots$ of
$\Sigma$, their restrictions $\phi_j:=\phi|_{\Sigma_j}$, and varifolds $V^i_j$ for
$\lambda_i\phi_j$. Then $\sum_j\|V^i_j\|=\|V^i\|$. Choose finitely many components
$\Sigma_1,\dots,\Sigma_M$. By Allard's compactness theorem \cite[42.7,
42.8]{si83}, up to subsequence we have $V^i_j\to W_j$, $j\le M$, where $W_j$ are stationary
integral varifolds and $\sum_{j\le M}\|W_j\|\le2|P|_\zeta$. In particular,
$W_j\subset P$. By the constancy theorem \cite[41.1]{si83}, $W_j$ is
$a_j$-times the multiplicity-one varifold of $P$ for some integer $a_j\ge0$. And
$a_j\ge1$. For this, choose $p_j\in\Sigma_j$. By \eqref{eq:intrinsic-ball} (from the proof
of Lemma~\ref{lem:proj-proper}, for the restriction of $F^i_{s_0}$ to $\Sigma_j$), and the
fact that $\lambda_i\phi_j$ does not increase distances in induced metric of
$F^i_{s_0}$, we get for all $r>0$
$\|V^i_j\|(\overline B_r(\lambda_i\phi_j(p_j)))\ge\frac\pi4r^2$. Hence
$\|V^i_j\|(\overline B_R(0))\ge\frac\pi4(R-\lambda_i|\phi_j(p_j)|)^2$ for $R>\lambda_i|\phi_j(p_j)|$.
Then, for compact $K$, $\limsup_i\|V^i_j\|(K)\le\|W_j\|(K)$, so $a_j\pi R^2=\|W_j\|(\overline
B_R(0))\ge\frac\pi4R^2$, and hence $a_j\ge1$. Thus $M\le2$. There are $N\le2$ components of
$\Sigma$. Set $M=N$. Then $\sum_{j=1}^N\|W_j\|=2|P|_\zeta$ and $\sum_{j=1}^Na_j=2$. This
does not show that $\phi$ is injective (two components may have the
same image).

Since $\phi_j$ are connected minimal Lagrangian immersions, we have that, like in the proof
of Theorem~\ref{thm:equal-angles}, there exists a constant $\psi_j\in\R$ such that
$e^{-i\psi_j}\Omega$ is a real volume form restricted to $\phi_j$. Set
$q(Q):=\Omega(e_1,e_2)^2$ for a real $2$-plane $Q\subset\C^2$ (with respect to the
orthonormal basis $(e_1,e_2)$ of $Q$). (see Step~3 of proof of Theorem~\ref{thm:no-hl}).
Note that $q$ is basis independent and is equal to $e^{2i\psi_j}$ on tangent planes of
$\phi_j$ (and thus of $\lambda_i\phi_j$). Testing $V^i_j\to W_j$ by functions $(\zeta,Q)\mapsto\varphi(\zeta)q(Q)$
for $\varphi\in C_c(\C^2)$ and using $a_j\ge1$, we get that for all $j$ we have
$e^{2i\psi_j}=q(P)$. Set $A_0\in U(2)$ such that $(\det A_0)^2=q(P)$. Then, for orthonormal
basis $(e_1,e_2)$ of the tangent plane, we have $\Omega(e_1,e_2)=\pm1$ for tangent planes
of $A_0^{-1}\circ\phi$. But $A_0$ preserves $|d\zeta|^2$, $\omega$ and $\lambda$. We can
then replace $\phi$ by $A_0^{-1}\circ\phi$ and $P$ by $A_0^{-1}(P)$ and at the end use
$A_0$ again.

\emph{Step 3: hyperk\"ahler coordinates.} Set $X:=\xi_1+i\xi_2$ and $Y:=\upsilon_1-i\upsilon_2$. We then have $|dX|^2+|dY|^2=|d\zeta|^2$, and a straightforward calculation gives
\[
\tfrac i2\big(dX\wedge d\bar X+dY\wedge d\bar Y\big)=\mathrm{Re}\,\Omega,\qquad
dX\wedge dY=\omega-i\,\mathrm{Im}\,\Omega .
\]
At the tangent planes to $\phi$, the restriction of $\mathrm{Re}\,\Omega$ is equal to $\pm$ the area form. Using the equality case of Wirtinger's inequality we conclude that the tangent planes are complex lines with respect to coordinates $(X,Y)$; see \cite[Lemma~2.8]{lls21}. At each component $\Sigma_j$, the real $2$-form $\phi_j^*(\mathrm{Re}\,\Omega)$ is never zero. Under the given orientation, when it is positive, $\phi_j$ is holomorphic at these coordinates. An element $h$ of $SU(2)$ acting on $(X,Y)$ preserves $|dX|^2+|dY|^2$, $\frac i2(dX\wedge d\bar X + dY\wedge d\bar Y)$, and $dX\wedge dY$. Hence it also preserves $|d\zeta|^2$, $\omega$, $\mathrm{Re}\,\Omega$, and $\mathrm{Im}\,\Omega$. Every linear map that preserves both $|d\zeta|^2$ and $\omega$ is necessarily complex linear in the coordinates $\zeta$. This implies that $h\in U(2)$ and since the determinant of $h$ equals one as $h$ preserves $\Omega$, we get that $h$ preserves $\lambda$ where $\lambda_\zeta(v)=\omega(\zeta,v)$. More concretely, writing now $U:=w\circ h\circ w^{-1}$, which is an element of ${\mathrm {SO}}(4)$ preserving $g_0$ and $\omega_0$, the lifting $\hat U$ of Section~\ref{subsec:model} covers $h$ and preserves $\overline\eta$, $\overline\xi$, $\overline g$, and $\overline\Phi$. Translations by vectors in $(X,Y)$ are the translations in $\zeta$, and correspondingly are covered by left translations in $\Hn$. In terms of $(X,Y)$, the surface $L(\kappa)$ given by the equation above is $\{(\kappa u,u^2)|u\in\C\}$, as the complex curve \cite[(2.22)]{lls21}.

\textbf{Step 4: the image of a component and its covering degree.} Pick $j$. The
immersion $\phi_j$ is special Lagrangian with respect to $\omega$ and $\Omega$, its domain
$\Sigma_j$ is connected, and its area ratios satisfy inequality (H3). As was proven in Steps
1 and 3, it is a holomorphic immersion in coordinates $(X,Y)$ and a proper map. Then
it follows that every point of $\phi_j(\Sigma_j)$ possesses only finitely many pre-images.
A small ball about such a point therefore meets $\phi_j(\Sigma_j)$ in finitely many embedded
holomorphic discs, the images of small discs about the pre-images. Thus, $\phi_j(\Sigma_j)$
is a closed analytic one-dimensional set in $\C^2$. The argument from the proof of
\cite[Proposition~6.1]{lls21}, using Step~3 rather than \cite[Lemma~2.8]{lls21},
proves that in these coordinates $\phi_j(\Sigma_j)$ is an algebraic curve. The argument
from the proof of \cite[Lemma~6.2]{lls21}, which uses only this, Bezout's theorem and
the fact that $\phi_j$ is an immersion of a connected surface, then
gives an irreducible polynomial $Q_j$ in the coordinates $X$ and $Y$, of some degree
$d_j\geq1$, such that $\phi_j(\Sigma_j)=C_j:=\{Q_j=0\}$.

The set $S_j$ of singular points of $C_j$, where $Q_j$ and its first derivatives vanish,
is finite. Indeed, $Q_j$ does not divide a non-zero first derivative of $Q_j$, which has
lower degree. Since $Q_j$ is irreducible, the two polynomials have no common factor, and
hence finitely many common zeros. As $\phi_j$ is a proper immersion,
$\phi_j^{-1}(S_j)$ is compact and discrete, hence finite, and
$\Sigma'_j:=\Sigma_j\setminus\phi_j^{-1}(S_j)$ is connected. The
restriction of $\phi_j$ to $\Sigma_j'$ is a proper local diffeomorphism onto the surface
$C_j\setminus S_j$, which is therefore connected, and hence a covering of some finite
degree $k_j\ge1$. The same holds for $\lambda_i\phi_j$ and $\lambda_iC_j$, with
$\lambda_iS_j$ in place of $S_j$. Since $S_j$ is finite, the area formula gives
\begin{equation}\label{eq:kj}
\|V^i_j\|=k_j\,|\lambda_iC_j|_\zeta ,
\end{equation}
where $|C|_\zeta$ is the area measure of a curve $C$. For $C=C_Q$ with $Q$ irreducible, this is the measure
$\mu_Q$ of \cite[Section~6.2]{lls21}, since the zero of $Q$ at a point of $C_Q$ outside the
finite set of singular points has multiplicity one.

\emph{Step 5: counting.} For the homogeneous part of degree $d_j$ of $Q_j$, we express it as
$\prod_l(\alpha_{jl}X+\beta_{jl}Y)^{m_{jl}}$, where the (pairwise distinct) complex lines
$\Pi_{jl}:=\{\alpha_{jl}X+\beta_{jl}Y=0\}$ are from \cite[(6.4)]{lls21} and
$\sum_lm_{jl}=d_j$. We have, for $\lambda\to0$, $|\lambda C_j|_\zeta\to
\sum_lm_{jl}|\Pi_{jl}|_\zeta$ from \cite[Proposition~6.3]{lls21}. From \eqref{eq:kj} and Step~2
\[
\sum_{j=1}^Nk_j\sum_lm_{jl}\,|\Pi_{jl}|_\zeta=\sum_{j=1}^N\|W_j\|=2|P|_\zeta .
\]
So, all the $\Pi_{jl}$ are $P$, which is a complex line in $(X,Y)$ coordinates, and
$\sum_jk_jd_j=2$.

\emph{Step~6: the cases.} The integers $k_jd_j$ are positive. For $N=2$,
we have $k_j=d_j=1$ for $j=1,2$, so that $C_j$ is a complex line, parallel to $P$,
and it is an affine plane $b_j+P$ without singular points, and $\phi_j$ is a degree one
covering of $C_j$, i.e., a diffeomorphism onto $C_j$. This is (a). Let $N=1$. For
$k_1=2$ and $d_1=1$ we see that $C_1$ is an affine plane, and $\phi_1$ is a
connected degree 2 covering of a simply connected surface, impossible. Therefore we
must have $k_1=1$ and $d_1=2$. The curve $C_1$ has no singular points, since in a
singular point the polynomial $Q_1$ in the affine coordinates centred at the
singular point has no terms with a degree less than two, i.e., $Q_1$ is homogeneous of
degree two and factors into linear factors, in contradiction with irreducibility. So
$\phi_1$ is a degree one covering of $C_1$, a diffeomorphism onto $C_1$. By
Step~5 the homogeneous part of $Q_1$ of degree two is a non-zero multiple of
$(\alpha X+\beta Y)^2$ where $P=\{\alpha X+\beta Y=0\}$. We can assume (after an
element $h\in SU(2)$ on $(X,Y)$) that $P=\{X=0\}$, i.e.,
$Q_1=\gamma_2X^2+\gamma_1X+\gamma_0+\gamma_3Y$ with $\gamma_2\ne0$. Now
$\gamma_3\ne0$, or else $Q_1$ is a polynomial in $X$ alone with degree two, factoring.
The translation $(X,Y)\mapsto\big(X+\frac{\gamma_1}{2\gamma_2},\,
Y+\frac1{\gamma_3}(\gamma_0-\frac{\gamma_1^2}{4\gamma_2})\big)$ takes $C_1$ onto
$\{Y=-\frac{\gamma_2}{\gamma_3}X^2\}=\{(\kappa u,u^2):u\in\C\}$ where
$\kappa^2=-\gamma_3/\gamma_2$. By Step~3 this is $L(\kappa)$ in the $\zeta$
coordinates. $h$ and the translation are an element of $SU(2)$ and a translation in the
$\zeta$ coordinates. Together with $A_0$ this gives (b).

\emph{Step 7: the lifts.} Because $F_{-1}$ is Legendrian and $\overline\beta=-\pi_\zeta^*\lambda$, $d(z\circ
F_{-1})=2\phi^*\lambda$, that is, the function $z\circ F_{-1}$ is uniquely determined on
each component of $\Sigma$ by $\phi$, modulo an additive constant. Similarly, $F_{-1}$ is
uniquely determined on each component of $\Sigma$ by $\phi$, modulo a vertical
translation. The components of $\Sigma$ are $b_k+P$ or $L(\kappa)$ (hence $\R^2$)-diffeomorphic. For
(a), the Legendrian plane of Example~\ref{ex:planes} with $P_k=w(P)$ and $\pi(\hat y_k)=w(b_k)$ is over
$b_k+P$, and $F_{-1}$ is diffeomorphic, modulo a vertical translation, from $\Sigma_k$ to
this Legendrian plane (they might be equal). For (b), let $G$ be the Legendrian lift of $L(\kappa)$ in
Example~\ref{ex:slag}, let $U:=w\circ A\circ w^{-1}$ and take some $q\in\Hn$ with
$\pi(q)=w(b)$. Then $\ell_q\circ\hat U$ is structure-preserving and it covers
$\zeta\mapsto A\zeta+b$ and it sends $G$ to a Legendrian lift of $A(L(\kappa))+b$. $F_{-1}$
agrees with this Legendrian lift up to a diffeomorphism of the source and a vertical
translation. Also, for all $t<0$, $F_t=\tau_{-4\bar\theta(t+1)}\circ F_{-1}$ by
Step~1.

Conversely, for Example~\ref{ex:planes} with $N=2$ and $P_1=P_2=w(P)$ and
$\bar\theta_1=\bar\theta_2=\bar\theta$, \eqref{eq:double} holds for all sequences
$\lambda_i\to0$ and $s_0<0$. Similarly, for Example~\ref{ex:slag} with $L(\kappa)$ and
$P=\{X=0\}=\{\xi_1=\xi_2=0\}$ and by \cite[Proposition~6.3]{lls21} (for the polynomial
$X^2-\kappa^2Y$), the multiplicity-2 blow-down of $L(\kappa)$ is this plane as per
\cite[Example~2.23]{lls21}, and we can have $\bar\theta$ equal any real number by
Lemma~\ref{lem:symmetries}(b).
\end{proof}

\begin{remark}\label{rem:grim}
The hypothesis of Theorem~\ref{thm:double} concerning the Legendrian angles of concentrating on a single value is
indispensable. Consider $n=2$ with the lift $(F,\theta)$ of Example~\ref{ex:grim} (i.e. $\theta=\sigma_t$) and the plane $P$ spanned by $ie_1$, $e_2$. 
For any sequence $\lambda_i\to0$, and any $s_0<0$ denote $t_i:=\lambda_i^{-2}s_0$. The first component of the points of $\lambda_i\big(\gamma(\sigma_{t_i})+i(t_i+1)\big)$ has the imaginary part $\lambda_i(t_i+1-\log\cos\sigma_{t_i})$ bounded for any bounded set; but $\lambda_it_i\to-\infty$. Therefore $\cos\sigma_{t_i}$ is close to $0$ (uniformly) for all points in any bounded set. Consequently, these points are close to the line $\{\xi_1=0\}$, and they cover it twice: the first time with $\sigma_{t_i}$ close to $\frac\pi2$, the second time with $\sigma_{t_i}$ close to $-\frac\pi2$. 
Therefore
\[
\big(\pi_\zeta\circ F^i_{s_0},\theta^i_{s_0}\big)_\#\mu_{F^i_{s_0}}\to
|P|_\zeta\otimes\delta_{-\pi/2}+|P|_\zeta\otimes\delta_{\pi/2} .
\]
The projected blow-down is $2|P|_\zeta$. The two sheets have the Legendrian angles with $\pi$ difference
(they cover $P$ with opposite orientations), but this is not a rotation of $P$. The flow is a translator with velocity $(0,-2e_1,0)$,
and it is not static. See \cite[Remark~4.6]{lls21}.
\end{remark}

\begin{corollary}\label{cor:lag-double}
Taking $n=2$, let $\phi\colon L\times(-\infty,0)\to\C^2$ be a smooth family of Lagrangian immersions which satisfies the hypotheses of Proposition~\ref{prop:lift}, with the angle $\vartheta$, and suppose there exist a sequence $\sigma_i\to\infty$, a real number $s_0<0$, a Lagrangian subspace $P$ in $(\C^2,\omega)$, and $\bar\theta\in\R$, such that the push-forward of the area measures of $\phi^i:=\sigma_i^{-1}\phi_{\sigma_i^2s_0}$ with respect to $(\phi^i,\vartheta_{\sigma_i^2s_0})$ tend weakly to $2|P|_\zeta\otimes\delta_{\bar\theta}$. Then we must have $\vartheta\equiv\bar\theta$, $\phi_t=\phi_{-1}$ for every $t<0$, and one of the two statements below is necessarily true.
\begin{enumerate}[(a)]
\item[(a)] $L$ has two components, and $\phi_{-1}$ maps them diffeomorphically onto affine planes $b_1+P$ and $b_2+P$, respectively, possibly equal.
\item[(b)] $L$ is connected, and there are $A\in U(2)$, $b\in\C^2$ and $\kappa\in\C\setminus\{0\}$ such that $\phi_{-1}$ is a diffeomorphism onto $A(L(\kappa))+b$.
\end{enumerate}
\end{corollary}

\begin{proof}
Suppose $(F,\theta)$, with $\theta= \vartheta$, is a lift of $\phi$ given by Proposition~\ref{prop:lift}, and put $\lambda_i:=\sigma_i^{-1}$. The last statement of Proposition~\ref{prop:lift} yields $\pi_\zeta\circ F^i_{s_0}=\phi^i$. As in the proof of Corollary~\ref{cor:lagrangian}, the area measures of $F^i_{s_0}$ and $\phi^i$ coincide, and $\theta^i_{s_0}=\vartheta_{\sigma_i^2s_0}$. The convergence~\eqref{eq:double} is thus established, and Theorem~\ref{thm:double} can be applied. Because $\phi_t=\pi_\zeta\circ F_t$ and vertical shifts do not affect $\pi_\zeta$, $\phi_t = \phi_{-1}$ whenever $t < 0$.
\end{proof}

\subsection{Closed Lagrangian flows in
\texorpdfstring{$\C^n$}{C\^{}n}}\label{subsec:lag-limits}
In this subsection $\Sigma$ is a closed oriented $n$-manifold. Let
$\phi\colon\Sigma\times[0,T)\to\C^n$ be a smooth family of Lagrangian immersions with
$\partial_t\phi=H$ on the maximal time interval. Suppose that $\phi$ satisfies the
conditions (Z) and (R) in \cite[Section~4.1]{TwoPlane}: there exists a smooth function
$\vartheta$ such that $\phi_t^*\Omega=e^{i\vartheta}\mathrm{vol}_{\phi_t}$, and the
periods of $\phi_0^*\lambda$ on $H_1(\Sigma;\Z)$ generate a group $p\Z$, where $p\ge0$.
Then we have $H=J\nabla\vartheta$, $(\partial_t-\Delta)\vartheta=0$, and the periods of
$\phi_t^*\lambda$ are the same as the periods of $\phi_0^*\lambda$. Also,
$\frac d{dt}|\phi|^2=\Delta|\phi|^2-2n$ \cite[Section~4.1]{TwoPlane}. Since $|\vartheta|\le
C_\theta:=\max|\vartheta(\cdot,0)|$ by the maximum principle, we have $T\le\max|\phi_0|^2/(2n)<
\infty$.

The flow can be lifted to a flow $F$ of Legendrian immersions of $\Sigma$ into a compact
quotient $N$ of $\Hn$, by \cite[Lemma~4.2]{TwoPlane}. The Legendrian angle is $\theta=
\vartheta$. It satisfies \cite[(1.1)]{ChangWuZhang2026ContactBlowup} with $K=-2$. The angle is
normalized \cite[(2.2)]{ChangWuZhang2026ContactBlowup}. $N$ is $\eta$-Einstein with $K=-2$
\cite[Lemma~4.2(a), Remark~4.3(3)]{TwoPlane}. Also $\pi\circ F_t=[\phi_t]$ in the torus
$\C^n/\Lambda_L$ and $|B_F|=|B_\phi|$ \cite[Lemma~4.2(b)]{TwoPlane}. The induced metrics
of $F_t$ and $\phi_t$ are the same (cf. the proof of
\cite[Lemma~4.2(a)]{TwoPlane}). If $F$ were extendible past $T$, then the projection to the
torus of $F$ would also be extendible past $T$. This would imply that $\phi$ is extendible
past $T$. Hence the maximal time of $F$ is also $T$. As $t\to T$, we have
$\max_\Sigma|B_\phi|(\cdot,t)\to\infty$ \cite[Theorem~1.1(2)]{chw-v1}. In the process of
taking the limits, we only use the lift to bound the derivatives of the second fundamental
form. The limits are taken in $\C^n$. The lift is then performed using
Proposition~\ref{prop:lift}. That is, we keep all the sheets of the Lagrangian flow in the
neighbourhood of the points we select.

Let $t_k'\to T$ and $(x_k,t_k)\in\Sigma\times[0,t_k']$ satisfy
$\Lambda_k:=|B_\phi|(x_k,t_k)=\max_{\Sigma\times[0,t_k']}|B_\phi|$, then set
\[
\phi^k(x,s):=\Lambda_k\big(\phi(x,t_k+\Lambda_k^{-2}s)-\phi(x_k,t_k)\big),\qquad
\vartheta^k(x,s):=\vartheta(x,t_k+\Lambda_k^{-2}s),\qquad s\in[-\Lambda_k^2t_k,0] .
\]
Similarly to Section~\ref{subsec:limit-flow}, $\Lambda_k\to\infty$, $t_k\to T$.
We have $|B_{\phi^k}|\le1$, $|B_{\phi^k}|(x_k,0)=1$, $\phi^k(x_k,0)=0$. By $|B_F|=|B_\phi|$
we have the points for the lifted flow from Section~\ref{subsec:limit-flow}. These are the blow-up
sequences of \cite[Definition~2.12]{lls21}.

\begin{lemma}\label{lem:lag-limit}
In this situation there are a subsequence, an oriented \(n\)-manifold \(\tilde\Sigma\) without boundary (which need not be connected), smooth mappings \(\tilde\phi\colon\tilde\Sigma\times(-\infty,0]\to\mathbb C^n\) and \(\tilde\vartheta\colon\tilde\Sigma\times(-\infty,0]\to\mathbb R\), both having one-sided derivatives at \(s=0\), open subsets \(V_k\subset\tilde\Sigma\) where \(\overline V_k\) is compact, \(\overline V_k\subset V_{k+1}\) and \(\bigcup_k V_k=\tilde\Sigma\), and diffeomorphisms \(\psi_k\) of \(V_k\) onto open subsets of \(\Sigma\). For each fixed \(j\), the restriction of \(\psi_k\) to \(V_j\) preserves the orientation for all large \(k\). These objects have the following property: For any compact \(\mathcal K\subset\tilde\Sigma\times(-\infty,0]\), the maps
\((y,s)\mapsto\big(\phi^k(\psi_k(y),s),\vartheta^k(\psi_k(y),s)\big)\)
are defined on \(\mathcal K\) for \(k\) large, and converge to \((\tilde\phi,\tilde\vartheta)\) smoothly on \(\mathcal K\). In addition:
\begin{enumerate}[(a)]
\item The restrictions of \(\tilde\phi\) and of the angle \(\tilde\vartheta\) to \(\tilde\Sigma\times(-\infty,0)\) satisfy the assumptions of Proposition~\ref{prop:lift} with constant \(C_\theta\) and the constant \(D_*\) of \cite[Lemma~4.2(d)]{TwoPlane}.
\item \(|B_{\tilde\phi}|\le1\) and there exists \(\tilde y\in\tilde\Sigma\) such that \(\tilde\phi(\tilde y,0)=0\) and \(|B_{\tilde\phi}|(\tilde y,0)=1\).
\item For every \(s\le0\), the measures \((\phi^k_s,\vartheta^k_s)_\#\mu_{\phi^k_s}\) converge weakly as Radon measures on \(\mathbb C^n\times\mathbb R\) to \((\tilde\phi_s,\tilde\vartheta_s)_\#\mu_{\tilde\phi_s}\).
\end{enumerate}
\end{lemma}

\begin{proof}
\emph{Step 1: Bounds.}
Choose $S\ge1$ and $k$ large enough such that $-\Lambda_k^2t_k\le-S-1$.
Application of Step~1 from the proof of Theorem~\ref{thm:limit} to the lifting of the flow leads to uniform bounds on all covariant derivatives, for the full normal connection, of the second fundamental form of the rescaled Legendrian flow $s\mapsto F_{t_k+\Lambda_k^{-2}s}$ on $\Sigma\times[-S,0]$, in the $\cD$-homothetic structure with $\kappa=\Lambda_k^2$. The contact normal charts for $N$ are given by left translations, and the homothetic dilations $\delta_{\Lambda_k}$ transfer this structure precisely to the model structure \cite[Section~4.2]{TwoPlane}; the horizontal parts of the charts are translations. Near every point of $\Sigma$ and every time the rescaled flow is therefore a Legendrian immersion $G$ into $(\Hn,\overline g)$, and there $\phi^k_s$ coincides with $\pi_\zeta\circ G$ up to a translation.

Let $G$ be a Legendrian immersion of an $n$-manifold into $(\Hn,\overline g)$, and define $\phi:=\pi_\zeta\circ G$. Then $dG(e)=(d\phi(e))^h$ so that the two immersions induce the same metric and connection $\nabla$. The normal bundle of $G$ is given by $\overline\Phi\,dG(T\Sigma)\oplus\R\overline\xi$, where $\overline\Phi\,dG(e)=(J\,d\phi(e))^h$.
The horizontal lift of a vector field on $\C^n$ invariant under the Reeb flow satisfies, via Koszul formula,
$\overline\nabla_{U^h}V^h=(\nabla^{\C^n}_UV)^h-\overline g(U^h,\overline\Phi V^h)\,
\overline\xi$, where $\overline\eta([U^h,V^h])=-d\overline\eta(U^h,V^h)$ and $d\overline\eta(U,W)=2\overline g(U,\overline\Phi W)$.
Along with $\overline\nabla_X\overline\xi=-\overline\Phi X$, this proves that the isometry
$(N',a)\mapsto N'^h+a\overline\xi$ from $J\,d\phi(T\Sigma)\oplus\R$ onto the normal bundle of $G$ maps $B_\phi$ to $B_G$ and identifies the normal connection of $G$ with
$(\nabla^\perp\oplus d)+\mathcal A$, where
\[
\mathcal A_e(N',a)=\big(-a\,J\,d\phi(e),\ \langle J\,d\phi(e),N'\rangle\big) .
\]

Since $\phi$ is Lagrangian, $J$ maps $B_\phi(e,e')$ to a tangent vector. Hence, $J\,d\phi$ is a parallel isomorphism between $T\Sigma$ and the normal bundle of $\phi$, and $\mathcal A$ is a parallel map such that $|\mathcal A|\le C(n)$. It implies that $\nabla^mB_G$ is represented by $(\nabla^mB_\phi,0)$ plus a combination of products of $\mathcal A$ with $\nabla^lB_\phi$, $l<m$, by universal coefficients. Induction on $m$ gives
$|\nabla^mB_\phi|\le C(n,m)\max_{l\le m}|\nabla^lB_G|$.

Hence, $|\nabla^mB_{\phi^k}|\leq C_m$ on $\Sigma\times[-S,0]$. Further, we have $|\partial_s\phi^k|=|H_{\phi^k}|\leq \sqrt{n}$,
$\nabla\vartheta^k=-JH_{\phi^k}$, and $|\vartheta^k|\leq C_\theta$. From
\cite[Lemma~4.2(d)]{TwoPlane} whose bound is rescaling-invariant, we infer
that
$\mu_{\phi^k_s}\big((\phi^k_s)^{-1}(B_R(\zeta_0))\big)\leq D_*R^n$
for all $\zeta_0\in\C^n$, $R>0$, and $s$.

\emph{Step 2: The limit at $s=0$.} Since $\Sigma$ is compact, $\phi^k_0$
is a proper immersion into $\C^n=\R^{2n}$ satisfying $\phi^k_0(x_k)=0$. The first step gives us some bounds for its second fundamental form and for all its derivatives
and also for its area in each ball $B_R$. Following Step~2 of the proof
of Theorem~\ref{thm:limit}, see \cite[Theorem~1.3]{breuning-v1} applied in $\R^{2n}$ with respect to the Euclidean metric but without the maps $\Psi_k$,
there exists, after passing to a subsequence,
a proper immersion $f:\tilde{\Sigma}\to\C^n$, domains $V_k$ and diffeomorphisms $\psi_k\colon V_k\to(\phi^k_0)^{-1}(B_k)$ such that
$\|\phi^k_0\circ\psi_k-f\|_{C^0(V_k)}\to0$ and $\phi^k_0\circ\psi_k\to f$ smoothly
on compact subsets of $\tilde{\Sigma}$. Then we have $x_k=\psi_k(y_k)$ and some subsequence of
$y_k$ converges to a point $\tilde{y}$ with $f(\tilde{y})=0$.

\emph{Step 3: Limit flow}. Suppose $j\geq1$ and $S\geq1$. From the speed bound it follows that
$|\phi^k(\psi_k(y),s)-\phi^k(\psi_k(y),0)|\leq\sqrt n S$ for all
$(y,s)\in V_j\times[-S,0]$. Application of Steps 4 and 5 in the proof of
Theorem~\ref{thm:limit}, with the Euclidean metric in place of $\sigma_k$ and
using the identities $\partial_s\phi^k=H$ and $(\partial_s-\Delta)\vartheta^k=0$,
gives estimates for all space and time derivatives of $\phi^k(\psi_k(\cdot),\cdot)$ and
$\vartheta^k(\psi_k(\cdot),\cdot)$ on $V_j\times[-S,0]$. Passing to a diagonal
subsequence over $j$ and $S$, we obtain smooth convergence on compact subsets of $\tilde\Sigma\times
(-\infty,0]$, with one-sided derivatives at $s=0$ to a family $\tilde\phi$ of
Lagrangian immersions satisfying $\tilde\phi_0=f$ and
$\partial_s\tilde\phi=H$, and to a function $\tilde\vartheta$ with
$(\partial_s-\Delta)\tilde\vartheta=0$ and $|\tilde\vartheta|\leq C_\theta$.

As regards the orientation induced by $\psi_k$, the relation holds:
$(\phi^k_s\circ\psi_k)^*\Omega=e^{i\vartheta^k_s\circ\psi_k}
\mathrm{vol}$. The right hand side converges and the limit form
$\tilde\phi_s^*\Omega$ is nowhere zero. Hence, on any connected component of
$V_{j+1}$ the orientations induced by $\psi_k$ agree for all large enough $k$. Because
of the compactness of $\overline{V_j}$, this subset intersects only finitely many
components of $V_{j+1}$ and therefore the orientations induced by $\psi_k$
agree on $V_j$ for all large enough $k$. Equipping $\tilde\Sigma$ with this
orientation, we obtain that $\psi_k|_{V_j}$ preserves orientation for large enough $k$.
Using this orientation, we have:
$\tilde\phi_s^*\Omega=e^{i\tilde\vartheta_s}\mathrm{vol}$. Hence (L1) follows.

The smooth convergence gives $|B_{\tilde\phi}|\leq1$. Furthermore,
$|B_{\phi^k}|(\psi_k(y_k),0)=1$ and $y_k\to\tilde y$, hence
$|B_{\tilde\phi}|(\tilde y,0)=1$, establishing (b).

\emph{Step 4: The measures.} Let $s\in[-S,0]$, $R>0$, and suppose that $x\in\Sigma$ has $\phi^k(x,s)\in\overline B_R$. Then, $\phi^k(x,0)\in B_{R+\sqrt nS+1}$. Therefore, for $k>R+\sqrt nS+1$, we may take $x=\psi_k(y)$ for some $y\in V_k$. Using the uniform convergence on the whole $V_k$, for $k$ big enough we get $|f(y)|<R+\sqrt nS+2$. Then $f$ being proper implies that the set $f^{-1}(\overline B_{R+\sqrt nS+2})$ is compact and included into some $V_j$, where $j$ is independent of $k,x$. Similar to the Step 6 of the proof of Theorem~\ref{thm:limit}, we obtain the statement (c), each of sheets of $\phi^k_s$ over the ball $\overline B_R$ is included into the same compact subset $\psi_k(V_j)$ where convergence is smooth and, thus, no mass is lost. Similarly, $\tilde\phi_s(y)\in\overline B_R$ gives $|f(y)|\leq R+\sqrt nS$, implying the statement (L3) as in the Step 7 of that proof. For every compact set $E\subset\tilde\phi_s^{-1}(B_R(\zeta_0))$ the areas of $\psi_k(E)$ converge to the area of $E$ and for sufficiently large $k$ $\phi^k_s(\psi_k(E))$ belongs to the ball $B_R(\zeta_0)$. Thus, Step 1 implies the statement (L4).

\emph{Step 5: Exactness.} Let $\Gamma$ be a closed curve in $\tilde\Sigma$, and let $s\leq0$. Then for sufficiently large $k$ $\Gamma\subset V_k$, and $\gamma_k:=\psi_k\circ\Gamma$ is a closed curve in $\Sigma$. The translation changes $\lambda$ by an exact form since $\lambda(V)=\langle J\zeta,V\rangle$, while the dilation by $\Lambda_k$ multiplies it by $\Lambda_k^2$. Then, denoting $t:=t_k+\Lambda_k^{-2}s$,

\[
\int_\Gamma(\phi^k_s\circ\psi_k)^*\lambda=\Lambda_k^2\int_{\gamma_k}\phi_t^*\lambda\in
\Lambda_k^2p\Z .
\]

the left hand side converges to $\int_\Gamma\tilde\phi_s^*\lambda$. If $p>0$, then it is zero for sufficiently large $k$ since $\Lambda_k^2p\to+\infty$; otherwise it is zero for every $k$. Therefore, every period of the closed form $\tilde\phi_s^*\lambda$ is zero, and, consequently, $\tilde\phi_s^*\lambda$ is exact, proving the statement (L2). We follow here the arguments of the proof of \cite[Proposition~7.1(b)]{lls21}. Since $\vartheta$ is a function and the periods of $\phi_0^*\lambda$ are from $p\Z$, we do not need any restriction on the type of the singularity. This together with Steps 3 and 4 proves (a).
\end{proof}

\begin{corollary}\label{cor:lag-limit}
In this case, denote by $\tilde\phi$, $\tilde\vartheta$ and $\tilde y$ quantities from
Lemma~\ref{lem:lag-limit} and consider $\tilde\phi^\sigma:=\sigma^{-1}\tilde\phi_{\sigma^2s_0}$
where $\sigma>0$ and $s_0<0$.
\begin{enumerate}[(a)]
\item Assume that $n=3$. There are no $A\in U(3)$, a sequence $\sigma_i\to\infty$, and $s_0<0$
such that the push-forwards of the area measures of $\tilde\phi^{\sigma_i}$ weakly converge to
$|A(C_{\mathrm{HL}})|_\zeta$.
\item Assume that $n=2$ and, moreover, for some sequence $\sigma_i\to\infty$, some $s_0<0$, some
Lagrangian subspace $P$ of $(\C^2,\omega)$, and some $\bar\theta\in\R$ the push-forwards of
the area measures of $\tilde\phi^{\sigma_i}$ under
$(\tilde\phi^{\sigma_i},\tilde\vartheta_{\sigma_i^2s_0})$ weakly converge to
$2|P|_\zeta\otimes\delta_{\bar\theta}$. Then $\tilde\Sigma$ is connected,
$\tilde\vartheta\equiv\bar\theta$ and $\tilde\phi_s=\tilde\phi_0$ for all $s\le0$. Furthermore,
there are $A\in U(2)$, $b\in\C^2$, and $\kappa\in\C\setminus\{0\}$ such that $\tilde\phi_0$
is a diffeomorphism onto $A(L(\kappa))+b$. In other words, for every $s\le0$, the limit in
Lemma~\ref{lem:lag-limit}(c) equals to $|A(L(\kappa))+b|_\zeta\otimes\delta_{\bar\theta}$.
\item Let $n\ge2$. Assume that, for some Lagrangian subspaces $P_1,P_2\subset\C^n$ such that
$P_1\cap P_2=\{0\}$ and some sequence $\sigma_i\to\infty$, $\sigma_i>0$,
some $s_0<0$, the push-forwards of the area measures of $\tilde\phi^{\sigma_i}$ weakly converge
to $|P_1|_\zeta+|P_2|_\zeta$. Then $\tilde\Sigma$ is connected, $\tilde\phi_s=\tilde\phi_0$ for
all $s\le0$, and $\tilde\phi_0$ is a proper embedding onto a Lawlor neck \cite[Example~2.24]{lls21},
up to a rigid motion of $\C^n$.
\end{enumerate}
\end{corollary}

\begin{proof}
Now, since by Lemma~\ref{lem:lag-limit}(a) the restriction $\tilde\phi|_{\tilde\Sigma\times(-\infty,0)}$ satisfies the assumptions of Proposition~\ref{prop:lift}, part (a) above follows from Corollary~\ref{cor:lag-hl}. Now we argue part (b). From Corollary~\ref{cor:lag-double}, it follows that $\tilde\vartheta \equiv \bar\theta$ and $\tilde\phi_s = \tilde\phi_{-1}$ whenever $s < 0$. The second identity is true also when $s=0$, by continuity. Case (a) of the above corollary cannot be true because by Lemma~\ref{lem:lag-limit}(b), the second fundamental form of $\tilde\phi_0$ does not vanish. So case (b) of that corollary holds, and the last statement of part (b) follows from Lemma~\ref{lem:lag-limit}(c). For part (c), Corollary~\ref{cor:lagrangian} yields $\tilde\phi_s=\tilde\phi_{-1}$ whenever $s<0$, hence for $s\le0$, and its case (a) is excluded in the same way.
\end{proof}

In (b) $\bar\theta$ is a Lagrangian angle of limit. The limit has orientation $\tilde\phi_0^*\Omega=e^{i\bar\theta}\mathrm{vol}_{\tilde\phi_0}$ (Lagrangian angle of Lemma~\ref{lem:lag-limit}). It is clear that in contrast to Theorem~\ref{thm:double} where we have freedom for the constant in Lemma~\ref{lem:symmetries}(b), the angle $\bar\theta$ of the limit is
(up to an integer multiple of $2\pi$) fixed given $\tilde\phi_0$. These are the statements for limits at the
scale of curvature and their blow-downs (that is, we take first $k\to\infty$ and then
$\sigma\to\infty$). There are no assumptions on the type of singularity.

\section*{AI Declaration}
The authors discussed the organization of some proofs with ChatGPT (OpenAI)
and Claude (Anthropic) and used these tools to check selected mathematical
arguments and calculations. The authors bear full responsibility for the paper.

\bibliographystyle{amsalpha}
\bibliography{references}

\providecommand{\bysame}{\leavevmode\hbox to3em{\hrulefill}\thinspace}
\providecommand{\MR}{\relax\ifhmode\unskip\space\fi MR }
\providecommand{\MRhref}[2]{%
  \href{http://www.ams.org/mathscinet-getitem?mr=#1}{#2}
}
\providecommand{\href}[2]{#2}
\begin{thebibliography}{CQZ26d}

\bibitem[Bre15]{breuning-v1}
Patrick Breuning, \emph{Immersions with bounded second fundamental form}, J.
  Geom. Anal. \textbf{25} (2015), no.~2, 1344--1386, Numbered references are to
  arXiv:1201.4562v1.

\bibitem[CHW24]{chw-v1}
Shu-Cheng Chang, Yingbo Han, and Chin-Tung Wu, \emph{Legendrian mean curvature
  flow in $\eta$-{E}instein {S}asakian manifolds}, J. Geom. Anal. \textbf{34}
  (2024), no.~3, Paper No.~89, Numbered references are to arXiv:2306.03683v1.

\bibitem[CQZ25]{cqz}
S.-C. Chang, H.~Qiu, and L.~Zhang, \emph{Rigidity theorems for complete
  {L}egendrian self-shrinkers}, arXiv:\allowbreak 2508.07900\allowbreak v3,
  2025, Revised 2026.

\bibitem[CQZ26a]{PaperI}
\bysame, \emph{Height-localised monotonicity and tangent structures for
  {L}egendrian mean curvature flow in {S}asakian manifolds}, arXiv:\allowbreak
  2611.39447\allowbreak v3, 2026.

\bibitem[CQZ26b]{Regularity}
\bysame, \emph{Local regularity and the first singular time of {L}egendrian
  mean curvature flow}, arXiv:\allowbreak 2611.39451\allowbreak v3, 2026.

\bibitem[CQZ26c]{cqz26}
\bysame, \emph{Rigidity of {L}egendrian translating solitons}, Preprint, 2026.

\bibitem[CQZ26d]{TwoPlane}
\bysame, \emph{Two-plane tangent flows and angle concentration for {L}egendrian
  and {L}agrangian mean curvature flow}, arXiv:\allowbreak
  2612.01630\allowbreak v4, 2026.

\bibitem[CWZ26]{ChangWuZhang2026ContactBlowup}
Shu-Cheng Chang, Chin-Tung Wu, and Liuyang Zhang, \emph{Contact blow-up
  analysis of the {Legendrian} mean curvature flow and a {Smale}-type theorem
  for strict contactomorphisms of {Sasakian} spheres}, arXiv:2312.15996v4,
  2026.

\bibitem[CWZZ]{cwzz}
S.-C. Chang, C.-T. Wu, L.~Zhang, and Q.~Zhang, \emph{Rigidity and
  classification of {L}egendrian self-shrinkers}, Acta Math. Sci. Ser. B (Engl.
  Ed.), to appear; arXiv:\allowbreak 2508.15279\allowbreak v2.

\bibitem[G{\"u}n89]{gu89}
M.~G{\"u}nther, \emph{Zum {E}inbettungssatz von {J}. {N}ash}, Math. Nachr.
  \textbf{144} (1989), 165--187.

\bibitem[HL82]{hl82}
R.~Harvey and H.~B. Lawson, Jr., \emph{Calibrated geometries}, Acta Math.
  \textbf{148} (1982), 47--157.

\bibitem[Hui90]{hu90}
G.~Huisken, \emph{Asymptotic behavior for singularities of the mean curvature
  flow}, J. Differential Geom. \textbf{31} (1990), no.~1, 285--299.

\bibitem[IJdS16]{ijods16}
Y.~Imagi, D.~Joyce, and J.~Oliveira dos Santos, \emph{Uniqueness results for
  special {L}agrangians and {L}agrangian mean curvature flow expanders in
  {$\mathbb C^m$}}, Duke Math. J. \textbf{165} (2016), no.~5, 847--933.

\bibitem[Ima17]{imagi17}
Yohsuke Imagi, \emph{Surjectivity of a gluing construction in special
  {L}agrangian geometry}, Comm. Anal. Geom. \textbf{25} (2017), no.~5,
  1019--1061.

\bibitem[LLS21]{lls21}
B.~Lambert, J.~D. Lotay, and F.~Schulze, \emph{Ancient solutions in
  {L}agrangian mean curvature flow}, Ann. Sc. Norm. Super. Pisa Cl. Sci. (5)
  \textbf{22} (2021), no.~3, 1169--1205.

\bibitem[LS24]{LiSz24}
Y.~Li and G.~Sz\'ekelyhidi, \emph{Singularity formations in {L}agrangian mean
  curvature flow}, Geom. Topol., to appear; arXiv:\allowbreak
  2410.22172\allowbreak v1, 2024.

\bibitem[LSS22]{LSS22neck}
J.~D. Lotay, F.~Schulze, and G.~Sz\'ekelyhidi, \emph{Neck pinches along the
  {L}agrangian mean curvature flow of surfaces}, arXiv:2208.11054v1, 2022.

\bibitem[LSS24]{lss24}
\bysame, \emph{Ancient solutions and translators of {L}agrangian mean curvature
  flow}, Publ. Math. Inst. Hautes \'Etudes Sci. \textbf{140} (2024), 1--35.

\bibitem[Nev07]{nev07}
A.~Neves, \emph{Singularities of {L}agrangian mean curvature flow:
  zero-{M}aslov class case}, Invent. Math. \textbf{168} (2007), 449--484.

\bibitem[Sim83]{si83}
L.~Simon, \emph{Lectures on geometric measure theory}, Proceedings of the
  Centre for Mathematical Analysis, Australian National University, vol.~3,
  Australian National University, Canberra, 1983.

\bibitem[SS26]{StSu26}
M.~Stolarski and W.-B. Su, \emph{Finite-time singularities of {L}agrangian mean
  curvature flow with quantitatively precise dynamics}, arXiv:2607.03152v2,
  2026.

\end{thebibliography}

\end{document}